\documentclass[11pt,a4paper]{amsart}
\usepackage[T1]{fontenc}
\usepackage{lmodern}
\usepackage[margin=30mm,heightrounded,headheight=14pt]{geometry}
\usepackage{amsmath,amssymb,mathtools,mathrsfs,bm,booktabs,enumitem,microtype}
\usepackage{xcolor}
\definecolor{ink}{RGB}{19,67,103}
\usepackage[colorlinks=true,allcolors=ink,pdfencoding=auto,psdextra]{hyperref}
\allowdisplaybreaks[2]
\newtheorem{theorem}{Theorem}[section]
\newtheorem{lemma}[theorem]{Lemma}
\newtheorem{proposition}[theorem]{Proposition}
\newtheorem{corollary}[theorem]{Corollary}

\theoremstyle{definition}

\newtheorem{example}[theorem]{Example}
\theoremstyle{remark}
\newtheorem{remark}[theorem]{Remark}

\numberwithin{equation}{section}
\DeclareMathOperator{\Ad}{Ad}
\DeclareMathOperator{\ad}{ad}
\DeclareMathOperator{\Exp}{Exp}
\DeclareMathOperator{\tr}{tr}
\DeclareMathOperator{\rank}{rank}
\DeclareMathOperator{\ind}{ind}
\DeclareMathOperator{\pr}{pr}
\DeclareMathOperator{\im}{im}
\DeclareMathOperator{\diag}{diag}
\DeclareMathOperator{\Sp}{Sp}
\DeclareMathOperator{\Spin}{Spin}
\DeclareMathOperator{\SO}{SO}
\DeclareMathOperator{\SU}{SU}
\DeclareMathOperator{\Gr}{Gr}
\DeclareMathOperator{\Hom}{Hom}

\DeclareMathOperator{\Hess}{Hess}

\newcommand{\R}{\mathbb R}
\newcommand{\Q}{\mathbb Q}
\newcommand{\Z}{\mathbb Z}
\newcommand{\F}{\mathbb F}
\newcommand{\HH}{\mathbb H}
\newcommand{\CP}{\mathbb{C}\mathrm{P}}
\newcommand{\HP}{\mathbb{H}\mathrm{P}}
\newcommand{\g}{\mathfrak g}
\newcommand{\spp}{\mathfrak{sp}}
\newcommand{\su}{\mathfrak{su}}
\newcommand{\so}{\mathfrak{so}}
\newcommand{\OO}{\mathcal O}

\newcommand{\dd}{\,d}
\newcommand{\ii}{\mathrm i}

\theoremstyle{plain}
\newtheorem{mainthm}{Theorem}

\title[Perfect quadratic forms and biinvariance]{Perfect quadratic forms on oriented two-planes and biinvariance in low rank}
\author{Stephan Wiesendorf}
\address{Mathematical Institute, University of Cologne, Cologne, Germany}
\email{wiesends@uni-koeln.de}
\hypersetup{pdftitle={Perfect quadratic forms on oriented two-planes and biinvariance in low rank},pdfauthor={Stephan Wiesendorf}}
\date{}
\begin{document}
\begin{abstract}
We consider the Grassmannian of oriented two-planes in a
Euclidean space of dimension at least five, with its natural
embedding into the second exterior power. We characterize the
quadratic forms on the ambient space whose restrictions to the
Grassmannian are perfect Morse--Bott over $\Z_2$.
In odd dimension every such restriction is constant.
In even dimension it is the sum of a constant and a multiple of
the squared length of the orthogonal projection of a fixed vector
onto the plane.
Using this characterization and the results on the geometry of
the first critical manifold established in a companion paper,
we show that a left invariant metric on a compact connected
Lie group with simple Lie algebra of rank at most three is
pointwise taut if and only if it is biinvariant.
In the symplectic case, we further show, without any restriction
on the rank, that the shortest nonconstant geodesic loops based
at the identity for a pointwise taut left invariant metric
generate a totally geodesic subgroup with a biinvariant induced
metric.
\end{abstract}
\maketitle
\section{Introduction}

For each oriented two-plane in $\R^N$, consider the one-parameter
subgroup of $\SO(N)$ given by rotations of unit angular speed in
that plane, fixing its orthogonal complement pointwise.
For $N\geq3$, the initial velocities of all these curves form
a single adjoint orbit, since $\SO(N)$ acts transitively on
the oriented two-planes. Hence, for a biinvariant metric on
$\SO(N)$, all these curves have the same length over one period.
This raises the question of how much these lengths can vary for
a left invariant metric if the energy on path spaces with regular
endpoints is still a perfect Morse function over $\Z_2$.

Under this assumption, the results on adjoint orbits established
in our companion paper \cite[Proposition~3.1]{Geometry} imply
that the squared speed with respect to the given metric is a
perfect Morse--Bott function of the plane. Since an oriented
two-plane determines a decomposable unit bivector, we are led
to ask which quadratic forms on the second exterior power
induce perfect Morse--Bott functions on the Grassmannian of
oriented two-planes.

To describe this correspondence more explicitly, let $(x,y)$
be a positively oriented orthonormal basis of an oriented
two-plane in $\R^N$. The unit bivector $x\wedge y$ is independent
of the choice of such a basis and thus defines the natural
embedding of the Grassmannian of oriented two-planes into
$\Lambda^2\R^N$.
The standard Euclidean inner product on $\R^N$ induces an
inner product on $\Lambda^2\R^N$ and allows us to identify
$\Lambda^2\R^N$ with $\so(N)$ by associating to $x\wedge y$
the skew-adjoint operator given by
\[
 z\longmapsto\langle x,z\rangle y-\langle y,z\rangle x.
\]
This operator generates rotations of unit angular speed in
the oriented plane spanned by $x$ and $y$ and vanishes on
its orthogonal complement. Under this identification, the Grassmannian is therefore
precisely the adjoint orbit considered above.

When characterizing the quadratic forms that induce perfect
Morse--Bott functions on the Grassmannian, we have to take
into account that a quadratic form on $\Lambda^2\R^N$ is not
uniquely determined by its values on the Grassmannian.
Indeed, any four-form $\omega$ on $\R^N$ defines a
self-adjoint operator $T_\omega$ by
\[
 \langle T_\omega(x\wedge y),z\wedge w\rangle=\omega(x,y,z,w),
\]
whose associated quadratic form vanishes on the Grassmannian
since $\omega(x,y,x,y)=0$.

\begin{mainthm}\label{quadratic-forms}
Let $N\geq5$ and let $A$ be a self-adjoint endomorphism of
$\Lambda^2\R^N$. Then the restriction of the quadratic form
$X\mapsto\langle AX,X\rangle$ to the Grassmannian of oriented
two-planes is perfect Morse--Bott over $\Z_2$ if and only if
$A$ can be written in the form
\[
 A=cI+T_\omega+r\Pi_{u\wedge u^\perp},
\]
where $c,r\in\R$ with $r=0$ whenever $N$ is odd,
$\omega$ is a four-form on $\R^N$, and
$\Pi_{u\wedge u^\perp}$ denotes the orthogonal projection
onto $u\wedge u^\perp$ for some unit vector $u\in\R^N$.
\end{mainthm}

Although motivated by the study of left invariant metrics,
Theorem~\ref{quadratic-forms} concerns arbitrary self-adjoint
operators on the second exterior power.
The proof combines topological and algebraic arguments.
Using the invariance of the quadratic form under reversal of
the orientation of a two-plane, we show that the topology of
the Grassmannian forces every perfect Morse--Bott function
with this symmetry to be constant for odd $N$, whereas for
even $N$ any nonconstant such function has precisely two
critical manifolds, one of which has codimension two.
The quadratic nature of the function then allows us to
determine the geometry of this critical manifold and to
recover $A$ up to the four-form ambiguity described above.

The ambiguity in the preceding theorem raises the question
of whether the remaining freedom in the metric operator can
be eliminated by requiring perfection of the metric quadratic
form on further adjoint orbits. In Section~\ref{allorbits} we
give an example of a left invariant metric on $\Sp(2)$ for
which the quadratic form is perfect Morse--Bott on \emph{every}
adjoint orbit, although the metric is not pointwise taut.
The failure of pointwise tautness can in this case be detected
by studying the linearized geodesic flow along a family of
closed one-parameter subgroups of the same period.

Thus perfection on adjoint orbits cannot in general replace
perfection on path spaces. This distinction is important in
the context of a longstanding rigidity question concerning
left invariant metrics.

Gorodski \cite{Gorodski} asked whether the even multiplicity of
all conjugate points characterizes biinvariant metrics among
left invariant metrics on compact semisimple Lie groups.
He subsequently formulated the question for arbitrary compact
connected Lie groups in terms of the parity of the Morse indices
of geodesic segments \cite{Problems}.
The two conditions are equivalent by the Morse index theorem,
as one sees by varying the terminal point along a geodesic.
Gorodski also observed that on compact connected Lie groups
these conditions are equivalent to pointwise tautness.

Recall that a point $x$ of a complete Riemannian manifold is taut
over a field $\F$ if the energy on the space of paths from $x$ to
$y$ is a perfect Morse function over $\F$ for every regular value
$y$ of the Riemannian exponential map at $x$.
A complete Riemannian manifold is called pointwise taut if every
point is taut, a property studied by Leitschkis
\cite{Leitschkis}, in particular in low dimensions.
Since tautness with respect to any field implies tautness over
$\Z_2$ by \cite[Theorem~2.11]{Wiesendorf}, we restrict ourselves
to coefficients in $\Z_2$.
For a compact connected Lie group, Morse theory applied to a
biinvariant metric shows that the homology of each component
of the path space with prescribed endpoints is concentrated in
even degrees. Consequently, perfection of the energy at regular
endpoints is equivalent to the evenness of the Morse indices
of the corresponding geodesics.
In this terminology, Gorodski's question is whether every
pointwise taut left invariant metric on a compact connected
Lie group must be biinvariant.

In this generality, however, the question has a negative answer.
While pointwise tautness is an intrinsic Riemannian property,
biinvariance also depends on the group structure. This difference
can already be seen on a product of two round three-spheres.
As we show in Example~\ref{mixed-product}, the group
$\SU(2)\times\SU(2)$ admits a left invariant metric which is
isometric to the round product metric and hence pointwise taut,
but is not biinvariant. For groups with simple Lie algebra,
our second theorem gives an affirmative answer up to rank three.

\begin{mainthm}\label{low-rank}
Let $G$ be a compact connected Lie group with simple Lie algebra of
rank at most three. A left invariant Riemannian metric on $G$ is
pointwise taut over $\Z_2$ if and only if it is biinvariant.
\end{mainthm}

The assumption of simplicity can be relaxed by imposing an
additional orthogonality condition on the metric.
In Corollary~\ref{orthogonal-product} we show that the conclusion
of Theorem~\ref{low-rank} remains valid for compact connected
Lie groups whose simple Lie algebra ideals have rank at most
three, provided that these ideals and the center are mutually
orthogonal with respect to the metric at the identity.

In proving Theorem~\ref{low-rank}, we will make use of the
geometry of the shortest nonconstant geodesic loops.
For this purpose it will be important to work with simply
connected groups. If the group is not simply connected, a
shortest nonconstant geodesic loop may be a minimum of the
energy in a nontrivial component of the based loop space
and hence have index zero.
For the question of biinvariance in the simple case, however,
this assumption entails no loss of generality. Indeed,
pointwise tautness is preserved under passage to the
universal cover, which is compact when the Lie algebra is
simple, and biinvariance of the lifted metric implies
biinvariance of the original metric
(Proposition~\ref{covering}).

Let $G$ now be compact and simply connected with simple Lie
algebra $\g$, and let $g$ be a pointwise taut left invariant
metric. Fix an $\Ad(G)$-invariant inner product $Q$ on $\g$,
which we also regard as a biinvariant metric on $G$, and write
\[
             g_e(U,V)=Q(PU,V),
\]
where $P$ is positive definite and self-adjoint with respect to $Q$.
The starting point for our study of the shortest nonconstant
geodesic loops is Theorem~A of our companion paper
\cite{Geometry}, which shows that every such loop for $g$ based
at the identity is also a shortest nonconstant geodesic loop
for $Q$ and hence a one-parameter subgroup.
Moreover, at every midpoint attained by one of these loops,
the families of minimizing geodesics from the identity for
the two metrics coincide, with the same parametrization.
The initial velocities of these minimizing geodesics form
a two-sphere spanning a three-dimensional Lie subalgebra by
\cite[Lemma~9.1]{Geometry}.

Unless otherwise indicated, we use the parameter interval
$[0,2\pi]$ for based loops and call $X\in\g$ an integral
generator if $\exp_G(2\pi X)=e$.
We denote by $C$ the critical manifold at the first positive
critical value of the based energy for $g$, identified with
its initial velocities, and by $\OO$ the adjoint orbit of
nonzero integral generators of least $Q$-norm.
The midpoint map on $\OO$ is then given by
$h(X)=\exp_G(\pi X)$, and we write $M=h(C)$ for the set of
midpoints attained by the shortest nonconstant geodesic
loops for $g$.
For biinvariant metrics, the midpoint sets of shortest
geodesic loops admit a natural description in terms of
compact symmetric spaces, as discussed by Klein, Thorbergsson
and Verh\'oczki \cite[Section 2]{Klein}.

For $G=\Sp(n)$, the midpoint map on $\OO$ is naturally
identified with the projection from $\CP^{2n-1}$ to
$\HP^{n-1}$ which sends a complex line in $\HH^n$ to the
quaternionic line containing it \cite{ST,CM}.
This leads to the question of which submanifolds of quaternionic
projective space can arise as midpoint sets of shortest
geodesic loops.
By Theorem~\ref{symplectic-support}, there is a quaternionic
subspace $W$ such that $M$ consists of all quaternionic lines
in $W$ and $C$ of all complex lines in $W$.
Since $\Sp(W)$ acts transitively on $C$ by conjugation,
the Morse--Bott property of the energy implies that every
Jacobi field along a shortest nonconstant geodesic loop
that vanishes at both endpoints arises from a variation
through conjugation by elements of $\Sp(W)$.
Moreover, the subgroup $\Sp(W)$ is totally geodesic with
a biinvariant induced metric, without any assumption that
the metric operator preserves its Lie algebra.

This distinction between the induced metric and the ambient
operator will be important for $\Sp(3)$.
For several of the other groups, the exceptional isomorphisms
and special representations available in low dimensions allow
us to apply Theorem~\ref{quadratic-forms} to restrict the possible
metric operators. The remaining freedom in these operators
can then be eliminated by further geometric arguments specific
to the respective groups.

Our companion paper also shows that $g$ is biinvariant as soon
as conjugation by the midpoint of a single shortest nonconstant
geodesic loop is an isometry \cite[Theorem~B]{Geometry}.
We indicate where this criterion could be used to shorten the
proof, but retain the direct arguments since they provide
additional insight into the geometry of the individual groups.
Thus, while the proof of Theorem~\ref{low-rank} relies essentially
on the structure results of the companion paper, it is
independent of this rigidity criterion.

Beyond the classification in low rank, the results of the
present paper and its companion provide a basis for studying
the rigidity question in arbitrary rank. Building on these
results, we have also been able to establish biinvariance
for pointwise taut left invariant metrics on $\Spin(8)$.
The proof will be given elsewhere.

After recalling the necessary results on the energy in
Section~\ref{sec:energy}, we prove Theorem~\ref{quadratic-forms}
in Section~\ref{orientedplanes} and discuss the limitations of
perfection on adjoint orbits in Section~\ref{allorbits}.
The proof of Theorem~\ref{low-rank} in the simply connected
case begins in Section~\ref{sec:rank-start}.
In Section~\ref{firstsymplectic} we establish the structure
result for symplectic groups of arbitrary rank before turning
to the remaining arguments for $\Sp(3)$.
We complete the proof of Theorem~\ref{low-rank} in
Section~\ref{globalforms} and finally discuss its
extension to groups with orthogonal ideals in
Section~\ref{orthogonalideals}.

\subsection*{Acknowledgements}
This article was produced in collaboration with ChatGPT, an AI
assistant developed by OpenAI. The collaboration included
developing proof strategies, refining mathematical arguments,
cross-referencing known examples and results with the relevant
literature and drafting the manuscript. The assistance also
extended to the present reorganization of the two papers and
to checking the dependencies between their proofs. The author
assumes full responsibility for the entire content of the article.

\clearpage
\tableofcontents
\clearpage

\section{Notation and results on the energy}\label{sec:energy}

We first fix some notation and then recall the results from
our companion paper \cite{Geometry} that will be needed in
the subsequent proofs. Among these, the proof of
Theorem~\ref{quadratic-forms} uses only the general properties
of extremal manifolds established in \cite[Lemma~4.1]{Geometry}.

As in the introduction, we denote by $\g$ the Lie algebra
of a compact connected Lie group $G$ and fix a positive
definite $\Ad(G)$-invariant inner product $Q$.
The metric operator $P$ of a left invariant metric $g$
is the positive definite $Q$-self-adjoint operator determined
by $g_e(X,Y)=Q(PX,Y)$. We write $\exp_G$ for the group
exponential and $\Exp^g_x$ for the Riemannian exponential.
Throughout, simple Lie algebras are understood to be nonabelian.
Biinvariance of $g$ means that $P$ commutes with $\Ad(G)$.
In the simple case it amounts to $P$ being scalar,
since the eigenspaces of such an operator are ideals.

Let $\mathfrak t$ be the Lie algebra of a maximal torus of $G$.
Since $\mathfrak t$ is abelian and the operators $\ad_H$ for
$H\in\mathfrak t$ are skew-adjoint with respect to $Q$, the Lie
algebra $\g$ decomposes orthogonally into their common kernel
$\mathfrak t$ and two-dimensional invariant subspaces on which
the operators act as infinitesimal rotations.
The corresponding signed angular velocities depend linearly
on $H$ and, together with their negatives, define the roots
$\alpha\in\mathfrak t^*$.
We refer to the two-dimensional subspace associated with
a pair of opposite roots $\pm\alpha$ as the corresponding
real root plane.
The inner product $Q$ identifies each root $\alpha$ with a vector
$\alpha^\sharp\in\mathfrak t$ satisfying
$\alpha(H)=Q(\alpha^\sharp,H)$ for all $H\in\mathfrak t$.
By the length of a root $\alpha$ we mean the $Q$-norm of
$\alpha^\sharp$. The corresponding coroot is then given by
\[
 H_\alpha=\frac{2\alpha^\sharp}{|\alpha^\sharp|^2}.
\]
The root plane together with the line spanned by $H_\alpha$
forms a subalgebra isomorphic to $\su(2)$, which we call the
root subalgebra associated with $\alpha$. If $\g$ is simple,
the roots of maximal length are called long roots, including
the case in which all roots have the same length.

For the proof of Theorem~\ref{low-rank}, we need not only
the geometry of the first critical manifold but also the
Morse--Bott description at singular endpoints and the
comparison of return maps along stationary geodesics.
In recalling these results, we distinguish those that apply
to arbitrary integral orbits from those that require a
description of all Jacobi fields vanishing at both endpoints
of a geodesic loop.

\subsection{Paths with prescribed endpoints}

For $x,y\in G$, let $\mathcal P(x,y)$ be the space of $H^1$
paths from $x$ to $y$ on the interval $[0,1]$. On each
path component $X$ of this space we consider the energy
\[
 E(\gamma):=\tfrac12\int_0^1|\dot\gamma(t)|_g^2\,dt
\]
and denote by $X^a$ its closed sublevel at $a$.
Recall that if $y$ is a regular value of $\Exp^g_x$,
perfection of the energy is equivalent to the inclusion
$X^a\longrightarrow X$ inducing an injection in homology
over $\Z_2$ for every regular value $a$ of $E|_X$.
For a discussion of this equivalence in the more general
setting of taut submanifolds, we refer to
\cite[Section~2.1]{Wiesendorf}.
By left invariance we may take the initial point to be $e$
whenever convenient.

When working on a different time interval, we define the
energy by integration over that interval with the same
factor $1/2$. In particular, we parametrize loops based at
the identity on $[0,2\pi]$, unless otherwise indicated.
While tautness is always understood with respect to
$\Z_2$, we will also use other coefficients when studying
the characteristic classes and the homology of the
energy sublevels.

As shown by Terng and Thorbergsson in
\cite[Theorem~2.8]{Terng}, pointwise tautness implies that the
energy is Morse--Bott for arbitrary prescribed endpoints.
For the characterization of tautness in terms of this
property we also refer to \cite[Theorem~2.9]{Wiesendorf}.
In particular, the tangent space to a critical manifold
consists precisely of the Jacobi fields along the
corresponding geodesic that vanish at both endpoints.

We will frequently use the distinction between the index
and the nullity of a geodesic. By the Morse index theorem,
the index is the sum of the multiplicities of the conjugate
points in the interior of the geodesic. Its nullity, on the
other hand, is the dimension of the space of Jacobi fields
vanishing at both endpoints and hence the dimension of the
corresponding critical manifold. Thus the multiplicity
of a conjugate point at the terminal endpoint contributes
to the nullity but not to the index. This distinction
will be particularly useful when extending minimizing
geodesics to closed geodesics.

By \cite[Proposition~2.3]{Geometry}, every connected critical
manifold of the energy for a pointwise taut left invariant
metric is compact and simply connected, has even index
and has free integral homology concentrated in even degrees.
Moreover, the initial and terminal velocity maps define taut
embeddings of each critical manifold into the respective
tangent spaces, and every nondegenerate critical point of
a linear height function on either image has even index.

Since the critical manifolds are simply connected, their
negative bundles are orientable. Together with the above
properties of their homology and indices, this implies that
the long exact homology sequences associated with crossing
a critical value reduce to split short exact sequences
over $\Z$. In particular, the inclusions of regular
sublevels induce injections in integral homology with
torsion-free cokernel, and the corresponding restriction
maps in cohomology are surjective.
Finally, each path component contains precisely one critical
manifold of index zero, consisting of all its minimizers.

\subsection{The orbit and the midpoint}
As in \cite[Section~3]{Geometry}, we denote by
$u(t)=\gamma(t)^{-1}\dot\gamma(t)$ the velocity of $\gamma$
translated to the identity by left translation.
Along a geodesic we have
\[
 P\dot u=[Pu,u] \qquad \text{and hence} \qquad
 \frac{d}{dt}\Ad_{\gamma(t)}Pu(t)=0.
\]
In particular, if a geodesic returns to the identity,
its terminal velocity agrees with its initial velocity,
so that it extends smoothly as a periodic geodesic.

We call a vector $X\in\g$ stationary if $[PX,X]=0$,
which is precisely the condition for the one-parameter
subgroup $\gamma_X(t)=\exp_G(tX)$ to be a geodesic.
As in the introduction, we call $X$ an integral generator
if $\exp_G(2\pi X)=e$. Writing $q_P(X):=Q(PX,X)$, we obtain
$E(\gamma_X)=\pi q_P(X)$ for every integral generator $X$.

Recall from \cite[Section~3]{Geometry} the energy-preserving
circle action on the space of based loops defined by
\[
 (R_s\gamma)(t):=\gamma(s)^{-1}\gamma(t+s).
\]
Its fixed points are precisely the homomorphisms from
the circle to $G$. By \cite[Proposition~3.1]{Geometry},
pointwise tautness implies that the restriction of $q_P$
to any adjoint orbit containing a nonzero multiple of
an integral generator is perfect Morse--Bott over $\Z_2$.
We will frequently use the resulting topological properties
of the extremal sets described in \cite[Lemma~4.1]{Geometry}.

For the remainder of this subsection assume that $g$ is pointwise taut.
We will also need the fixed point sets of finite subgroups
of the circle. For an integer $N\geq2$, prescribing the conjugacy class
of $\gamma(2\pi/N)$ in the fixed point set of $R_{2\pi/N}$
gives an open and closed subset of that fixed point set,
which we call a sector, as in \cite[Section~3.1]{Geometry}.
If $N=2^m$ with $m\geq1$, then by
\cite[Proposition~3.2]{Geometry} the energy on each such
sector is perfect Morse--Bott over $\Z_2$, and each
connected critical component contains a geodesic loop
which is a homomorphism from the circle to $G$.
In particular, if $\mathcal I$ is a conjugacy class of
involutions, then \cite[Corollary~3.3]{Geometry} gives
\[
 d_g(e,\mathcal I)^2
 =\pi^2\min\{q_P(X)\mid X\text{ is an integral generator}
                   \text{ and }\exp_G(\pi X)\in\mathcal I\}.
\]
It is important here that the endpoint is allowed to vary
within its conjugacy class.

Another property that will be useful throughout is the
inheritance of pointwise tautness by connected components
of fixed point sets of compact groups of isometries,
as established in \cite[Proposition~3.4]{Geometry}.

On a connected fixed point subgroup the metric induced at the
identity is given by the $Q$-orthogonal compression of $P$. For
a three-dimensional simple ideal $\mathfrak a$ of its Lie algebra
this means that $\Pi_{\mathfrak a}P|_{\mathfrak a}$ is scalar
by \cite[Lemma~4.2]{Geometry}. Thus the induced form on the ideal
is known up to scale even when $P\mathfrak a$ is not contained
in $\mathfrak a$.

Suppose now that $G$ is simply connected with simple Lie algebra,
and let $C$, $\OO$, $h$ and $M$ be as in the introduction.
Recall from \cite[Theorem~A]{Geometry} that $C$ is connected,
has index two and is contained in $\OO$. Moreover, the inclusion
of $C$ into $\OO$ induces a surjection in rational cohomology.
In addition to the agreement of the minimizing families
for the two metrics discussed in the introduction, we will
use the fact that $\pi$ is the only interior conjugate time
along a loop in $C$ and has multiplicity two with respect to
$g$ (see \cite[Proposition~8.1 and Corollary~8.2]{Geometry}).
By \cite[Lemma~8.3]{Geometry}, the image $M$ is a closed
connected embedded submanifold and the restriction of $h$
to $C$ is a submersion onto $M$. Moreover, $C$ is the full
inverse image of $M$ under $h$.
In the case of $\Sp(3)$, we will also use
Theorem~\ref{symplectic-support} to describe this image and
the space of Jacobi fields vanishing at $0$ and $2\pi$
along the corresponding loops.

\subsection{The return map}\label{returnreview}
Suppose that $g$ is pointwise taut and that $D$ is a connected
family of stationary vectors $X$ satisfying $\exp_G(lX)=e$
for a common $l>0$. Then for each positive integer $j$,
the geodesics $\gamma_X$ parametrized on $[0,jl]$ form a
connected family of critical points of the based energy.
Since the energy is Morse--Bott, their nullity is
constant on $D$ for each $j$.

The constancy of these nullities along the iterates also
provides information about the linearized geodesic flow.
To see this, we consider the differential $S_X$ of the
time-$l$ geodesic flow at $(e,X)$, which we call the return
map. Although $S_X$ acts on variations of both the initial
position and the initial velocity, the dimension of the
fixed space of $S_X^j$ equals the nullity of $\gamma_X$
on $[0,jl]$ plus $\dim G$, the additional contribution
coming from left translations.
Using this relation, we showed in
\cite[Proposition~5.1]{Geometry} that only finitely many
roots of unity occur in the spectra of the return maps
$S_X$ for $X\in D$, each with constant geometric multiplicity.
In particular, the union of these spectra cannot contain
a nontrivial arc of the unit circle.

To exploit this restriction on the return spectrum,
we study the eigenvalues of the linearized equation for
the momentum $Pu$. As explained in
\cite[Section~5.2]{Geometry}, the occurrence of a purely
imaginary eigenvalue can be detected by means of a family
of Hermitian operators involving the metric operator $P$.
On the complexified Lie algebra with the Hermitian inner
product induced by $Q$, let $K_X:=-\ii\ad_X$ and
$J_X:=-\ii\ad_{PX}$. The $\Ad(G)$-invariance of $Q$ implies
that both operators are Hermitian, and they commute since
$X$ is stationary. Thus for every real $\sigma$ such that
$K_X+\sigma I$ is invertible, the operator
\[
 F_X(\sigma):=P-J_X(K_X+\sigma I)^{-1}
\]
is Hermitian as well. It is singular precisely when
$\ii\sigma$ is an eigenvalue of the linearized momentum
equation, in which case $\exp(\ii l\sigma)$ is an
eigenvalue of the return map $S_X$.

The advantage of this formulation is that we can now
compare the negative indices of Hermitian operators.
Let $n_X(\sigma)$ denote the number of negative eigenvalues
of $F_X(\sigma)$ counted with multiplicity.
By \cite[Proposition~5.3]{Geometry}, the one-sided limits
of $n_X$ at any real $\sigma_0$ are independent of $X\in D$.
This allows us to compare the indices on either side of
a singularity of $F_X(\sigma)$ without having to establish
that the entire spectrum of the return map is constant
along the family.

The preceding comparison concerns the one-sided limits
of the indices. For stationary geodesics of period $2\pi$,
we can also obtain information at the integer frequencies
themselves, provided we have a more precise description
of the Jacobi fields vanishing at both endpoints.
Suppose that along $\gamma_X$ the space of Jacobi fields
vanishing at $0$ and $2\pi$ is spanned by the variational
fields obtained by conjugating $\gamma_X$.
For $j\in\Z\setminus\{0\}$, write
$D_j:=\ker(K_X+jI)$ and let
$L_j:=(K_X+jI)|_{D_j^\perp}$.
Then by \cite[Lemma~5.4]{Geometry}, the operator
\[
 \Pi_{D_j^\perp}P|_{D_j^\perp}
 -J_X|_{D_j^\perp}L_j^{-1}
\]
on $D_j^\perp$ is invertible, where the orthogonal projection
is taken with respect to the Hermitian inner product induced
by $Q$. In particular, if $K_X+jI$ is itself invertible,
then so is $F_X(j)$.

It is important here that every Jacobi field vanishing
at $0$ and $2\pi$ arises from conjugation. The existence
of a family of geodesics obtained by conjugating $\gamma_X$
does not by itself ensure that this hypothesis is satisfied.

We shall also use the resulting comparison on a copy
$\mathfrak l$ of $\spp(2)$ inside the Lie algebra of a compact
connected group with a pointwise taut left invariant metric.
Let $L=\diag(\alpha,\beta)$ with $\alpha,\beta>0$ and suppose
that for every $Y\in\mathfrak l$ we have
\[
 PY=\tfrac12(LY+YL)+T'Y,
\]
where $T'Y$ is orthogonal to $\mathfrak l$ and centralizes it.
If $T'$ vanishes on a real two-plane of off-diagonal entries,
then $\alpha=\beta$ by \cite[Lemma~5.6]{Geometry}. Thus we can
compare the two diagonal coefficients even in the presence of
mixed terms.
\section*{Outline of the proof of Theorem~\ref{quadratic-forms}}

The proof proceeds by first determining the possible
topology of the critical manifolds and then using the
quadratic nature of the function to recover their geometry
and the quadratic form itself. The first part of the proof
applies more generally to perfect Morse--Bott functions
on the Grassmannian of oriented two-planes which are
invariant under orientation reversal.

We begin with the observation that the minimum and maximum
sets of such a function are connected and that their
fundamental classes represent nonzero homology classes in
the Grassmannian (\cite[Lemma~4.1]{Geometry}). On identifying
the Grassmannian with a complex quadric, orientation reversal
corresponds to complex conjugation. Since the underlying
unoriented plane bundle descends to the quotient of either
extremal manifold by this involution, its Euler class modulo
two and all powers of this class are pulled back from the
quotient. As the quotient map is a two-sheeted covering,
the top-degree powers evaluate trivially on the fundamental
class of the extremal manifold over $\Z_2$
(see \eqref{planestop}). Together with the surjectivity of
restriction in cohomology, this implies that both extremal
manifolds have dimension at least $N-2$.

If the function is nonconstant, the two extremal manifolds
are disjoint. Using the intersection pairing of the quadric,
we show that at least one of them must have dimension exactly
$N-2$. Since both have even dimension, this is impossible
for odd $N$, in which case the function must therefore be
constant. For even $N$, a further analysis of the intersection
pairing, taking into account the additional cohomology in
the middle degree of the quadric, shows that the other
extremal manifold has codimension two. Moreover, the homology
of the two extremal manifolds already accounts for the entire
homology of the Grassmannian in the Morse--Bott equality,
so there can be no further critical components
(Proposition~\ref{even-grassmann}).

In the nonconstant case, it remains to determine which
submanifolds can occur as these extremal manifolds when
the function is induced by a quadratic form. By changing the sign of the function
and subtracting a constant if necessary, we may assume
that its minimum is zero and that the minimum set $F$
has codimension two. To understand the geometry of $F$, we consider families
of two-planes containing a given vector $v$. In terms of
bivectors, this amounts to evaluating the normalized
quadratic form on elements of the form $v\wedge w$,
regarded as a quadratic form in $w$.
Whenever $v$ belongs to a plane of $F$, we show that
this positive semidefinite form has rank at most one. 
The argument again uses intersection
theory. A higher rank would give a two-sphere meeting
$F$ transversely in two points whose local intersection
numbers agree by orientation reversal. However, the
sphere is homologically trivial in the Grassmannian.

The rank estimate gives us information about the minimal
planes through each individual vector. The next step is
to show that these planes are all contained in a common
hyperplane. Using Sard's theorem, we first find a direction
which is not contained in any minimal plane. This direction
allows us to relate the rank one forms associated with
different vectors by a polynomial identity
(see \eqref{planesminor}). From this identity we deduce
that $F$ consists precisely of the oriented two-planes
contained in a fixed hyperplane $H=u^\perp$.

Once the geometry of the minimum set is known, the
remaining problem is algebraic. Since the normalized
quadratic form vanishes on the simple bivectors in
$\Lambda^2 H$, its restriction to $\Lambda^2 H$ is
determined by a four-form. The minimality of these
bivectors also imposes conditions on the mixed terms
between $\Lambda^2 H$ and $u\wedge H$, which allow
us to extend this four-form to the whole Euclidean
space. After subtracting the corresponding quadratic
form, only a positive definite form on $u\wedge H$
remains. Since every unit vector in $u\wedge H$ is a decomposable
bivector, each unit eigenvector of the remaining operator
gives a critical point on the Grassmannian outside the
minimum set. It must therefore belong to the maximum set,
which implies that all the eigenvalues coincide.

This gives the asserted description of the quadratic
form in Theorem~\ref{form-reconstruction}. For the converse, we note
that constant functions are perfect Morse--Bott.
In the nonconstant case, the normal form requires
$N$ to be even, and the resulting function on the
Grassmannian depends only on the squared length of the
orthogonal projection of $u$ onto the variable plane.
Its two critical manifolds consist of the oriented
two-planes contained in $u^\perp$ and those containing
$u$, respectively. Their geometry allows us to verify
directly both the Morse--Bott property and perfection
over $\Z_2$.

\section{Quadratic forms on oriented two-planes}\label{orientedplanes}

Recall from the introduction that under the identification
of $\so(N)$ with $\Lambda^2\R^N$, the generators of rotations
of unit angular speed in oriented two-planes form an adjoint
orbit which we identify with the oriented Grassmannian
\[
 O_N=\Gr_2^+(\R^N).
\]
More explicitly, a positively oriented orthonormal basis
$(x,y)$ of a plane defines the decomposable unit bivector
$x\wedge y$. We also refer to decomposable bivectors as
simple bivectors. The corresponding skew-adjoint operator
sends $x$ to $y$ and $y$ to $-x$ and vanishes on the
orthogonal complement of the plane.
These operators generate periodic one-parameter subgroups,
both in $\SO(N)$ and in its double cover. Thus
\cite[Proposition~3.1]{Geometry} implies that the restriction
of the metric quadratic form to $O_N$ is perfect Morse--Bott
over $\Z_2$ for a pointwise taut left invariant metric on
either group.

As observed in the introduction, the restriction of a quadratic
form to this orbit does not determine the form uniquely. A four-form
$\omega$ defines a self-adjoint operator $T_\omega$ on $\Lambda^2\R^N$
by
\begin{equation}\label{planesfourform}
 \langle T_\omega(x\wedge y),z\wedge w\rangle=\omega(x,y,z,w),
\end{equation}
whose quadratic form vanishes on all simple bivectors. We shall
first study the extremal manifolds using only invariance under the
involution $\tau$ reversing the orientation of each plane. We then use the
quadratic nature of the function to recover the geometry of the
minimum and to determine the operator modulo the four-form ambiguity.

\subsection{The two extremal sets}

By \cite[Lemma~4.1]{Geometry}, for a perfect Morse--Bott function
over $\Z_2$ on a closed connected manifold with vanishing odd
homology over this field, each extremal set is connected and
its inclusion induces an injection in homology and hence
a surjection in cohomology. We will combine the information
obtained from the two extremal sets using the intersection
pairing of the Grassmannian.

\begin{proposition}\label{even-grassmann}
Suppose that $N\geq 5$ and that $f$ is a perfect Morse--Bott function
over $\Z_2$ on $O_N$ with $f\circ\tau=f$. Then $f$ is constant if
$N$ is odd, whereas for even $N$ a nonconstant $f$ has precisely two
critical components, one of which has real codimension two.
\end{proposition}

\begin{proof}
We recall the topology of $O_N$ in a form that makes the effect of $\tau$
on the extremal sets apparent. The map sending a positively oriented orthonormal frame
$(x,y)$ to $[x+\ii y]$ identifies $O_N$ with the nonsingular
complex quadric $Q^d$ of isotropic lines in $\mathbb{C}^N$,
where $d=N-2$. Here isotropy is understood with respect
to the complex bilinear extension of the Euclidean inner
product on $\R^N$.
In fact, the isotropy condition for a nonzero vector
$x+\ii y$ means precisely that $x$ and $y$ are orthogonal
and have the same length. Changing the complex representative
preserves the orientation of the resulting plane.
In this model $\tau$ is complex conjugation.

The integral homology of $Q^d$ is free and has one
generator in each even degree from $0$ to $2d$,
with an additional generator in degree $d$ if $d$
is even. This distinction between even and odd $d$
will be essential in the subsequent argument.
These homology groups can be obtained from the usual
affine cell filtration of the quadric. Choosing
complex coordinates in which its defining equation
takes the form
\[
 xy+\sum_{a=1}^d z_a^2=0,
\]
we see that the subset given by $x\ne0$ is an affine
space of complex dimension $d$. Its complement consists
of the point $[0:1:0]$ and, away from this point, the
total space of a complex line bundle over $Q^{d-2}$,
with projection given by $[x:y:z]\mapsto[z]$.
Starting with the point $[0:1:0]$, we can therefore
construct a filtration of the complement by means of
the affine cells of $Q^{d-2}$. Since the line bundle
is trivial over each such cell, the corresponding
cell in the complement has complex dimension one
greater than that of the original cell.
The closed algebraic subsets occurring in this
filtration admit a compatible triangulation. Hence
the relative homology of two successive subsets is
given by the reduced homology of their quotient,
which is the one-point compactification of the
corresponding affine cell. Since all cells have even
real dimension, their contributions to homology add
without cancellation. Finally, adding the affine chart given by $x\ne0$
and denoting the Poincar\'e polynomial by $b_t$,
we obtain the recursion
\[
 b_t(Q^d)=1+t^2 b_t(Q^{d-2})+t^{2d}.
\]
Starting with two points for $d=0$ and a projective
line for $d=1$, this yields the asserted homology
groups.

Let $h\in H^2(Q^d;\Z)$ be the hyperplane class.
Since a generic intersection of the quadric with $d$
hyperplanes consists of two points, we have
$\langle h^d,[Q^d]\rangle=2$. For $k<d/2$ the class $h^k$ is a
generator over $\Z$, as one sees by pairing with a linear $\CP^k$
in $Q^d$. Such a projective space is obtained from the isotropic subspace
spanned by $e_{2a-1}+\ii e_{2a}$ for $1\leq a\leq k+1$.
Up to sign, $h$ is the Euler class of the tautological oriented real
two-plane bundle. Indeed, the real part identifies the tautological
complex line, viewed as a real plane, with that plane bundle up to
orientation. In particular, $\tau^*h=-h$ and the reduction $\bar h$
modulo two is the pullback of the second Stiefel--Whitney class of the
tautological bundle on the unoriented Grassmannian.

Suppose that $f$ is nonconstant and let $F$ denote
either its minimum or its maximum set. By
\cite[Lemma~4.1]{Geometry}, the manifold $F$ is connected,
orientable and of even dimension. Since the
involution $\tau$ acts freely on $F$, the manifold
$F$ cannot consist of a single point. Moreover,
since the minimum and maximum sets are disjoint,
neither can have the full dimension of the
connected manifold $O_N$. We may therefore write
$\dim F=2j$ with $0<j<d$.
By the same lemma, the inclusion of $F$ induces
an injection in homology over $\Z_2$. In particular,
its fundamental class represents a nonzero class
in $H_{2j}(O_N;\Z_2)$. Choosing an orientation of
$F$, we also obtain a nonzero integral homology
class, since its reduction modulo two is nonzero.
As the integral homology of $O_N$ is torsion-free,
this class remains nonzero over $\Q$.

We now use the invariance of $F$ under orientation
reversal to obtain a lower bound for its dimension.
Consider the two-sheeted covering
$\pi_F\colon F\to F/\tau$. Since reversing the
orientation of a two-plane does not change the
underlying unoriented plane, the restriction of
the tautological plane bundle, considered as an
unoriented bundle, descends to $F/\tau$.
Consequently, its second Stiefel--Whitney class
$\bar h|_F$ and all powers of this class are
pulled back from $F/\tau$.
On the other hand, since $\pi_F$ is a covering
of degree two, the image of the fundamental class
$[F]_2$ under $(\pi_F)_*$ vanishes over $\Z_2$.
By naturality of the evaluation pairing, every
top-degree cohomology class pulled back from
$F/\tau$ therefore evaluates trivially on $[F]_2$.
In particular, we obtain
\begin{equation}\label{planestop}
 \langle \bar h^j,[F]_2\rangle=0 .
\end{equation}
If $j<d/2$, the class $\bar h^j$ generates
$H^{2j}(O_N;\Z_2)$. Since restriction to $F$
is surjective by \cite[Lemma~4.1]{Geometry}, its restriction
must then generate $H^{2j}(F;\Z_2)$ and hence
evaluate nontrivially on $[F]_2$, contrary to
\eqref{planestop}. Thus both extremal manifolds
have dimension at least $d$.

Having obtained a lower bound for the dimensions of
the two extremal manifolds, we now use the fact that
they are disjoint to derive a further restriction.
Suppose that both have dimension strictly greater
than $d$. Writing their dimensions as $2j_1$ and
$2j_2$, their rational Poincar\'e duals are nonzero
multiples of $h^{d-j_1}$ and $h^{d-j_2}$, respectively,
since the corresponding cohomology groups are
one-dimensional. Their cup product is thus a
nonzero multiple of $h^{2d-j_1-j_2}$, which cannot
vanish because $2d-j_1-j_2<d$ and $h^d\ne0$.

However, since the two extremal manifolds are
disjoint, their Poincar\'e duals have zero cup
product. Indeed, these classes can be represented
by Thom classes supported in disjoint tubular
neighborhoods of the respective submanifolds.
It follows that at least one of the two extremal
manifolds must have dimension exactly $d$.
Since both dimensions are even, this is impossible
if $d$ is odd. Hence $f$ must be constant whenever
$N$ is odd.

Suppose now that $d=2m$ is even with $m\geq2$.
By the preceding argument, at least one of the two
extremal manifolds has dimension $2m$. Let $F$
denote such a manifold.
If $H^2(F;\Z_2)$ were nonzero, its Poincar\'e dual
group $H^{2m-2}(F;\Z_2)$ would also be nonzero.
Since the corresponding cohomology groups of the
quadric are generated by $\bar h$ and
$\bar h^{m-1}$, respectively, and restriction to
$F$ is surjective, these groups of $F$ would be
generated by the restrictions of the two classes.
By the nondegeneracy of the Poincar\'e pairing on
$F$, their product would then evaluate nontrivially
on the fundamental class of $F$, contradicting
\eqref{planestop}. The same argument applies when
$m=2$ and the two degrees coincide.
Thus $H^2(F;\Z_2)=0$, which also implies the
vanishing of $H^2(F;\Q)$ by the universal
coefficient theorem. In particular, the
restriction of $h$ to $F$ vanishes over $\Q$.

Let $\eta_F$ denote the rational Poincar\'e dual
of $F$ in $Q^d$. By the defining property of
the Poincar\'e dual, we have
\[
 \langle \eta_F\smile h^m,[Q^d]\rangle
 =\langle (h|_F)^m,[F]\rangle=0.
\]
Thus $\eta_F$ belongs to the orthogonal complement
of $h^m$ with respect to the intersection pairing
on $H^{2m}(Q^d;\Q)$.
Recall that this cohomology group is
two-dimensional and that the self-pairing of
$h^m$ is given by
\[
 \langle h^m\smile h^m,[Q^d]\rangle=2.
\]
Hence the orthogonal complement of $h^m$ is
one-dimensional and the restriction of the
intersection pairing to it is nondegenerate.
If both extremal manifolds had dimension $2m$,
their Poincar\'e duals would therefore be nonzero
elements of this one-dimensional subspace.
Their pairing would necessarily be nonzero,
contrary to the fact that the two manifolds
are disjoint. Consequently, exactly one of
the extremal manifolds has dimension $2m$,
whereas the other has strictly greater dimension.

It remains to determine the dimension of the
larger extremal manifold. Denote this manifold
by $F$ and write $\dim F=2j$ with $j>m$.
Since $h^j$ generates $H^{2j}(O_N;\Q)$ and
the fundamental class of $F$ is nonzero in
rational homology, the restriction of $h^j$
to $F$ is nonzero. Consequently, all lower
powers of $h$ also restrict nontrivially to $F$
over $\Q$.

Suppose that $j\leq 2m-2$. We can then write
$j=k+l$ with $1\leq k,l<m$. By the preceding
observation, the rational cohomology groups of
$F$ in degrees $2k$ and $2l$ are nonzero.
The corresponding cohomology groups over $\Z_2$
are therefore nonzero as well. Since restriction
from the quadric is surjective, these groups
must be generated by the restrictions of
$\bar h^k$ and $\bar h^l$, respectively.
Poincar\'e duality on $F$ now implies that
the product of these two classes evaluates
nontrivially on its fundamental class, again
contradicting \eqref{planestop}. Hence
$j=2m-1$, which means that the larger extremal
manifold has real codimension two in $O_N$.

Finally, the nonvanishing of the restrictions
of $1,h,\ldots,h^{2m-1}$ over $\Q$ shows that
the total Betti number of $F$ over $\Z_2$ is
at least $2m$. Since the other extremal
manifold is connected and of positive dimension,
its total Betti number is at least two.
Together, the two extremal manifolds therefore
contribute at least $2m+2$ to the sum of the
Betti numbers of the critical manifolds.
But this is already the total Betti number
of the quadric. By perfection of $f$, there
can be no further critical components.
\end{proof}

\subsection{Reconstruction from a codimension two extremum}

For a unit vector $u$, the set of planes contained in $u^\perp$
has codimension two in $O_N$. It is precisely the zero set of
the function
\[
 E\longmapsto |\Pi_E u|^2
  =\langle \Pi_{u\wedge u^\perp}(x\wedge y),x\wedge y\rangle,
\]
where $\Pi$ denotes orthogonal projection and $(x,y)$ is a
positively oriented orthonormal basis of $E$. Indeed, the
orthogonal projection of $x\wedge y$ onto $u\wedge u^\perp$
is given by
\[
 u\wedge(\langle u,x\rangle y-\langle u,y\rangle x),
\]
whose squared norm is precisely $|\Pi_Eu|^2$.
We will show that every codimension two minimum in
Proposition~\ref{even-grassmann} arising from a quadratic
form has this description. As explained in the outline,
the first step is to understand the minimum set by
considering the families of planes containing a fixed vector.

\begin{theorem}\label{form-reconstruction}
Let $N\geq5$ and let $A$ be a self-adjoint operator on $\Lambda^2\R^N$.
Then the function $q_A(\xi)=\langle A\xi,\xi\rangle$ on the simple unit
bivectors is perfect Morse--Bott over $\Z_2$ if and only if
\begin{equation}\label{planesreconstruction}
 A=cI+T_\omega+r\Pi_{u\wedge u^\perp}
\end{equation}
for some $c,r\in\R$ with $r=0$ whenever $N$ is odd,
a four-form $\omega$ and a unit vector $u\in\R^N$,
where $T_\omega$ is defined by \eqref{planesfourform}.
\end{theorem}

\begin{proof}
We first show that two quadratic forms on
$\Lambda^2\R^N$ which agree on $O_N$ differ by the
quadratic form of an operator $T_\omega$ as defined
in \eqref{planesfourform}.
To this end, let $B$ be a symmetric bilinear form
on $\Lambda^2\R^N$ whose quadratic form vanishes
on all simple unit bivectors. Consider the
multilinear form defined by
\[
 D(x,y,z,w)=B(x\wedge y,z\wedge w).
\]
By homogeneity, we have $D(x,y,x,y)=0$ for
arbitrary $x,y\in\R^N$. Polarizing this identity
in $y$ and using the symmetry of $B$ yields
$D(x,y,x,w)=0$. Polarizing the latter identity
in $x$, we obtain
\[
 D(x,y,z,w)=-D(z,y,x,w).
\]
Thus $D$ is skew-symmetric under interchange of
its first and third arguments. Since it is also
skew-symmetric in its first two and in its last
two arguments, it is alternating in all four
arguments and hence defines a four-form on
$\R^N$.
In particular, if $q_A$ is constant with value $c$
on $O_N$, we can apply this observation to the
bilinear form associated with $A-cI$.
This gives the required representation with
$r=0$. Since $q_A$ is invariant under the
orientation reversing involution $\tau$,
Proposition~\ref{even-grassmann} shows that this already
settles the case of odd $N$.

Suppose now that $q_A$ is nonconstant. By
Proposition~\ref{even-grassmann}, one of its two extremal
manifolds has codimension two. Replacing $q_A$
by its negative if necessary, which preserves
perfection by the proof of \cite[Lemma~4.1]{Geometry}, we may assume that
this is the minimum set $F$.
Subtracting the minimum value from the function,
we obtain the restriction of a quadratic form
associated with a symmetric bilinear form $B$
on $\Lambda^2\R^N$. Its quadratic form is
nonnegative on all simple bivectors and
vanishes on the simple unit bivectors
representing the planes of $F$.

To study the planes of $F$ containing a given
vector $v\in\R^N$, we consider the bilinear
form on $\R^N$ defined by
\[
 J_v(x,y)=B(v\wedge x,v\wedge y).
\]
Since every bivector of the form $v\wedge x$
is simple or zero, the form $J_v$ is positive
semidefinite. In particular, $J_v(w,w)=0$ if
and only if $w\in\ker J_v$.
For a unit vector $v$, the map
$w\mapsto v\wedge w$ therefore identifies the
unit sphere in $\ker J_v\cap v^\perp$ with
the set of oriented planes in $F$ containing
$v$.

We claim that whenever $v\ne0$ lies in a plane of $F$, we have
$\rank J_v\leq1$. We may take $|v|=1$. If the rank were at least two,
there would be orthonormal vectors $w_1,w_2,w_3$ in $v^\perp$ such
that $w_1,w_2$ are eigenvectors with positive eigenvalues and
$w_3\in\ker J_v$. Consider the two-sphere
\[
 C=\{v\wedge w\mid w\in\operatorname{span}\{w_1,w_2,w_3\} \text{ and } |w|=1\}.
\]
By construction, $C$ meets $F$ precisely at
the two points $\pm v\wedge w_3$. Near either
of these points, the components of $w$ in the
directions of $w_1$ and $w_2$ provide local
coordinates on $C$. In these coordinates the
restriction of the quadratic form to $C$ is
the sum of the squares of the two coordinates,
weighted by the corresponding positive
eigenvalues of $J_v$. In particular, the
Hessian of the restricted function is positive
definite at both intersection points.
On the other hand, by the Morse--Bott property,
the kernel of the Hessian on $O_N$ is precisely
the tangent space to $F$ at each of these
points. Hence the tangent spaces to $C$ and
$F$ have trivial intersection. Since $C$ has
dimension two and $F$ has codimension two,
the two submanifolds intersect transversely.

We will obtain a contradiction by showing
that the local intersection numbers at the
two points agree rather than cancel. To this
end, we consider the effect of $\tau$ on the
orientations of $O_N$, $F$ and $C$.
Since $N$ is even, the complex dimension
$d=N-2$ of the quadric $O_N$ is even, so
complex conjugation preserves its orientation.
Moreover, the rational Poincar\'e dual of the
oriented submanifold $F$ is a nonzero multiple
of $h$. Since $\tau^*h=-h$ and $\tau(F)=F$,
it follows that $\tau$ reverses the orientation
of $F$. It also reverses the orientation of
the two-sphere $C$, on which it acts as the
antipodal map.
The involution interchanges the two
intersection points. Since it reverses the
orientations of both intersecting
submanifolds while preserving the ambient
orientation, the local intersection numbers
at the two points agree. Hence their sum
is either $2$ or $-2$.

However, the inclusion of $C$ into $O_N$
factors through the sphere of all oriented
planes containing $v$, which is identified
with the unit sphere in $v^\perp$ by the
map $w\mapsto v\wedge w$. Since this sphere
has dimension $N-2>2$, its second homology
group vanishes. Thus $[C]=0$ in
$H_2(O_N;\Q)$, and the intersection number
of $C$ and $F$ must be zero. This
contradiction proves the claim.

The rank estimate describes the family of
planes of $F$ containing any given vector
$v$. Our aim is now to show that all these
planes are contained in a common hyperplane
of $\R^N$. As a first step, we establish the
existence of a direction which is not
contained in any plane of $F$.
Let $\mathcal{V}$ denote the bundle of
positively oriented orthonormal frames of
the planes in $F$. Since its fibers are
circles and $F$ has codimension two in
$O_N$, we have $\dim\mathcal{V}=2N-5$.
Consider the smooth map
\[
 \Phi\colon\mathcal{V}\longrightarrow S^{N-1}
 \qquad\text{given by}\qquad (v,w)\longmapsto v.
\]
By our description of the planes in $F$
containing $v$, the fiber of $\Phi$ over
a vector $v$ in its image is identified
with the unit sphere in $\ker J_v\cap v^\perp$.
Since $v$ belongs to the kernel of $J_v$
and the rank of $J_v$ is at most one by
the preceding argument, the dimension
of this sphere is at least $N-3$.
Consequently, the kernel of the differential
of $\Phi$ has dimension at least $N-3$
at every point, and hence
\[
 \rank(d\Phi)\leq (2N-5)-(N-3)=N-2.
\]
As the target sphere has dimension $N-1$,
every point in the image of $\Phi$ is a
critical value. By Sard's theorem, the
map $\Phi$ cannot be surjective. Thus
there exists a unit vector $z$ which is
not contained in any plane of $F$.

Choose a unit vector $v$ in a plane of $F$.
Since no plane containing $z$ belongs to $F$,
we have $J_v(z,z)>0$. Together with the rank
estimate, this implies that $J_v$ has rank
one. Hence $H:=\ker J_v$ is a hyperplane
which does not contain $z$.
Notice that every nonzero vector $h\in H$
is contained in some plane of $F$. Indeed,
if $h$ and $v$ are linearly independent,
their span represents such a plane since
$J_v(h,h)=0$. For multiples of $v$ the
assertion follows from our choice of $v$.
In particular, for every nonzero $h\in H$
the form $J_h$ has rank one and satisfies
$J_h(z,z)>0$.

We will show that the kernels of all these
rank one forms coincide with $H$. To this
end, consider the positive definite
quadratic polynomial on $H$ given by
$p(h)=J_h(z,z)$. Since each $J_h$ has rank
at most one, the matrix of its values on
any pair of vectors $x$ and $z$ has vanishing
determinant. Thus we obtain the identity
\begin{equation}\label{planesminor}
 p(h)J_h(x,x)=J_h(x,z)^2
 \qquad\text{for all }h\in H
 \text{ and }x\in\R^N.
\end{equation}

For fixed $x$, both sides are polynomials
in $h$. Since $p$ is positive definite
and $\dim H>1$, it is irreducible over
$\R$. Indeed, a factorization into two
real linear factors would imply that $p$
vanishes on a nontrivial linear subspace.
As the polynomial ring over $\R$ is a
unique factorization domain, the irreducible
polynomial $p$ is prime. It follows from
\eqref{planesminor} that $p$ divides the
square of the polynomial $h\mapsto J_h(x,z)$
and hence divides the polynomial itself.
Both polynomials are homogeneous of
degree two, so their quotient is
independent of $h$. We can therefore
write
\[
 J_h(x,z)=\ell(x)p(h)
\]
for a function $\ell$ on $\R^N$.
Fixing any nonzero $h\in H$ in this
identity shows that $\ell$ is linear
in $x$ and that $\ell(z)=1$.
For every nonzero $h\in H$, we also
have $J_h(h,z)=0$ since $h\wedge h=0$.
Consequently $\ell(h)=0$, which shows
that $\ker\ell=H$. Inserting the
expression for $J_h(x,z)$ into
\eqref{planesminor}, we obtain
\[
 J_h(x,x)=p(h)\ell(x)^2
\]
for every nonzero $h\in H$ and every
$x\in\R^N$. In particular, all these
forms have the same kernel $H$.
Thus every oriented two-plane contained
in $H$ belongs to $F$. Since
$\Gr_2^+(H)$ and $F$ are submanifolds
of the same dimension, the inclusion
of $\Gr_2^+(H)$ into $F$ has open image.
Moreover, $\Gr_2^+(H)$ is compact, so
its image is also closed. As $F$ is
connected, we conclude that
\[
 F=\Gr_2^+(H).
\]

Having determined the minimum set, we now
return to the bilinear form $B$. Let $u$
be a unit normal to $H$ and consider the
orthogonal decomposition
\[
 \Lambda^2\R^N=\Lambda^2 H\oplus(u\wedge H).
\]
Since the quadratic form of $B$ vanishes
on all simple bivectors in $\Lambda^2 H$,
our initial polarization argument shows
that its restriction to $\Lambda^2 H$
is given by a four-form on $H$.
To determine the mixed terms of $B$ with
respect to the above decomposition, let
$x,y\in H$ and consider the variations
of $x\wedge y$ through the simple bivectors
$(x+s u)\wedge y$ and $x\wedge(y+s u)$.
Since the quadratic form is nonnegative
on simple bivectors and vanishes at
$x\wedge y$, its derivative along both
variations vanishes at $s=0$. Hence
\[
 B(x\wedge y,u\wedge y)
 =B(x\wedge y,u\wedge x)=0.
\]
It follows that the trilinear form given by
\[
 (x,y,w)\longmapsto B(x\wedge y,u\wedge w)
\]
vanishes whenever two of its arguments
coincide. By polarization, it is therefore
alternating and defines a three-form on
$H$.
Together with the four-form already
obtained on $H$, this three-form determines
a four-form $\omega$ on $\R^N$ by
prescribing the restriction of $\omega$
to $H$ and its values
\[
 \omega(x,y,u,w)=B(x\wedge y,u\wedge w)
\]
for $x,y,w\in H$.
By construction, subtracting the bilinear
form associated with $T_\omega$ from $B$
eliminates both the restriction to
$\Lambda^2 H$ and the mixed terms.
Moreover, since the quadratic form of
$T_\omega$ vanishes on simple bivectors,
this subtraction does not change the
function on $O_N$.
It thus remains to determine the
self-adjoint operator $R$ on $u\wedge H$
associated with the remaining block.
This operator is positive definite,
since every nonzero vector in $u\wedge H$
represents a plane which is not contained
in $H$ and therefore does not belong to
$F$.

Every unit eigenvector of $R$ is also
an eigenvector of the remaining operator
on $\Lambda^2\R^N$ and hence a critical
point of its quadratic form on the unit
sphere. Since such an eigenvector is
simple, it is also a critical point of
the restriction to $O_N$.
Moreover, its corresponding plane
contains $u$ and therefore does not
belong to the minimum set $F$.
As the function has precisely two
critical components by
Proposition~\ref{even-grassmann}, every such
eigenvector must belong to the maximum
set. In particular, all eigenvalues
of $R$ coincide. Thus the remaining
operator on $\Lambda^2\R^N$ is a scalar
multiple of $\Pi_{u\wedge H}$.
Restoring the subtracted constant and
the original sign now gives the
representation \eqref{planesreconstruction}.

Conversely, an operator of the form
\eqref{planesreconstruction} gives rise
to the function
\[
 E\longmapsto c+r|\Pi_Eu|^2
\]
on $O_N$. For $r=0$ this function is
constant and thus perfect Morse--Bott.
If $r\ne0$, then $N$ is even and,
by changing the sign of the function
if necessary, we may assume that $r>0$.

Under the usual identification of
$T_EO_N$ with $\Hom(E,E^\perp)$,
the differential of this function
in the direction of $Z$ is given by
\[
 2r\langle Z\Pi_Eu,\Pi_{E^\perp}u\rangle .
\]
This follows by differentiating the
squared components of $u$ with
respect to a moving orthonormal
frame of $E$. Since $Z$ is arbitrary,
the differential vanishes precisely
when one of the vectors $\Pi_Eu$
and $\Pi_{E^\perp}u$ is zero.
Thus the critical sets are the
Grassmannian $\Gr_2^+(u^\perp)$
of planes orthogonal to $u$ and the
sphere $S^{N-2}$ of oriented planes
containing $u$.

At a plane orthogonal to $u$,
differentiating the squared components
of $u$ in the moving frame twice gives
the Hessian
\[
 Z\longmapsto 2r|Z^*u|^2.
\]
Its kernel consists precisely of
those $Z$ whose images are orthogonal
to $u$, which is the tangent space
to $\Gr_2^+(u^\perp)$.

Similarly, at a plane containing $u$,
we use the identity
$|\Pi_Eu|^2=1-|\Pi_{E^\perp}u|^2$
to obtain the Hessian
\[
 Z\longmapsto -2r|Zu|^2.
\]
Its kernel consists of those maps
which vanish on $u$ and hence is the
tangent space to the sphere of
oriented planes containing $u$.
We have thus shown that the function
is Morse--Bott, with the minimum
manifold having index zero and the
maximum manifold having index $N-2$.

To see that it is also perfect, recall
from the proof of Proposition~\ref{even-grassmann}
that the total Betti number of $O_N$
is $N$ and that of $\Gr_2^+(u^\perp)$
is $N-2$. Since the other critical
manifold is a sphere, the sum of the
Betti numbers of the two critical
manifolds equals that of $O_N$.
By the Morse--Bott inequalities,
equality must therefore hold in
every degree, proving perfection.
\end{proof}

A second way in which a quadratic form arises on $O_N$ is by taking
the trace of the compression of an operator on $\R^N$ to the variable
plane. For these functions the four-form ambiguity disappears.

\begin{corollary}\label{trace-test}
Let $S$ be a symmetric operator on $\R^N$ with $N\geq5$. Then the function
$E\mapsto\tr(S\Pi_E)$ on $O_N$ is perfect Morse--Bott over $\Z_2$
if and only if
\[
 S=\frac{c}{2}I+r\Pi_{\R u}
\]
for a unit vector $u$ and real numbers $c,r$, where $r=0$ for odd $N$.
\end{corollary}

\begin{proof}
The self-adjoint operator on $\Lambda^2\R^N$
defined by
\[
 x\wedge y\longmapsto Sx\wedge y+x\wedge Sy
\]
has quadratic form
$\langle Sx,x\rangle+\langle Sy,y\rangle$
on the unit bivector corresponding to an
oriented orthonormal basis $(x,y)$ of $E$.
This expression is precisely $\tr(S\Pi_E)$.
By Theorem~\ref{form-reconstruction}, the function is
therefore perfect Morse--Bott if and only
if it has the form $c+r|\Pi_Eu|^2$ with
$r=0$ for odd $N$.
In this case, the symmetric operator
$S-(c/2)I-r\Pi_{\R u}$ has trace zero on
every two-plane. Considering the planes
spanned by pairs of vectors in an
orthonormal eigenbasis of this operator,
we see that any two distinct eigenvectors
in this basis have eigenvalues whose sum
is zero. Since there are at least three
such eigenvectors and the sum of any
two of their eigenvalues is zero, all
eigenvalues must vanish. This proves
the required representation of $S$.
Conversely, an operator of this form
gives rise to the function
$c+r|\Pi_Eu|^2$, which is perfect
Morse--Bott by Theorem~\ref{form-reconstruction}.
\end{proof}

\section{Perfection on every adjoint orbit}\label{allorbits}

In view of Theorem~\ref{quadratic-forms}, a natural question
is whether the remaining freedom in the metric operator can
be further restricted by requiring the metric quadratic form
to be perfect Morse--Bott on other adjoint orbits.
We will show that even perfection on every adjoint orbit
does not imply pointwise tautness by constructing a family
of examples on $\Sp(2)$.

The exceptional isomorphism $\spp(2)\cong\so(5)$ provides
two useful descriptions of the metric operator in these
examples. In the bivector description, we will see that
the restrictions of the metric quadratic form to the
adjoint orbits are either constant or, up to an additive
constant, multiples of a height function pulled back
from $S^4$. In the quaternionic description, we can use
the return map comparison discussed in
Section~\ref{returnreview} to show that the metrics
are not pointwise taut.
We first describe the correspondence between these two
representations of the Lie algebra.

To describe the off-diagonal directions in $\spp(2)$, we put
$Y_z=\left(\begin{smallmatrix}0&z\\-\bar z&0\end{smallmatrix}\right)$
for $z\in\HH$.

\begin{lemma}\label{B6v}
The action of $\Sp(2)$ by conjugation on the traceless Hermitian
quaternionic $2\times2$ matrices induces a double covering of
$\SO(5)$. Under the resulting identification
$\spp(2)\cong\so(5)\cong\Lambda^2\R^5$ the orbit
\[
 N=\{X\in\spp(2)\mid X^2=-I\}
\]
corresponds to the simple bivectors of length two, with $X\mapsto-X$
corresponding to reversal of orientation of the plane. If $e_5$ is
the unit diagonal matrix direction, the diagonal summands $\spp(1)$
correspond, up to order, to the self-dual and anti-self-dual summands
of $\Lambda^2 e_5^\perp$, whereas the off-diagonal space of the $Y_z$
corresponds to $e_5\wedge e_5^\perp$.
\end{lemma}

\begin{proof}
The real vector space in question consists of the matrices
\[
 U(a,z)=\begin{pmatrix}a&z\\\bar z&-a\end{pmatrix}
\]
with $a\in\R$ and $z\in\HH$.
Conjugation by a quaternionic unitary matrix preserves this space,
since it preserves the real part of the trace and commutes with
taking adjoints. As $U(a,z)^2=(a^2+|z|^2)I$, it preserves the
Euclidean norm with square $a^2+|z|^2$. The group is connected, so the image
lies in $\SO(5)$. A matrix acting trivially commutes with
$e_5=U(1,0)$ and is therefore diagonal. If its diagonal entries are
$b_1,b_2$, commutation with $U(0,z)$ for every $z$ requires
$b_1z=zb_2$. Taking $z=1$ gives $b_1=b_2$, and then this unit
quaternion is real. Hence the kernel is $\{\pm I\}$. Both groups
have dimension ten, so the image is open and is all of $\SO(5)$.

Every $X\in N$ is conjugate to $\diag(i,i)$ for a fixed imaginary
quaternionic unit $i$. Indeed, by the spectral description used in
the proof of \cite[Corollary~7.3]{Geometry}, the complex eigenvalues are
$\ii$ and $-\ii$ and right multiplication by a unit quaternion
anticommuting with $i$ interchanges their eigenspaces. An orthonormal
quaternionic basis can therefore be chosen in which $X=\diag(i,i)$.
To identify its corresponding bivector, we differentiate the
conjugation action of $\exp(s\diag(i,i))$ on the space of matrices
$U(a,z)$. It fixes the diagonal direction and acts on the remaining
four coordinates by the infinitesimal transformation
\[
 z\longmapsto iz-zi.
\]
On $\operatorname{span}_{\R}\{1,i\}$ it vanishes, and on the
orthogonal complement it equals twice left multiplication by $i$.
It is therefore a rotation generator in a two-plane with angular
speed two. Equivariance and the surjectivity of the covering identify
the orbit $N$ with $2O_5$, with negation corresponding to orientation
reversal of the plane.

The stabilizer of $e_5$ in $\Sp(2)$ consists of the diagonal
matrices, and its Lie algebra maps onto $\so(e_5^\perp)$.
With respect to a choice of orientation of $e_5^\perp$,
the Hodge star decomposes $\Lambda^2 e_5^\perp$ into
its two three-dimensional eigenspaces with eigenvalues
$1$ and $-1$, called the self-dual and anti-self-dual
summands, respectively. Since both summands are invariant
under $\SO(e_5^\perp)$, they correspond to ideals in
$\so(e_5^\perp)$. As the stabilizer algebra is the sum
of two simple three-dimensional ideals, these must be
the images of the diagonal copies of $\spp(1)$ in some
order. 
Finally the two invariant inner products on $\spp(2)$, one obtained from the
bivectors and the other given by $-\operatorname{Re}\tr(XY)$, are
proportional by simplicity. Thus the orthogonal complement of the
diagonal algebra, consisting of the $Y_z$, maps onto
$e_5\wedge e_5^\perp$.
\end{proof}

\begin{example}\label{B6example}
Choose an oriented orthonormal basis of $\R^5$ with last vector $e_5$
as above, and let $e^{1234}$ be the volume form of the first four
coordinate directions, extended by zero on $e_5$. Take the inner product
$Q$ induced by $\Lambda^2\R^5$ and choose constants $c$ and $d$
with $0<|d|<c$. For $\omega=d\,e^{1234}$ define
\[
 P=cI+T_\omega.
\]
By \eqref{planesfourform}, $T_\omega$ acts on
$\Lambda^2 e_5^\perp$ as $d$ times the Hodge star
with respect to the orientation determined by $e^{1234}$
and vanishes on $e_5\wedge e_5^\perp$.
Thus the eigenvalues of $P$ are $c+d$, $c-d$ and $c$.
Our choice of $c$ and $d$ therefore ensures that $P$
is positive definite and defines a left invariant
metric $g$ on $\Sp(2)$.

To study the restriction of $q_P$ to an adjoint orbit,
we now use the Hodge star on $\R^5$.
Since the four-form $e^{1234}$ corresponds to $*e_5$
under the Euclidean identification of forms and
multivectors, we obtain from \eqref{planesfourform}
\begin{equation}\label{returnheight}
 q_P(X)=c|X|^2+d\langle *(X\wedge X),e_5\rangle .
\end{equation} 
Since the norm
is constant on every adjoint orbit and $X\wedge X=0$ for a
bivector of rank at most two, $q_P$ is constant on the zero orbit
and every rank two orbit. On any rank four orbit
$\OO$, the vector $*(X\wedge X)$ is nonzero and of constant length.
Indeed, in an adapted orthonormal frame $(f_1,\ldots,f_5)$ the
bivector $X$ has the form $a\,f_1\wedge f_2+b\,f_3\wedge f_4$ with $ab\ne0$, so that
$|X\wedge X|=2|ab|$. The map
\[
 \rho\colon\OO\longrightarrow S^4
 \quad\text{given by}\quad
 X\longmapsto\frac{*(X\wedge X)}{|X\wedge X|}
\]
is $\SO(5)$-equivariant and hence surjective, since
$\SO(5)$ acts transitively on $S^4$. Differentiating
the equivariance relation shows that the image of
the differential of $\rho$ contains all tangent
vectors to $S^4$ arising from the infinitesimal
action of $\SO(5)$. Since these span the tangent
space at every point of $S^4$, the map $\rho$ is
a submersion.

For $n\in S^4$, the fiber of $\rho$ is a single orbit of the stabilizer
$\SO(n^\perp)$. Indeed, any rotation taking one point of the fiber to
another fixes $n$ by equivariance. The normal form for $X$ shows that its kernel, viewed as a skew
operator on $\R^5$, is the line spanned by $n$. Thus the fiber
lies in $\Lambda^2 n^\perp$. In this four-dimensional
orthogonal complement write $X=X_++X_-$ in the two Hodge summands.
The group $\SO(n^\perp)$ induces the full product of the rotation
groups of these two summands. To see this, its differential is the
adjoint action of the two ideals on themselves, each acting trivially
on the other. Each action has zero infinitesimal kernel on its own
ideal and the dimensions are three, which gives surjectivity by
connectedness. The fiber is therefore the product of the spheres
of radii $|X_+|$ and $|X_-|$, with a point for a zero component.
In the normal form above these radii are
$|a+b|/\sqrt2$ and $|a-b|/\sqrt2$ up to order. Consequently the fiber is diffeomorphic to $S^2$ when the two
angular speeds have equal magnitude and to $S^2\times S^2$
otherwise.
By \eqref{returnheight}, the restriction to $\OO$ differs by an
additive constant from the pullback of a nonzero multiple of the
height in direction $e_5$. Since $\rho$ is a submersion, the differential of the
pullback vanishes precisely when the differential of the
height on $S^4$ vanishes. Thus its critical manifolds are
the two fibers over the poles. Along a fiber over a pole the Hessian of the pullback is
the Hessian of the height composed with the differential of $\rho$
in both arguments, so its kernel is precisely the tangent space to
the fiber. The indices are zero and four, and both fibers have only even
homology. Consequently the relative groups of the two Morse--Bott
attachments over $\Z_2$ are concentrated in even degrees and the
filtration is perfect.

It remains to show that the metrics constructed above
are not pointwise taut. To this end we return to the
quaternionic description of the metric operator.
By Lemma~\ref{B6v}, after possibly interchanging the
two diagonal summands, $P$ acts on them by
$\alpha=c+d$ and $\beta=c-d$, respectively, and on
the off-diagonal space by their arithmetic mean
$c=(\alpha+\beta)/2$. Thus in quaternionic coordinates
we have
\[
 PY=\tfrac12(LY+YL),
\]
where $L=\diag(\alpha,\beta)$.

Let $i$ and $j$ be orthogonal imaginary unit quaternions
and consider the family
\[
 X_t=\begin{pmatrix}
 ti&\sqrt{1-t^2}\,j\\
 \sqrt{1-t^2}\,j&ti
 \end{pmatrix}
 \qquad\text{for }0\leq t\leq1.
\]
Since $i$ and $j$ anticommute, we have $X_t^2=-I$
and hence
\[
 [PX_t,X_t]=\tfrac12[L,X_t^2]=0.
\]
Thus every $X_t$ is stationary and the corresponding
one-parameter subgroup is given by
\[
 \exp_{\Sp(2)}(sX_t)=(\cos s)I+(\sin s)X_t.
\]
In particular, these geodesics all have period $2\pi$.
This is precisely the family considered in
\cite[Proposition~5.5]{Geometry} for the real
two-plane $\operatorname{span}_{\R}\{1,i\}$ in the
off-diagonal coordinates. The calculation in the
proof of that proposition shows that the spectrum
of the return map along the corresponding geodesic
contains the eigenvalues
\[
 \exp(\pm4\pi\ii d t/c).
\]
Since $d\ne0$, these eigenvalues describe a nontrivial
arc on the unit circle as $t$ varies.
By the return spectrum obstruction recalled in
Section~\ref{returnreview}, this is incompatible
with pointwise tautness. Thus the metrics constructed
above are not pointwise taut, even though their
metric quadratic forms are perfect Morse--Bott
on every adjoint orbit.
\end{example}

\section*{Outline of the proof of Theorem~\ref{low-rank}}

In the proof of Theorem~\ref{low-rank}, we combine
the restrictions on the metric operator arising from
perfection on adjoint orbits with information about
the linearized geodesic flow, as discussed in
Section~\ref{sec:energy}. For the cases of $\SU(3)$
and $\Sp(3)$, we will also make essential use of the
geometry of the first critical manifold established
in our companion paper \cite{Geometry} and of the
quadratic forms obtained by varying the common
endpoint of a family of geodesics
(see \cite[Section~10]{Geometry}).

The simplest case is that of a three-dimensional simple Lie
algebra. Here perfection on the two-sphere and the symmetry
under negation force the quadratic form to be constant
(\cite[Lemma~4.2]{Geometry}). In higher rank, however, we will encounter fixed point
groups whose Lie algebras consist of two such simple ideals.
Even if the metric induced on each ideal is biinvariant,
the two ideals need not be orthogonal with respect to the
metric. We therefore first determine the possible couplings
between these ideals in Proposition~\ref{two-factors}.

The Grassmannians of oriented two-planes provide another
family of adjoint orbits on which perfection gives
particularly strong restrictions on the metric operator.
The classification in Theorem~\ref{quadratic-forms}
allows us to determine its form up to certain remaining
terms for $\Sp(2)$, $\SU(4)$ and $\Spin(7)$.
In the case of $\Sp(2)$, the example constructed in
Section~\ref{allorbits} shows why we need information
beyond perfection on adjoint orbits. A comparison of
the return maps along stationary geodesics eliminates
the remaining four-form ambiguity
(Proposition~\ref{symplectic-two}).
For $\SU(4)$ and $\Spin(7)$ we find isometries whose
fixed point groups allow us to apply the result for two
three-dimensional simple ideals
(Propositions~\ref{unitary-four} and~\ref{spin-seven}).
In type $G_2$, the action on two-frames enables us to
identify the Grassmannian of oriented two-planes in
$\R^7$ with a suitable adjoint orbit. Perfection then
implies constancy of the metric quadratic form on this
orbit, which in turn determines the metric operator
on the entire Lie algebra
(Proposition~\ref{exceptional-two}).

The cases of $\SU(3)$ and $\Sp(3)$ require more detailed
information about the critical manifolds of the based
energy. One ingredient common to both proofs is the study
of a critical manifold consisting of the sphere in a long
root subalgebra on which the metric operator is scalar.
Under a suitable index assumption, varying the common
endpoint of these loops over the full period allows us
to establish invariance of the quadratic form obtained
by minimizing over the centralizer of the root subalgebra
(Lemma~\ref{sphere-schur}).
In $\SU(3)$ this information, together with a comparison
of the quadratic forms obtained by varying the midpoint,
allows us to determine the metric operator.

Before turning to $\Sp(3)$, we continue the study of the
first critical manifold from our companion paper for all
symplectic groups $\Sp(n)$. We show that this manifold
consists precisely of the complex lines in a quaternionic
subspace $W\subset\HH^n$ and that the corresponding
subgroup $\Sp(W)$ is totally geodesic with a biinvariant
induced metric (Theorem~\ref{symplectic-support}).
Although this describes the metric on the subgroup,
the ambient metric operator may still couple its Lie
algebra to the remaining directions. In $\Sp(3)$ we
eliminate these couplings by comparing geodesic families
associated with different quaternionic lines.
If $W$ consists of just one quaternionic line, we first
need to find a suitable second sphere of geodesic loops
at a higher critical level.

We give more detailed outlines of the proofs for
$\SU(3)$ and $\Sp(3)$ immediately before the respective
arguments.

\section{The proof in low rank}\label{sec:rank-start}

\subsection{The simple groups}

By the classification of compact simple Lie algebras,
the only simply connected compact simple group of rank one
is $\SU(2)$. In rank two we have $\SU(3)$, $\Sp(2)$ and $G_2$,
and in rank three we have $\SU(4)$, $\Spin(7)$ and $\Sp(3)$.
We first consider these simply connected groups and return
to the general case in Section~\ref{globalforms}.

When using an orthogonal representation of one of these
groups, we will need to distinguish the period of a
one-parameter subgroup in the group itself from that
of its image under the representation.
We begin with the five cases that can be handled without
identifying the first critical manifold. For several of
these cases it is useful to study a product of two
three-dimensional simple groups first.

\subsection{Two factors}
We identify $\SU(2)$ with the unit quaternions and its Lie algebra
with $\operatorname{Im}\HH$, equipped with the ordinary Euclidean
inner product. Thus $[x,y]=xy-yx$ and $\exp_{\SU(2)}(\pi x)=-1$ for
$|x|=1$. We use this normalization on both factors.

By \cite[Lemma~4.2]{Geometry}, the two diagonal blocks
of the metric operator are scalar. In the next
proposition we determine the possible mixed blocks.
Perfection of the restriction of the quadratic form
to a suitable adjoint orbit first allows us to make
the mixed block scalar by applying automorphisms of
the factors. By studying the differential of the
Riemannian exponential we can then determine which
of these couplings are compatible with even
multiplicities of the conjugate points.

\begin{proposition}\label{two-factors}
Let $g$ be a pointwise taut left invariant metric on
$\SU(2)^2$. Then, after applying automorphisms of
the two factors, the metric at the identity has
the positive definite matrix
\begin{equation}\label{small:gram}
 \begin{pmatrix}aI&tI\\tI&dI\end{pmatrix}
 \qquad\text{with}\qquad t(a+t)(d+t)=0.
\end{equation}
In particular, if $a=d$, the two ideals are orthogonal.
Moreover, if the three blocks of the metric operator
are already scalar in the indicated Lie algebra
coordinates, even multiplicity of all conjugate points
suffices to obtain the equation in \eqref{small:gram}.
\end{proposition}

\begin{proof}
By \cite[Lemma~4.2]{Geometry} the squared norm takes the form
\[
          a|x|^2+2\langle Kx,y\rangle+d|y|^2
\]
for a linear map $K$ between the two copies of $\operatorname{Im}\HH$.
Suppose $K\ne 0$. Since the product of unit spheres is a single adjoint orbit with
common period $2\pi$, we can restrict $q_P$ to this orbit, where it differs from
$2\langle Kx,y\rangle$ by a constant. If the largest singular value
$\kappa$ of $K$ has multiplicity $m$, equality in
\[
                   \langle Kx,y\rangle\le |Kx|\le\kappa
\]
holds precisely for $x$ on the unit sphere of the
$\kappa^2$-eigenspace of $K^*K$ and $y=Kx/\kappa$. This describes
the entire maximum as a sphere of dimension $m-1$. By \cite[Proposition~3.1]{Geometry}
and \cite[Lemma~4.1]{Geometry} it is connected and has homology only in even degrees.
Here $1\le m\le3$. If $m=1$ the maximum is a disconnected
zero-sphere, while $m=2$ would give a circle with odd homology.
Thus $m=3$. The equality $K^*K=\kappa^2 I$ then gives
$K=\kappa U$ with $U$ orthogonal. Set
$t=\kappa\det U$. Then $K/t$ is a rotation and so is realized
by conjugation in $\SU(2)$. Changing the second coordinate by this
rotation gives the claimed scalar blocks. For $K=0$ we take $t=0$.

It remains to determine the possible values of $t$. We will find
a conjugate point of multiplicity one whenever all three factors
in the equation are nonzero. We use initial momenta $(x,y)$ in
place of initial velocities. With $\Delta=ad-t^2>0$ write
\[
    \begin{pmatrix}a&t\\t&d\end{pmatrix}^{-1}
      =\begin{pmatrix}\alpha&b\\b&\delta\end{pmatrix}
      =\frac{1}{\Delta}\begin{pmatrix}d&-t\\-t&a\end{pmatrix}.
\]
Thus the initial velocity translated to the identity is
$(\alpha x+by,bx+\delta y)$. This linear change of variables
is invertible. Let $x_s$ and $y_s$ denote the momenta at time $s$,
translated to the identity by left translation.
The two Euler equations are
\[
 \dot x_s=[x_s,\alpha x_s+b y_s]=b[x_s,y_s]
 \quad\text{and}\quad
 \dot y_s=[y_s,b x_s+\delta y_s]=b[y_s,x_s].
\]
Adding these equations shows that $x_s+y_s=x+y$ is constant.
Hence, with $Z=b(x+y)$, both equations can be integrated by
the adjoint action of the same one-parameter subgroup, giving
\[
          x_s=\Ad_{\exp(-sZ)}x\qquad\text{and}\qquad
          y_s=\Ad_{\exp(-sZ)}y .
\]
The geodesic starting at the identity is therefore
\begin{equation}\label{small:products}
        \big(\exp(s(\alpha-b)x)\exp(sZ),
                 \exp(s(\delta-b)y)\exp(sZ)\big).
\end{equation}
Indeed, translating the velocities of the two components
to the identity by left translation gives
\[
 (\alpha-b)x_s+Z=\alpha x_s+b y_s
 \qquad\text{and}\qquad
 (\delta-b)y_s+Z=b x_s+\delta y_s,
\]
respectively. These are precisely the velocities
corresponding to the momenta $x_s$ and $y_s$.
Each exponential in \eqref{small:products} is the
group exponential. Evaluating the resulting geodesic
at $s=1$ gives the Riemannian exponential expressed
in terms of the initial momenta.

Suppose now that
\[
        b=-\frac t\Delta,\qquad \alpha-b=\frac{d+t}\Delta
            \quad\text{and}\quad \delta-b=\frac{a+t}\Delta
\]
are all nonzero. Choose $x,y$ with
$|(\alpha-b)x|=|(\delta-b)y|=\pi$. As the angle between $x$ and
$y$ varies in $(0,\pi)$, the length of $Z$ ranges over a nonempty
open interval. We may thus take $x,y$ linearly independent with
$|Z|\notin\pi\Z$.

The choice of this pair makes the first factors of both
components equal to the central element $-1$, while the
last factor has an invertible exponential differential. This
lets us compare the two endpoint equations through their common
last factor. We compute the kernel of the full endpoint
differential at the chosen pair. For an imaginary quaternion $z$ one has
\[
                 \exp z=\cos |z|+\frac{\sin |z|}{|z|}z .
\]
At $|z|=\pi$ the radial derivative has rank one and the angular
derivative is zero.
After translating the image of the differential back to the
identity by right translation, the differential is the orthogonal
projection onto $\R z$. At $Z$ it is invertible, since the radial
derivative has length one and the angular factor
$\sin|Z|/|Z|$ is nonzero. We denote the differential at $Z$,
translated back to the identity in the same way, by $D_Z$.
Both first factors
in \eqref{small:products} at $s=1$ equal $-1$. Hence conjugation
by either of them acts trivially on the variation of the common
last factor. For a variation $(v,w)$ of the initial momenta,
the differential of the endpoint map therefore
vanishes precisely when
\[
 \begin{aligned}
       (\alpha-b)\Pi_{\R x}v+D_Z\big(b(v+w)\big)&=0,\\
       (\delta-b)\Pi_{\R y}w+D_Z\big(b(v+w)\big)&=0 .
 \end{aligned}
\]
Since $x$ and $y$ are linearly independent, the common term,
which belongs to both $\R x$ and $\R y$, must vanish. As $D_Z$
is invertible and $b\ne0$, we obtain $w=-v$. The remaining
equations say that $v$ is perpendicular to both $x$ and $y$.
Conversely,
each such variation gives zero in both equations, so the kernel is exactly
\[
             \{(v,-v)\mid v\perp x\text{ and }v\perp y\}.
\]
Its dimension is one, contrary to even multiplicity of the conjugate
point, which holds for the metrics under consideration by the proof
of \cite[Proposition~2.3]{Geometry}.
This proves the equation. When $a=d$, positivity gives $|t|<a$, which leaves only $t=0$.
\end{proof}

\begin{remark}\label{coupling-remark}
The two possibilities with $t\ne 0$ occur. For instance, if
$t=-a$, positivity gives $d>a$ and the squared norm is
\[
                        a|x-y|^2+(d-a)|y|^2 .
\]
Give the two unit three-spheres their round metrics scaled by
$a$ and $d-a$. The diffeomorphism
$F(g,h)=(gh^{-1},h)$ pulls the product metric back to the
left invariant metric with this squared norm. Its differential
at the identity sends $(x,y)$ to $(x-y,y)$, and
\[
       F(kg,lh)=\big(k(gh^{-1})l^{-1},lh\big)
\]
shows that every left translation corresponds to a product isometry.
The round product is pointwise taut, since its product metric is
biinvariant. 
Interchanging the factors realizes $t=-d$.
Thus, when applying Proposition~\ref{two-factors}
with unequal diagonal entries, we will need to
verify that both row sums $a+t$ and $d+t$ of the
scalar block matrix are nonzero in order to
conclude that $t=0$.
In particular, every pointwise taut left invariant metric on
$\mathrm{SU}(2)\times\mathrm{SU}(2)$ is isometric, as a Riemannian
manifold, to a product of two round three-spheres, although it
need not be biinvariant with respect to the given group
multiplication.
\end{remark}

\section{Oriented planes in dimensions five and six}

Under the identification of $\Lambda^2 V$ with $\so(V)$
introduced above, the Euclidean inner product of bivectors
is given by $-\tr(XY)/2$. In each simple Lie algebra
considered below, we take this inner product for $Q$
in the corresponding orthogonal representation.
Rescaling $Q$ by a positive constant merely rescales
$P$ by the reciprocal constant.

For both $\Sp(2)$ and $\SU(4)$ we can identify an
adjoint orbit with the Grassmannian of oriented two-planes
$O_N=\Gr_2^+(\R^N)$. By Theorem~\ref{quadratic-forms},
the restriction of $q_P$ to this orbit determines the
metric operator up to a four-form and, in dimension six,
a possible additional projection term.
In dimension five the Hodge dual of a nonzero four-form
determines a distinguished axis, relative to which we
can describe a suitable family of stationary geodesics.
In dimension six the Hodge dual is a two-form, which
we will use to construct an isometry whose fixed point
group has two three-dimensional simple ideals.

\begin{proposition}\label{symplectic-two}
Every pointwise taut left invariant metric on $\Sp(2)$ is biinvariant.
\end{proposition}

\begin{proof}
By Lemma~\ref{B6v}, the action of $\Sp(2)$ on the
five-dimensional Euclidean space $V$ of traceless
Hermitian quaternionic $2\times2$ matrices induces
a double covering of $\SO(V)$. We use the resulting
identification of $\spp(2)$ with $\Lambda^2 V$.
A simple unit bivector rotates its plane through angle $2\pi$ in
time $2\pi$ in $\SO(V)$. Consequently, $4\pi$ is a common period
in $\Sp(2)$.
Thus all elements of $O_5$ become integral generators
after multiplication by the same nonzero scalar.
By \cite[Proposition~3.1]{Geometry}, the restriction of
$q_P$ to $O_5$ is therefore perfect Morse--Bott.
Since this restriction is invariant under change of
orientation and $5$ is odd,
Proposition~\ref{even-grassmann} implies that it is
constant. By Theorem~\ref{form-reconstruction} we then obtain
\[
                           P=cI+T_\omega .
\]
The constant $c$ is positive by evaluation on a simple unit bivector.
The ambiguity left by this argument is genuine,
as Example~\ref{B6example} shows that perfection
on every adjoint orbit still allows a nonzero
four-form. We can now use that example to exclude
this remaining possibility.

Indeed, suppose that $\omega\ne0$. Identifying
forms and multivectors by the Euclidean inner
product, we may choose the unit vector in the
direction of $*\omega$ as the diagonal axis $e_5$
in the quaternionic representation of Lemma~\ref{B6v}.
This choice is possible since $\Sp(2)$ acts
transitively on the unit sphere of $V$.
With respect to an oriented orthonormal basis
extending $e_5$, the four-form is then of the form
$\omega=d\,e^{1234}$ for some $d\ne0$.
Moreover, positive definiteness of $P$ implies
$|d|<c$, since its eigenvalues on the two Hodge
summands of $\Lambda^2 e_5^\perp$ are $c+d$
and $c-d$, respectively.

Thus the metric belongs to the family constructed
in Example~\ref{B6example}, none of whose members
is pointwise taut. This contradiction shows that
$\omega=0$ and hence $P=cI$.
\end{proof}

In dimension six the Grassmannian result allows a further
projection term as well as a four-form. We will exploit the
normal form of the Hodge dual two-form to find an involutive
isometry, and then apply Proposition~\ref{two-factors} to its fixed
point group. The equality of the two diagonal coefficients
there will rule out their mixed term.

\begin{proposition}\label{unitary-four}
Every pointwise taut left invariant metric on $\SU(4)$ is biinvariant.
\end{proposition}

\begin{proof}
Using $\SU(4)\cong\Spin(6)$, we identify the Lie algebra with
$\Lambda^2 V$ for $V=\R^6$. The double covering of $\SO(V)$ gives
the common period $4\pi$ on $O_6$, just as in dimension five.
Consequently, \cite[Proposition~3.1]{Geometry} and Theorem~\ref{form-reconstruction} give a two-form $\beta$,
a unit vector $u$ and real numbers $c,r$ such that
\begin{equation}\label{small:su4}
                  P=cI+T_{*\beta}+r\Pi_{u\wedge u^\perp}.
\end{equation}
If $r=0$, we may choose $u$ arbitrarily. We seek an orthogonal
involution $S$ of $V$ whose two eigenspaces have dimension three,
which fixes $u$ and satisfies $S\beta=-\beta$. Such an involution reverses orientation, and the condition on
$\beta$ then implies that
$S(*\beta)=(\det S)*(S\beta)=*\beta$.

Write $\beta=u\wedge w+\alpha$ with $w\in u^\perp$ and
$\alpha\in\Lambda^2u^\perp$. By the normal form for a skew-adjoint operator we can decompose
$u^\perp$ orthogonally into $k$ two-planes on which $\alpha$ is
nonzero and its kernel. Since $\dim u^\perp=5$, we have
$0\le k\le 2$. On each of the $k$ planes take a reflection
whose negative line contains the projection of $w$ to that plane.
Any line will do when the projection is zero. In the kernel, of
dimension $5-2k$, take a subspace of dimension $3-k$ containing
the kernel projection of $w$. This is possible since
$1\le 3-k\le 5-2k$. Act by $-I$ on that subspace and by $I$ on
its orthogonal complement in the kernel. Extending by $Su=u$
gives three negative directions. The reflections negate every
nonzero plane summand of $\alpha$, and $Sw=-w$, as required.

Under the identification with skew-adjoint
endomorphisms, the action of $\Lambda^2 S$ is
conjugation by $S$ and thus defines an involutive
Lie algebra automorphism of $\so(6)$.
Since $S(*\beta)=*\beta$ and $Su=u$, this automorphism
commutes with each term of the metric operator
in \eqref{small:su4} and therefore preserves $g_e$.
As $\SU(4)$ is simply connected, it integrates to
an involutive automorphism of $\SU(4)$, which is
an isometry by left invariance of the metric.

Let $L_+$ and $L_-$ be the eigenspaces of $S$. The fixed point
group has Lie algebra
\[
                 \Lambda^2 L_+\oplus\Lambda^2 L_- ,
\]
since the remaining summand $L_+\wedge L_-$ has eigenvalue $-1$.
By \cite[Proposition~3.4]{Geometry} the identity component of the fixed point group
inherits pointwise tautness and so does its Riemannian universal
cover $\SU(2)^2$. We can now apply \cite[Lemma~4.2]{Geometry} to the two
ideals of this cover.

The restriction of $*\beta$ to either three-space is zero.
Thus the compression of $T_{*\beta}$ to either ideal vanishes.
On $\Lambda^2L_+$ the last projection in \eqref{small:su4} has
image $u\wedge(L_+\cap u^\perp)$ of dimension two, with the
one-dimensional kernel $\Lambda^2(L_+\cap u^\perp)$. Scalarity
of the compression to this ideal gives $r=0$. Both restrictions
are now $c$ times the same standard inner product. More explicitly,
on either oriented three-space the map from imaginary quaternions
to skew endomorphisms given in oriented orthonormal coordinates
by $x\mapsto (v\mapsto 2x\times v)$ preserves the bracket and
multiplies squared norms by four. Thus the two diagonal entries
in the normalization of Proposition~\ref{two-factors} are equal. That
proposition implies that the mixed term between the ideals
vanishes.

It remains to show that $\beta=0$. Since $S\beta=-\beta$,
we have $\beta\in L_+\wedge L_-$. As both eigenspaces
of $S$ have dimension three, the Hodge star maps
$L_+\wedge L_-$ isomorphically onto
$(\Lambda^2 L_+)\wedge(\Lambda^2 L_-)$. Indeed, it
maps the wedge of one basis vector from each
eigenspace, up to sign, to the wedge of the remaining
two basis vectors from each eigenspace.
Consequently, $*\beta$ is determined by its values
on pairs of vectors from $L_+$ and pairs of vectors
from $L_-$.
Since the mixed block between $\Lambda^2 L_+$
and $\Lambda^2 L_-$ vanishes, we have
\[
 \langle T_{*\beta}(x\wedge y),z\wedge w\rangle
 =(*\beta)(x,y,z,w)=0
\]
for all $x,y\in L_+$ and $z,w\in L_-$.
Thus $*\beta=0$ and hence $\beta=0$, proving that
$P=cI$.
\end{proof}

\section{Two-frame actions and the group of type \texorpdfstring{$G_2$}{G2}}

In the preceding section we used isomorphisms of Lie
algebras to identify Grassmannians of oriented two-planes
with adjoint orbits. We will now obtain such identifications
for two further groups acting orthogonally on Euclidean
spaces by projecting the unit bivectors representing
oriented two-planes onto the image of the corresponding
Lie algebra.
To apply our results on the Grassmannian, we need to show
that this projection defines a diffeomorphism onto an
adjoint orbit whose elements generate periodic one-parameter
subgroups of a common period.

We will establish this for $G_2$ acting on $\R^7$ and
for the spin representation of $\Spin(7)$ on $\R^8$.
Both representations can be studied using the same
Clifford multiplication.

\subsection{The real spin representation}
We put $V=\R^7$ and $\Delta=\R^8$ and denote the vector
representation $\Spin(7)\to\SO(V)$ by $\pi_V$.
As before we identify $\mathfrak{spin}(7)$ with $\Lambda^2V$
by the differential of this covering.

\begin{lemma}\label{two-frames}
There is a linear map $z\mapsto J_z$ from $V$ to $\so(\Delta)$
satisfying
\begin{equation}\label{small:clifford}
          J_zJ_w+J_wJ_z=-2\langle z,w\rangle I
\end{equation}
such that the map
\[
     \rho(x\wedge y)=\tfrac14(J_xJ_y-J_yJ_x)
\]
is an isometric Lie algebra embedding into $\so(\Delta)$, with
inner product $-\tr(AB)/2$ on the latter. It integrates to a
representation $\widetilde\rho$ of $\Spin(7)$ with finite kernel
satisfying
\begin{equation}\label{small:equiv}
   \widetilde\rho(g)J_z\widetilde\rho(g)^{-1}=J_{\pi_V(g)z}.
\end{equation}
Moreover, the action of this representation on ordered orthonormal
two-frames in $\Delta$ is transitive. For a unit spinor $\chi$ the identity component of
its stabilizer acts transitively on ordered orthonormal two-frames
in $V$ and has Lie algebra of type $G_2$.
\end{lemma}

\begin{proof}
For completeness, we construct the Clifford multiplication
explicitly. Identify $\Delta$ with $\R^2\otimes\R^2\otimes\R^2$
and put
\[
 A=\begin{pmatrix}0&1\\-1&0\end{pmatrix},\quad
 B=\begin{pmatrix}0&1\\1&0\end{pmatrix}
 \quad\text{and}\quad
 C=\begin{pmatrix}1&0\\0&-1\end{pmatrix}.
\]
Let $(e_1,\ldots,e_7)$ be an orthonormal basis of $V$.
We define the endomorphisms $J_i:=J_{e_i}$ for
$i=1,\ldots,7$ by the ordered list
\[
 AII,\quad CAI,\quad CCA,\quad CBA,\quad BIA,\quad BAB,\quad BAC,
\]
where the juxtaposition of three letters denotes their
tensor product and $I$ is the identity of $\R^2$.
There is one skew factor $A$ in each product. The other factors
are symmetric involutions, so $J_i^t=-J_i$ and $J_i^2=-I$.
Any two distinct matrices among $A,B,C$ anticommute. For two
different products in the list there is exactly one position with
distinct nonidentity factors, except when one product is from
$\{CCA,CBA\}$ and the other from $\{BAB,BAC\}$. In these last
pairs all three positions have this property. Thus $J_i$ and
$J_j$ anticommute for $i\ne j$. Linear extension gives
\eqref{small:clifford}.

For $i\ne j$ we have $\rho(e_i\wedge e_j)=J_iJ_j/2$ and
\[
       [J_iJ_j/2,J_k]=\delta_{ik}J_j-\delta_{jk}J_i .
\]
This is $J_{(e_i\wedge e_j)e_k}$ with our convention for rotations.
In particular, $[\rho(X),J_z]=J_{Xz}$. The derivation rule for the
commutator now gives
\[
   [\rho(X),\rho(x\wedge y)]
       =\rho(Xx\wedge y+x\wedge Xy)=\rho([X,x\wedge y]).
\]
To see that $\rho$ is isometric, observe that every nonempty
product of an even number of distinct generators has trace zero.
Conjugation by one of its generators changes the sign of the
product. For distinct pairs of indices in increasing order,
the product of the corresponding $J_iJ_j$ reduces up to sign to
such a monomial. Also $(J_iJ_j)^2=-I$ for $i\ne j$, and hence
$-\tr((J_iJ_j/2)^2)/2=1$. This proves the assertion on an
orthonormal basis of $\Lambda^2V$. Simple connectivity gives
the integrated representation, and injectivity of $\rho$ and
compactness of $\Spin(7)$ give finiteness of its kernel. The
commutator identity integrates to \eqref{small:equiv}.

To establish the transitivity assertions, we will show
that every infinitesimal motion of a unit spinor can be
realized by an element of $\so(V)$ fixing a prescribed
two-plane pointwise. This will allow us to modify an
element of $\so(V)$ so that it belongs to the stabilizer
algebra of the spinor without changing its action on
the given two-plane.

Fix a unit vector $\chi\in\Delta$.
By skew symmetry and the Clifford relation
\eqref{small:clifford}, the linear map
\[
 V\longrightarrow\chi^\perp
 \qquad\text{given by}\qquad z\longmapsto J_z\chi
\]
is an isometry onto $\chi^\perp$. Given any two-plane
$E$ in $V$, we will show that
\begin{equation}\label{small:frame}
                       \rho(\Lambda^2 E^\perp)\chi=\chi^\perp .
\end{equation}
Take a unit vector $z\in V$. Choose a unit vector $w$ satisfying
\[
                 w\perp E,\quad w\perp z\quad\text{and}\quad
                 J_wJ_z\chi\perp J_E\chi ,
\]
where $J_E\chi=\{J_v\chi\mid v\in E\}$. Before normalization these
are at most five homogeneous linear conditions on $w\in\R^7$.
Since $w\perp z$, the product $J_wJ_z$ is skew and orthogonal.
There is a unit vector $w'$ with $J_{w'}\chi=-J_wJ_z\chi$.
By construction $w'\perp E$, and
\[
             \langle w',w\rangle
                =-\langle J_wJ_z\chi,J_w\chi\rangle
                =-\langle J_z\chi,\chi\rangle=0 .
\]
We have found $w\wedge w'\in\Lambda^2 E^\perp$ with
$2\rho(w\wedge w')\chi=J_wJ_{w'}\chi=J_z\chi$. This proves
\eqref{small:frame}.

By \eqref{small:frame}, the differential of the orbit map at
the identity is onto $\chi^\perp=T_\chi S^7$. Hence the orbit
of $\chi$ is open in $S^7$. Since it is also compact and the
sphere is connected, it is all of $S^7$. The stabilizer has Lie algebra
\[
       \mathfrak h_\chi=\{X\in\so(V)\mid \rho(X)\chi=0\}
\]
of dimension $21-7=14$. Let $H_\chi$ be the identity component
of this stabilizer. Every tangent vector to the manifold of
orthonormal two-frames at $(x,y)$ is $(Xx,Xy)$ for some
$X\in\so(V)$, since $\SO(V)$ is transitive on the frame manifold.
Put $E=\langle x,y\rangle$. By \eqref{small:frame} there exists
$Y\in\Lambda^2 E^\perp$ with $\rho(Y)\chi=-\rho(X)\chi$.
Then $X+Y\in\mathfrak h_\chi$ and its action on the frame is
still $(Xx,Xy)$. Hence the $H_\chi$-orbit of the frame is open.
It is compact and the frame manifold is connected, being a
homogeneous space of $\SO(V)$. This proves transitivity on
two-frames in $V$. In particular, $H_\chi$ is transitive on the
unit sphere of $V$ and, by \eqref{small:equiv}, on the unit sphere
of $\chi^\perp$. Together with transitivity on the first spinor,
this gives transitivity of $\Spin(7)$ on two-frames in $\Delta$.

Finally the rank of $\mathfrak h_\chi$ is positive and at most
three since it is a compact subalgebra of $\so(7)$. The difference
between its dimension and its rank is the number of roots and
is even. Its rank is therefore two and it has twelve roots. The
only reduced crystallographic root system of rank at most two
with twelve roots is $G_2$. In particular, the roots span the
whole dual of a Cartan subalgebra and the center of the algebra
is zero. This identifies $\mathfrak h_\chi$.
\end{proof}

\subsection{The projected orbit in dimension seven}

We now use the transitivity of $G_2$ on orthonormal
two-frames in $\R^7$ to identify the Grassmannian of
oriented two-planes with an adjoint orbit.
Once we have shown that the elements of this orbit
are integral generators up to a common rescaling,
we can apply Proposition~\ref{even-grassmann} to
obtain constancy of the metric quadratic form on
the entire orbit.

\begin{proposition}\label{exceptional-two}
Every pointwise taut left invariant metric on the compact simply
connected group of type $G_2$ is biinvariant.
\end{proposition}

\begin{proof}
Fix $\chi$ as above. Write $G$ for the simply connected compact
group with Lie algebra $\mathfrak h_\chi$ and use its homomorphism
onto $H_\chi$ to act on $V$. Take $Q$ to be the restriction of the
inner product of $\Lambda^2V$ to $\mathfrak h_\chi$. Consider
\[
        m\colon O_7\longrightarrow\mathfrak h_\chi\qquad\text{given by}\qquad
        m(x\wedge y)=\Pi_{\mathfrak h_\chi}(x\wedge y).
\]
The map is equivariant, since the action is orthogonal and
preserves the subalgebra. Fix an orthonormal pair $(x,y)$.
By Lemma~\ref{two-frames} we can realize the infinitesimal motion
$(y,-x)$ of this pair by some $X\in\mathfrak h_\chi$. Thus
\[
       Q(m(x\wedge y),X)=\langle x\wedge y,X\rangle
                        =\langle Xx,y\rangle=1 .
\]
In particular, $v=m(x\wedge y)$ is nonzero.

The stabilizer $K$ of the oriented plane in $G$ is contained in the
centralizer $Z_G(v)$ for the adjoint action. Transitivity on planes
and $\dim O_7=2(7-2)=10$ give $\dim K=4$. Take a maximal torus
$T\subset G$ with $v\in\mathfrak t=\operatorname{Lie}(T)$.
Recall that the Lie algebra of the centralizer of $v$
consists of $\mathfrak t$ together with the real root
planes corresponding to roots $\alpha$ with
$\alpha(v)=0$. Since $\mathfrak t$ is two-dimensional
and $v\ne0$, at most one pair of opposite roots can
vanish on $v$. Thus the centralizer algebra has
dimension at most four. The inclusion of $K$ in
$Z_G(v)$ and the dimension of $K$ give equality.
In particular, $v$ lies in the kernel of a root.

To identify the two homogeneous spaces, we need the
connectedness of the centralizer. Recall that the
centralizer of a torus in a compact connected Lie group
is connected. In particular, this applies to
$Z=Z_G(v)$, which is the centralizer of the torus
$\overline{\exp_G(\R v)}$. As $K$ is a closed subgroup
of $Z$ of the same dimension, we obtain $K=Z$.
Consequently, $m$ identifies $G/K$ and $G/Z$
diffeomorphically.
We next verify that the elements of this adjoint orbit
generate periodic one-parameter subgroups.
Since $v$ lies in the kernel of a root $\alpha$,
the line $\R v$ is precisely the kernel of $\alpha$
in $\mathfrak t$. Recall that the roots arise from
characters of the maximal torus $T$. The identity
component of the kernel of the character corresponding
to $\alpha$ therefore has Lie algebra $\R v$.
Since this component is a circle, the line $\R v$
meets the period lattice of $T$ nontrivially.
Thus $v$ and hence every element of its adjoint
orbit becomes an integral generator after multiplication
by the same nonzero scalar.
By \cite[Proposition~3.1]{Geometry}, $q_P\circ m$ is
perfect Morse--Bott on $O_7$ over $\Z_2$. Reversing the orientation
of the plane negates $m$, so the function is invariant under that
reversal. By Proposition~\ref{even-grassmann} it is constant.

To pass from this single orbit to the entire Lie algebra, put
$c=q_P(v)/Q(v,v)$. The Weyl group of type $G_2$ contains a rotation
of the Cartan plane through $\pi/3$. Thus the orbit of $v$ meets
three distinct lines through the origin in this plane in nonzero
points. By homogeneity, $q_P(X)-cQ(X,X)$ vanishes on all three
lines. A quadratic form in two variables with three distinct null
lines is zero. Indeed, taking two of the lines as coordinate axes
leaves only a mixed term, which the third line eliminates. Every
Cartan subalgebra meets the same orbit in three such directions
by conjugacy of maximal tori. The argument applies separately in
each of them, without any invariance assumption on $q_P$. Since
each element belongs to a Cartan subalgebra, polarization now gives
$P=cI$.
\end{proof}

The same last step works for a nonzero orbit in type $A_2$, using
a Weyl rotation through $2\pi/3$. There we still have to obtain
constancy on such an orbit. For a simple rotation in $\so(5)$ the
Weyl orbit in a Cartan plane meets just two lines, the two coordinate
axes of the rotation parameters. In that case the four-form in the
proof of Proposition~\ref{symplectic-two} accounts for the missing information.

\section{The two plane orbits of \texorpdfstring{$\Spin(7)$}{Spin(7)}}

For $\Spin(7)$ we can use both the vector representation
on $V=\R^7$ and the spin representation on $\Delta=\R^8$
discussed in the preceding section.
In the vector representation, the unit bivectors in
$\Lambda^2 V$ representing oriented two-planes already
form an adjoint orbit. As in dimension five, the
restriction of $q_P$ to this orbit determines the
metric operator only up to a four-form.
Using the Clifford multiplication of Lemma~\ref{two-frames},
we can represent this four-form by a symmetric endomorphism
of $\Delta$. By identifying a second adjoint orbit with
the Grassmannian of oriented two-planes in $\Delta$,
we will then be able to apply Corollary~\ref{trace-test}
to this endomorphism.

\begin{proposition}\label{spin-form}
Let $g$ be a pointwise taut left invariant metric on $\Spin(7)$,
with $Q$ the Euclidean inner product on $\Lambda^2V$. Then there are a
unit spinor $\chi\in\Delta$ and real numbers $a>0$ and $b$ such that
\begin{equation}\label{small:spinmetric}
                 q_P(X)=a|X|^2+b|\rho(X)\chi|^2
                 \qquad\text{for all }X\in\Lambda^2 V.
\end{equation}
\end{proposition}

\begin{proof}
The simple unit bivectors in $\Lambda^2V$ have common period $4\pi$
in $\Spin(7)$ by the vector representation. By \cite[Proposition~3.1]{Geometry} the
restriction to $O_7$ is perfect Morse--Bott. The function is
unchanged by orientation reversal and the dimension of $V$ is odd.
Thus Proposition~\ref{even-grassmann} and Theorem~\ref{form-reconstruction} give $P=cI+T_\omega$ with
$\omega\in\Lambda^4V$.

To express the contribution of the four-form $\omega$
in terms of the spin representation, we extend the
construction of $\rho$ to exterior products of arbitrary
degree. For increasing indices we define
\[
 C(e_{i_1}\wedge\cdots\wedge e_{i_k})
 :=J_{i_1}\cdots J_{i_k}
\]
and extend this map linearly to the exterior algebra.
In particular, $C(X)=2\rho(X)$ for $X\in\Lambda^2V$.
A product of four distinct generators is symmetric, since
transposition introduces four minus signs and reversal requires
six interchanges. Its square is $I$, and its trace is zero by
the trace computation in Lemma~\ref{two-frames}. The product of two
different increasing monomials of length four reduces up to sign
to a nonempty even monomial with distinct indices. Hence
\begin{equation}\label{small:traces}
                \tr(C(\omega)C(\eta))=8\langle\omega,\eta\rangle
                       \qquad\text{for all }\omega,\eta\in\Lambda^4V.
\end{equation}
In particular, the symmetric trace-free endomorphism $S=C(\omega)$
determines $\omega$.

For an arbitrary bivector $X$ we have
\[
                 4\rho(X)^2=C(X)^2=-|X|^2I+C(X\wedge X).
\]
In the square of the sum of the degree two monomials the squares
give the scalar term. The two ordered products of a pair sharing
exactly one index cancel. For disjoint index sets the products
agree, with sign given by the order of the four indices, just as
in $X\wedge X$. Multiplying by $S$, taking traces and using
\eqref{small:traces} gives the identity
\begin{equation}\label{small:spintrace}
  \begin{aligned}
           q_P(X)&=c|X|^2+\langle\omega,X\wedge X\rangle\\
                 &=c|X|^2+\tfrac12\tr\big(S\rho(X)^2\big)
                     \qquad\text{for all }X\in\Lambda^2 V.
  \end{aligned}
\end{equation}

We now construct the orbit on which the last trace reduces to a
trace on a two-plane. The orthogonal decomposition for the inner
product $-\tr(AB)/2$ is
\begin{equation}\label{small:orth}
             \so(\Delta)=\rho(\Lambda^2 V)\oplus J_V
 \qquad\text{where}\qquad J_V=\{J_z\mid z\in V\}.
\end{equation}
Indeed, the trace pairing between a monomial of degree two and a
generator is zero. Their product reduces up to sign to a monomial
of degree one or three, which changes sign under conjugation by
a generator outside its index set. The dimensions are $21$ and
$7$, with sum $\dim\so(\Delta)=28$.

Let $E\subset\Delta$ be an oriented two-plane with positive
orthonormal frame $(s,t)$. Write $L_E=s\wedge t\in\so(\Delta)$,
so $L_E$ sends $s$ to $t$ and $t$ to $-s$ and vanishes on
$E^\perp$.
The isometry $z\mapsto J_zs$ onto $s^\perp$ gives a unique unit
vector $z\in V$ with $J_zs=t$. Then $J_zt=-s$, so $J_z$ agrees
with $L_E$ on the whole plane. For every $y\in V$ we have
\[
   \langle L_E,J_y\rangle
    =\langle t,J_ys\rangle=\langle z,y\rangle
    \quad\text{and}\quad
   \langle J_z,J_y\rangle
    =-\tfrac12\tr(J_zJ_y)=4\langle z,y\rangle .
\]
Thus the projection in \eqref{small:orth} is
\[
                  H(E)=\Pi_{\rho(\Lambda^2V)}L_E
                              =L_E-\tfrac14 J_z .
\]
In particular, this expression depends only on the oriented plane.
Since $J_z$ preserves both $E$ and $E^\perp$, the restriction of
$H(E)$ to $E$ is $\tfrac34 L_E|_E$ and on its complement it is
$-\tfrac14J_z|_{E^\perp}$. Consequently
\begin{equation}\label{small:recover}
      H(E)^2=-\tfrac1{16}I-\tfrac12\Pi_E\qquad\text{and}\qquad
                 L_E=\tfrac43H(E)\Pi_E .
\end{equation}
The first identity recovers the orthogonal projection, and the
second recovers the orientation. Both recoveries are smooth.

By \eqref{small:equiv} the projection is equivariant. Lemma~\ref{two-frames}
gives transitivity on the oriented two-planes of $\Delta$, and
\eqref{small:recover} gives a smooth inverse on the image. Hence
$E\mapsto X_E=\rho^{-1}(H(E))$ identifies $O_8$ diffeomorphically
with one adjoint orbit of $\Spin(7)$. The angular speeds in the
spin representation are $3/4$ on $E$ and $1/4$ on its orthogonal
complement. Thus $\exp(8\pi H(E))=I$. In $\Spin(7)$ the element
$\exp_{\Spin(7)}(8\pi X_E)$ belongs to the finite kernel of
$\widetilde\rho$, so a single integral multiple of $8\pi$ works
as a period for the entire orbit.
We may therefore apply \cite[Proposition~3.1]{Geometry} again. The norm of $X_E$ is
constant on this orbit, and \eqref{small:spintrace},
\eqref{small:recover} and $\tr S=0$ give
\[
           q_P(X_E)=c|X_E|^2-\tfrac14\tr(S\Pi_E).
\]
Since the function $E\mapsto q_P(X_E)$ is perfect
Morse--Bott over $\Z_2$ and differs from a negative
multiple of $E\mapsto\tr(S\Pi_E)$ only by a constant,
the latter function is also perfect Morse--Bott.
Here we use the fact that perfection is preserved
under reversal of the filtration, as in the proof
of \cite[Lemma~4.1]{Geometry}.

We can therefore apply Corollary~\ref{trace-test}
to the symmetric endomorphism $S$ of the
eight-dimensional space $\Delta$ and obtain
\[
 S=\sigma I+\tau\Pi_{\R\chi}
\]
for a unit vector $\chi\in\Delta$ and real numbers
$\sigma$ and $\tau$.
If $\tau=0$, then $S=0$ by the trace condition
and hence $\omega=0$ by \eqref{small:traces}.
In general, substituting this expression for $S$
into \eqref{small:spintrace} gives the desired
description of the quadratic form on the entire
Lie algebra. Indeed, since $\rho$ is isometric
and $\rho(X)$ is skew-adjoint, we have
\[
 \tr(\rho(X)^2)=-2|X|^2
 \qquad\text{and}\qquad
 \tr(\Pi_{\R\chi}\rho(X)^2)=-|\rho(X)\chi|^2.
\]
We thus obtain \eqref{small:spinmetric} with
$a=c-\sigma$ and $b=-\tau/2$. 
On the fourteen-dimensional stabilizer algebra
$\mathfrak h_\chi$ the second term vanishes. Positivity of $g$
there gives $a>0$.
\end{proof}

\subsection{The stabilizer of the spinor line}

Using the spinor line singled out by the preceding proposition,
we construct an involutive isometry whose fixed point group has
three simple ideals. Two of them act nontrivially on the spinor,
and to apply Proposition~\ref{two-factors} we need to compare their
actions in coordinates compatible with their Lie brackets.

\begin{proposition}\label{spin-seven}
In \eqref{small:spinmetric} we have $b=0$. In particular, every pointwise taut left
invariant metric on $\Spin(7)$ is biinvariant.
\end{proposition}

\begin{proof}
Choose orthonormal $e_1,e_2\in V$ and write $J_i=J_{e_i}$.
The vector $J_1J_2\chi$ has unit length and is orthogonal to
$\chi$ by skew symmetry. It is also orthogonal to $J_1\chi$
and $J_2\chi$, since these two inner products reduce to
$\langle J_2\chi,\chi\rangle$ and $-\langle J_1\chi,\chi\rangle$.
By the isometry of $V$ with $\chi^\perp$ there is a unit vector
$e_3\perp e_1,e_2$ with $J_3\chi=J_1J_2\chi$. Put
\[
           D:=\langle e_1,e_2,e_3\rangle,\quad W:=D^\perp\quad\text{and}\quad K:=J_1J_2J_3 .
\]
The three generators anticommute. Hence $K^2=I$, $K^t=K$ and
$K\chi=(J_1J_2)^2\chi=-\chi$. Each generator belonging to
$D$ commutes with $K$, and each $J_w$ for $w\in W$ anticommutes
with $K$. With $R=I_D\oplus(-I_W)$ it follows that
\[
        KJ_zK^{-1}=J_{Rz}\quad\text{and}\quad
        K\rho(X)K^{-1}=\rho\big((\Lambda^2R)X\big) .
\]
In particular, $|\rho((\Lambda^2R)X)\chi|=|\rho(X)\chi|$.
Thus the Lie algebra involution $\Lambda^2R$
preserves both terms of \eqref{small:spinmetric}.
Since $\Spin(7)$ is simply connected, it integrates
to an involutive automorphism of $\Spin(7)$, which
is an isometry by left invariance of the metric.
Under the orthogonal decomposition
\[
 \Lambda^2 V=\Lambda^2D\oplus\Lambda^2W\oplus(D\wedge W),
\]
the involution acts as the identity on the first
two summands and as minus the identity on the last.
Hence its fixed point group has Lie algebra
\begin{equation}\label{small:fixed}
 \so(D)\oplus\so(W).
\end{equation}
By \cite[Proposition~3.4]{Geometry}, the identity
component of this group and its Riemannian
universal cover are pointwise taut.

We next determine the actions of these two summands on
$\Sigma=\ker(K+I)\subset\Delta$. This space contains $\chi$.
For any unit $w\in W$, $J_w$ interchanges the two eigenspaces of
$K$ isomorphically. Thus $\dim\Sigma=4$. Both summands in
\eqref{small:fixed} commute with $K$ under $\rho$ and preserve
$\Sigma$. Every bivector of $D$ is simple. For $X\in\Lambda^2D$
we therefore have $\rho(X)^2=-|X|^2I/4$, so
\begin{equation}\label{small:eval}
                |\rho(X)\chi|^2=|X|^2/4 .
\end{equation}
The image of $\so(D)$ in $\so(\Sigma)$ has dimension three, and
its evaluation at $\chi$ is all of $\Sigma\cap\chi^\perp$.

For a fixed unit vector $w\in W$ choose an orthonormal basis
$w_1,w_2,w_3$ of $W\cap w^\perp$. The vectors
\[
        \rho(w\wedge w_i)\chi=\tfrac12 J_wJ_{w_i}\chi
                          \qquad\text{for }i=1,2,3 ,
\]
are mutually orthogonal of length $1/2$, because $J_w$ is
orthogonal and $z\mapsto J_z\chi$ is isometric. Thus the image of
$\so(W)$ in $\so(\Sigma)$ has dimension at least three, and its
evaluation also fills $\Sigma\cap\chi^\perp$. The two images commute because the two original summands in
\eqref{small:fixed} commute. The first image is a simple
three-dimensional algebra and is therefore spanned by brackets. By invariance of the trace inner product,
$\langle[A,B],C\rangle=\langle A,[B,C]\rangle$ vanishes for
$A,B$ in the first image and $C$ in the second. Hence the images
are orthogonal in the six-dimensional space $\so(\Sigma)$.
Both must have dimension three.

Since $\dim\so(W)=6$, the kernel $\mathfrak c$ of its action on
$\Sigma$ is a three-dimensional ideal. Recall that the two
simple ideals of $\so(W)$ are obtained by identifying $W$
isometrically with $\HH$ and taking left multiplications and
negatives of right multiplications by imaginary quaternions.
These are commuting copies of $\su(2)$ and together span $\so(W)$.
The kernel is one of them, since an ideal with a nonzero projection
to either simple factor contains that factor by taking brackets.
Write $\mathfrak b$ for the other ideal and $\mathfrak a=\so(D)$.
The three ideals are mutually orthogonal for the invariant inner
product $Q$, by the same bracket argument. Moreover
$\rho(\mathfrak c)\chi=0$. By polarization of
\eqref{small:spinmetric}, $\mathfrak c$ is orthogonal to
$\mathfrak a\oplus\mathfrak b$ also for the induced metric.

Thus the universal cover of the fixed component, isomorphic to
$\SU(2)^3$, is a Riemannian product of the factor for
$\mathfrak c$ and the group belonging to
$\mathfrak a\oplus\mathfrak b$. Indeed, the Lie algebra splitting
integrates to a direct product on this cover and the metric is
left invariant with these two summands orthogonal. Its second
factor is pointwise taut by the product assertion of \cite[Proposition~3.4]{Geometry}.

It remains to put the two actions on $\chi$ in compatible
coordinates. By the preceding calculations, the evaluation
map $X\mapsto\rho(X)\chi$ restricts to linear isomorphisms
from $\mathfrak a$ and $\mathfrak b$ onto $\Sigma\cap\chi^\perp$. Hence the kernel of evaluation on their sum is
the graph of a linear isomorphism $L\colon\mathfrak a\to\mathfrak b$
characterized by
\[
                     \rho(LX)\chi=-\rho(X)\chi .
\]
This graph is a Lie subalgebra, since it is the stabilizer algebra
of $\chi$ in $\mathfrak a\oplus\mathfrak b$. Taking the bracket
of $X+LX$ with $Y+LY$ shows that
$[LX,LY]=L[X,Y]$. In particular, $L$ is a Lie algebra isomorphism.
An orthogonal identification of the two evaluation spaces alone
would have left the sign of the mixed term in the group coordinates
undetermined.

Choose a Lie algebra isomorphism
$\phi\colon\su(2)\to\mathfrak a$ and use $L\phi$ on the second
factor. In the quaternionic normalization of Proposition~\ref{two-factors}
there are constants $A,B>0$ with
\[
                  |\phi x|^2=A|x|^2\qquad\text{and}\qquad
                  |L\phi y|^2=B|y|^2 ,
\]
since both pullbacks of the invariant inner product are invariant.
By \eqref{small:eval},
\[
        |\rho(\phi x+L\phi y)\chi|^2
          =|\rho(\phi(x-y))\chi|^2=\tfrac A4|x-y|^2 .
\]
Writing $s=bA/4$, we thus obtain the squared norm
\[
 aA|x|^2+aB|y|^2+s|x-y|^2
\]
on this pointwise taut product of two copies of $\SU(2)$.
The metric at the identity is therefore given by the
scalar block matrix
\[
 \begin{pmatrix}
 aA+s&-s\\
 -s&aB+s
 \end{pmatrix}.
\]
Since $a>0$ by Proposition~\ref{spin-form} and
$A,B>0$, both row sums $aA$ and $aB$ of this
matrix are strictly positive. As discussed in
Remark~\ref{coupling-remark}, Proposition~\ref{two-factors}
then forces the mixed term to vanish. Consequently,
$s=0$ and hence $b=0$, as asserted.
\end{proof}

\section{A two-sphere of critical loops}\label{sec:critical-sphere}

For the two remaining groups we shall need to know more about the
metric in directions perpendicular to a family of geodesics.
Suppose that the initial velocities of a critical manifold of based
loops form the unit sphere of a root subalgebra $\mathfrak s$
associated with a long root, and that $P$ is scalar on $\mathfrak s$
as a map into the full Lie algebra. By rescaling the metric we may
assume that this scalar is one. In the case of $\SU(3)$, we will apply this construction
to the first critical manifold after showing that it
is such a sphere and that $P$ is scalar on the
corresponding root subalgebra. In $\Sp(3)$, however,
we may have to consider a sphere of geodesic loops
at a higher critical level. We therefore need an
argument that does not require the first halves of
the loops to be minimizing geodesics.

Let $\mathfrak z$ be the centralizer of $\mathfrak s$
and $\mathfrak m$ the orthogonal complement of
$\mathfrak s\oplus\mathfrak z$ with respect to $Q$.
For $X\in\mathfrak s$ we put $U_X=\ad_X|_{\mathfrak m}$.
As in \cite[Section~10.1]{Geometry}, we normalize $Q$
so that the coroots associated with long roots have unit length.
Then for every $X$ on the unit sphere $S(\mathfrak s)$
we have $\exp_G(2\pi X)=e$ and $U_X^2=-I$.
Recall further from the same section that
\[
 U_XU_Y=-Q(X,Y)I+U_{[X,Y]/2}
\]
for all $X,Y\in\mathfrak s$.
With respect to the orthogonal decomposition
$\g=\mathfrak s\oplus\mathfrak z\oplus\mathfrak m$,
the metric operator takes the form
\begin{equation}\label{sphere:complement}
 P=I_{\mathfrak s}\oplus S\qquad\text{with}\qquad
 S=\begin{pmatrix}A&R^*\\R&B\end{pmatrix}
 \quad\text{on }\mathfrak z\oplus\mathfrak m.
\end{equation}
For $m\in\mathfrak m$, the minimum of $Q(P(z+m),z+m)$
over $z\in\mathfrak z$ is attained at $z=-A^{-1}R^*m$.
Substituting this value gives $Q(C_*m,m)$, where
\[
 C_*:=B-RA^{-1}R^*
\]
is the Schur complement of $A$ in $S$. Since $P$ is
positive definite, so is $C_*$.
By moving the endpoint of the loops we shall show that this
quadratic form is invariant under the action of the subgroup
with Lie algebra $\mathfrak s$.

\begin{lemma}\label{sphere-schur}
Let $G$ be compact and simply connected with simple Lie algebra
and let $g$ be pointwise taut and left invariant. Suppose that
\eqref{sphere:complement} holds for a long root subalgebra
$\mathfrak s$. Assume that the loops
$\gamma_X(t)=\exp_G(tX)$ for $X\in S(\mathfrak s)$, parametrized
on $[0,2\pi]$, constitute a whole critical component of the based energy, with
full kernel of the index form given by the two tangent directions to this
sphere. If their index is
\[
  2+\ind_-(B-I),
\]
where $\ind_-$ denotes the number of negative eigenvalues counted
with multiplicity, then $B-I$ is invertible and $C_*$ commutes with
every $U_X$.
\end{lemma}

\begin{proof}
Put $\tau=2\pi$ and fix $X$ for the moment.
We shall use the index assumption to control the frequencies in
the equation for Jacobi fields. The information about these frequencies will be combined with
two different averages of the momentum variation along a Jacobi
field. We will show that both averages depend only on its terminal
value, not on the axis $X$.

We first express the index form along $\gamma_X$
in terms of its Fourier modes.
For the computation of the index it is convenient to work
with periodic variation fields, represented in the Lie
algebra by left translation along $\gamma_X$.
For each such field $v$, the field
$t\mapsto e^{-t\ad_X}v(0)$ arises from a variation of
$\gamma_X$ by left translations and has the same initial
and terminal values as $v$. Subtracting this field from
$v$ therefore gives a variation field vanishing at both
endpoints.

Since left translations are isometries, the corresponding
variation fields belong to the kernel of the index form
on the free loop space. Thus passing from variation fields
vanishing at both endpoints to periodic fields does not
change the index. Moreover, the kernel of the periodic
index form is the direct sum of the space of these
translation fields and the kernel of the index form
for based variations.
The two tangent directions to $S(\mathfrak s)$ are generated
by conjugation in the root subgroup. By hypothesis they exhaust
the based kernel. Thus the hypothesis on conjugation fields in
Section~\ref{returnreview} holds, although in the following
calculation we need only the mode formula.
By the Fourier mode formula \cite[Equation~(5.5)]{Geometry} in the proof
of \cite[Lemma~5.4]{Geometry}, the modes are orthogonal for the Hermitian extension
of this form. Put $K_X=-\ii\ad_X$. Since $PX=X$, the matrix on
mode $j$, apart from the factor $\tau$, is
\[
 (K_X+jI)P(K_X+jI)-(K_X+jI)K_X .
\] The summand $\mathfrak s$ splits off. On a
weight $k=0,2,-2$ of this summand the form has coefficient
$j(j+k)$. The pair $(j,k)=(1,-2),(-1,2)$ gives two real negative
directions.

On $\mathfrak z\oplus\mathfrak m$ the zeroth mode
vanishes on $\mathfrak z$, whereas its restriction
to $\mathfrak m$ is congruent to $B-I$ via the
invertible operator $K=-\ii U_X$.
If $B-I$ had a nontrivial kernel, there would
therefore be a nonzero constant field with values
in $\mathfrak m$ belonging to the kernel of the
periodic index form.
Since the Jacobi fields vanishing at both endpoints
take values in $\mathfrak s$, such a field would
have to arise from left translations.
However, a field arising in this way with initial
value $w\in\mathfrak m$ is represented by
$t\mapsto e^{-tU_X}w$, which can only be constant
if $w=0$, since $U_X$ is invertible.
This proves that $B-I$ is invertible.

Together with the two negative directions in
$\mathfrak s$, the negative directions of the
zeroth mode on $\mathfrak m$ account for the entire
index by our index assumption.
Since all negative directions have been accounted for and the
based kernel lies in $\mathfrak s$, the only null directions in a
nonzero mode on $\mathfrak z\oplus\mathfrak m$ are translation
fields, with coefficients in $\ker(K_X+jI)$. The form is therefore
positive definite on their orthogonal complement. For $\sigma>1$ put
$G(\sigma):=C_*-K(K+\sigma I)^{-1}$.
On the image of $K_X+jI$, we can use the inverse of
this operator as a change of variables in the index
form. This gives the compression of
$P-K_X(K_X+jI)^{-1}$ to that image, where the inverse
is understood to be taken on the image of $K_X+jI$.
For $j\geq2$, the centralizer block is $A$ and the
corresponding Schur complement is $G(j)$.
For $j=1$, the same calculation has to be performed
on the image of $K_X+I$. We thus obtain
\begin{equation}\label{sphere:positive-modes}
 G(j)>0\quad\text{for }j=2,3,\ldots
 \qquad\text{and}\qquad (C_*)_{++}>\tfrac12 I\quad\text{for }j=1.
\end{equation}
In fact, for $j=1$ the image in $\mathfrak m_{\mathbb C}$ is just
the $+1$ eigenspace of $K$. The subscript $++$ denotes compression
to this space. Neither $B$ nor $C_*$ has yet been shown to preserve it.

We next use variations of the endpoint to obtain two
averages of the momentum variation that are independent
of the axis $X$. To this end, write
\[
 S^{-1}=\begin{pmatrix}D'&L\\L^*&I+H\end{pmatrix},
\]
where $I+H=C_*^{-1}$, and put $U=U_X$.
For $m\in\mathfrak m$, consider a Jacobi field
along $\gamma_X$ whose representation $v$ in the
Lie algebra by left translation satisfies
$v(0)=0$ and $v(\tau)=m$.
The existence of such a field for every $m$
follows from the argument in the proof of
\cite[Lemma~10.1]{Geometry}, applied with
$b=\tau=2\pi$ and $T=0$.
Indeed, the first variation in these endpoint
directions vanishes on the entire sphere, since
$Q(PX,m)=0$ for every $X\in S(\mathfrak s)$,
and the Hessian is nondegenerate in the normal
directions by our assumption on its kernel.

Moreover, by the same lemma, the quadratic
form obtained from the second variation with
respect to the endpoint is independent of $X$.
It is for the application of this result that
we need the sphere to constitute an entire
critical component.

Write $(z,p)$ for the $\mathfrak z\oplus\mathfrak m$ part of
$P(\dot v+[X,v])$. Linearizing the momentum equation and using
\cite[Equation~(10.5)]{Geometry} yields
\begin{equation}\label{sphere:momentum}
 \dot z=0\quad\text{and}\quad
 \dot p=U(L^*z+Hp)\qquad\text{with}\qquad p(\tau)-p(0)=Um .
\end{equation}
For the last identity one can also observe that
$p-Uv_{\mathfrak m}$ rotates with generator $-U$.
By \cite[Lemma~10.2]{Geometry}, the bilinear form
associated with the second variation in the
endpoint directions $m,m'\in\mathfrak m$ is given by
\[
 Q(p(\tau),m')-\tfrac12 Q(X,[m,m']).
\]
By invariance of $Q$ we have
$Q(X,[m,m'])=Q(Um,m')$. Using the last identity
in \eqref{sphere:momentum}, we can thus express
the bilinear form as
\[
 Q\left(\tfrac{p(0)+p(\tau)}2,m'\right).
\]
Since this form is independent of $X$, so is
the average of the initial and terminal momentum
variations
\[
 p_b:=\frac{p(0)+p(\tau)}2.
\]

We next show that the time average of the momentum
variation, given by
\[
 \bar p:=\frac1\tau\int_0^\tau p(t)\,\dd t,
\]
is likewise independent of $X$.
Since the $\mathfrak z$-component of the Jacobi
field vanishes at both endpoints, integration of
$\dot v_{\mathfrak z}=D'z+Lp$ gives
$D'z+L\bar p=0$.
Integrating the equation for $\dot p$ in
\eqref{sphere:momentum} and using
$p(\tau)-p(0)=Um$ gives $L^*z+H\bar p=m/\tau$,
since $U$ is invertible.
Together these two equations yield
\[
 \begin{pmatrix}D'&L\\L^*&H\end{pmatrix}
 \binom z{\bar p}=\binom0{m/\tau}.
\]
Multiplying the coefficient matrix on the left by $S$ gives
$\left(\begin{smallmatrix}I&-R^*\\0&I-B\end{smallmatrix}\right)$.
Since $B-I$ is invertible, the time average $\bar p$ is also
determined independently of $X$. Consequently
\begin{equation}\label{sphere:two-averages}
             \Xi m=p_b-\bar p
\end{equation}
defines a single linear operator on $\mathfrak m$ for all axes.

Having established that both averages are independent
of $X$, we now compare them to derive restrictions on
the spectrum of $UH$. To this end, put $h=\dot p$.
We have $\dot h=UHh$, and
$\int_0^\tau h(t)\,\dd t=Um$ takes all values. Thus
$\int_0^\tau e^{tUH}\,\dd t$ is invertible. In particular $UH$
has no nonzero eigenvalue in $\ii\Z$. The endpoint average of $h$
is $f(UH)Um$, where
\[
 f(\zeta)=\frac{1+e^{\tau\zeta}}{2\int_0^\tau e^{t\zeta}\,\dd t}
         =\frac{\zeta}{2}\coth(\pi\zeta) \ \ \text{ with } \ \ f(0)=1/\tau.
\]
The first formula holds on generalized eigenspaces as well, by
the power series for the exponential and invertibility of the
integrated operator. On the other hand, by \eqref{sphere:momentum}
the same average equals
\[
 U(L^*z+Hp_b)=U(m/\tau+H\Xi m).
\]
Conjugating by $U$ now gives the axis-independent operator
\[
              \Theta=f(HU)=\tau^{-1}I+H\Xi .
\]
Since $H$ is symmetric, $U$ is skew-adjoint
and $f$ is even and real on the real axis, we have
\[
 \Theta^*=f(-UH)=U\Theta U^{-1}.
\]
Both $\Theta$ and its adjoint are independent of
the choice of $X$. Comparing this identity for
two unit vectors $X,X'\in\mathfrak s$ therefore
shows that $\Theta$ commutes with
$U_{X'}^{-1}U_X$.
By the relations among the operators $U_X$
recalled at the beginning of this section,
the products associated with pairs of distinct
vectors of an orthonormal basis of $\mathfrak s$
give, up to sign, the three operators associated
with the basis vectors themselves.
Thus $\Theta$ commutes with every $U_X$ and
is symmetric by the displayed identity.
Moreover, since it commutes with $HU$ and
with $U$, it also commutes with $H$.

Restrict to a real eigenspace of $\Theta$ and complexify when
taking spectra. This space is invariant under $H,U,C_*$ and hence
under $G(\sigma)$. Each eigenvalue $\zeta=x+\ii y$ of $HU$ is
real or purely imaginary. Otherwise the reality of $f(\zeta)$
would imply
\[
 \frac{\sinh(2\pi x)}{x}=\frac{\sin(2\pi y)}{y},
\]
where the left side is greater than $2\pi$ and the right side is
less than $2\pi$.

We claim that any purely imaginary eigenvalue has modulus less
than one. To prove this, recall that $K=-\ii U$ and note that
\begin{equation}\label{sphere:frequency}
       C_*^{-1}G(\sigma)(K+\sigma I)=\sigma I-HK .
\end{equation}
On any interval $(j,j+1)$ with $j\ge1$ integral, the function
$f(\ii\sigma)=\sigma\cot(\pi\sigma)/2$ has strictly negative
derivative. Since $f(\ii HK)$ is scalar on our space, there is at
most one point $\sigma$ of this interval where $G(\sigma)$ can be
singular. Moreover, such an eigenvalue $\sigma$ of $HK$ would be
semisimple. On a Jordan chain of length two the nonzero derivative
would give a nonzero off-diagonal entry in $f(\ii HK)$.

By \eqref{sphere:positive-modes}, $G$ is positive definite near
both ends of this interval, from within.
As $\sigma$ decreases to $1$, the block on the
$-1$ eigenspace of $K$ diverges to $+\infty$, whereas
the mixed block remains bounded and the compression
to the $+1$ eigenspace has a positive definite limit.
The inverse of the first block therefore tends to
zero, so the Schur complement of that block has
the same positive definite limit. Thus $G(\sigma)$
is positive definite for $\sigma>1$ sufficiently
close to $1$.
If $\sigma$ were the only
singular point, $G$ would therefore be positive definite on both
sides of $\sigma$. For every $v\in\ker G(\sigma)$ the scalar
quadratic form on $v$ would have derivative zero at $\sigma$.
By polarization $G'(\sigma)v$ would be orthogonal to the kernel.
For $v\ne0$ in the kernel choose $v_1$ with
$G(\sigma)v_1=-G'(\sigma)v$ and set
\[
 y(t)=(K+(\sigma+t)I)^{-1}(v+tv_1).
\]
By \eqref{sphere:frequency},
$((\sigma+t)I-HK)y(t)=O(t^2)$. Thus
$(HK-\sigma I)y'(0)=y(0)\ne0$, contradicting semisimplicity.
This excludes imaginary eigenvalues $\ii\sigma$ of $HU$ for $\sigma>1$
away from the integers.
The nonzero integral frequencies were already excluded and complex
conjugation gives the other sign.

It remains to use these restrictions on the spectrum
of $HU$ to show that $C_*$ commutes with every $U_X$.
On the remaining spectrum, $f(\zeta)$ is a strictly
increasing function of $\zeta^2\in(-1,\infty)$ with
positive derivative.
Indeed, on the imaginary and real axes this follows respectively
from $\sin s\cos s<s$ and $\sinh s\cosh s>s$ for $s>0$.
At zero we have
$f(\zeta)=1/\tau+\pi\zeta^2/6+O(\zeta^4)$.
It follows that
\[
                        (HU)^2=\rho I
\]
on our eigenspace, where $\rho$ is determined by the eigenvalue
of $\Theta$ alone. The function of $\zeta^2$ has an analytic local inverse at
$\rho$. Applying this inverse to the scalar operator on each
generalized eigenspace proves the identity even if $HU$ is not
diagonalizable.

For $\rho\ne0$ we obtain $UHU=\rho H^{-1}$ on this space. When
$\rho=0$, the equation for $\Theta$ alone no longer determines
$UHU$. We return to \eqref{sphere:two-averages}. For $m$ in our
eigenspace the entire solution $h$ lies there, since $Um$ does
and the invertible time integral of the fundamental matrix
commutes with $\Theta$. Now $(UH)^2=0$, so $h$ is affine in
time. Applying $UH$ to its average $Um/\tau$ gives its constant
derivative. Thus $p$ is quadratic and
\[
 p''=UHU m/\tau\qquad\text{and hence}\qquad
 \Xi m=\frac{\tau^2}{12}p''=\frac{\tau}{12}UHU m .
\]
In both cases $UHU$ is independent of $X$. Comparison of two axes
then shows that $H$ commutes with their products, hence with the
action of $\mathfrak s$ on $\mathfrak m$. The same holds for
$C_*=(I+H)^{-1}$.
\end{proof}

\section*{Outline of the proof for \texorpdfstring{$\SU(3)$}{SU(3)}}

By \cite[Theorem~A]{Geometry}, the first critical manifold
$C$ is contained in the six-dimensional adjoint orbit of the
shortest nonzero integral generators for a biinvariant metric. Its
midpoint fibers are two-spheres and its dimension is even.
If $C$ has dimension six, it coincides with the entire
adjoint orbit, so that the metric quadratic form is
constant on this orbit. As in the final part of the proof
of Proposition~\ref{exceptional-two}, this already implies
that the metric is biinvariant. If its dimension is four, the midpoint fibers
allow us to find a linear height function with a nondegenerate
critical point of odd index on $C$, contrary to the tautness of
the initial velocity embedding. The remaining possibility is
therefore a single two-sphere with a common midpoint
(Lemma~\ref{unitary:one-midpoint}).

Although the metric induced on the corresponding copy of
$\SU(2)$ is biinvariant, we do not yet know whether the
metric operator preserves its Lie algebra.
Here we exploit the fact that the centralizer of this
Lie algebra is one-dimensional. By comparing the
quadratic forms obtained by varying the common endpoint
of the geodesics at times $\pi$ and $2\pi$, we obtain
a determinant which is independent of the initial
velocity on the sphere. Its explicit expression shows
that the coupling to the centralizer must vanish.
Consequently, the metric operator is scalar on the
root subalgebra as a map into the full Lie algebra.

We can now apply Lemma~\ref{sphere-schur} to the family
of full loops. Its index assumption is satisfied since
the first critical manifold has index two and the
Hessian of the metric quadratic form on the adjoint
orbit is positive definite transverse to its minimum set.
The lemma shows that the quadratic form obtained by
minimizing over the centralizer is invariant under
the adjoint action of the root subgroup.
Since this subgroup acts transitively on the unit
sphere of the complementary space, the quadratic
form is a multiple of the squared norm.
A further examination of the variation of the
midpoint shows that the remaining mixed term vanishes
as well. In particular, conjugation by the midpoint
is an isometry.

At this point, biinvariance would already follow from
the midpoint rigidity criterion of our companion paper
\cite[Theorem~B]{Geometry}. For a direct proof in
$\SU(3)$, however, we can exploit a further symmetry
of the metric operator, which makes complex conjugation
an isometry. Its fixed point group is $\SO(3)$ and,
by the three-dimensional case, its induced metric
must be biinvariant.
Comparing the lengths of two rotations in this fixed
point group then gives the desired contradiction and
completes the proof of Proposition~\ref{unitary-three}.

\section{The first critical manifold in \texorpdfstring{$\SU(3)$}{SU(3)}}
\label{sec:unitary-three}

Take $Q(X,Y)=-\tr(XY)/2$. The shortest nonzero integral generators
have eigenvalues $\ii,-\ii,0$, since the three frequencies are
integers with sum zero. They form an orbit $\OO$ of dimension six,
as their stabilizer is a maximal torus. By \cite[Theorem~A]{Geometry},
the first critical manifold $C$ lies in this orbit. As in \cite[Section~9]{Geometry}, we divide $P$ by
the minimum of $q_P$ on $\OO$, so that $C$ is its minimum set with
value one.

\begin{lemma}\label{unitary:one-midpoint}
Either $P=I$ or $C$ is the entire sphere over a single midpoint.
\end{lemma}

\begin{proof}
Choose a midpoint attained on $C$. By a simultaneous choice of
unitary coordinates we may assume that it is $q=\diag(-1,-1,1)$.
A generator above $q$ annihilates the last coordinate line,
which is the $+1$ eigenspace of $q$. By \cite[Lemma~8.3]{Geometry} the fiber in
$C$ is the whole unit sphere of the upper left $\mathfrak s=\su(2)$.
Here $\mathfrak m$ can be identified isometrically with
$\mathbb C^2$ as a real inner product space by writing a column
$m$ in the upper right block and $-m^*$ in the lower left block.
Then $U_X m=Xm$ in the two-dimensional representation.

We recall how to read the tangent space of $C$ in these
coordinates. In the chart $u\mapsto\exp_G(u)q\exp_G(-u)$ on
the conjugacy class, the midpoint image near $q$ is a graph
$\xi(w)=w+O(|w|^2)$ over a real subspace $W\subset\mathfrak m$.
Conjugating the whole sphere by $\exp_G(\xi(w))$ parametrizes
$C$ locally. Its additional tangent vectors at $X$ are therefore
$[w,X]=-U_Xw$. This is the chart of
\cite[Equation~(9.2)]{Geometry}. In particular
$\dim W=\dim C-2$.
By \cite[Proposition~2.3]{Geometry} the dimension of $C$ is even.
Since it contains a midpoint sphere and is contained in $\OO$,
its dimension is two, four or six. If $\dim C=6$, then $C$ is open in $\OO$ by equality
of dimensions and closed by compactness. Since $\OO$
is connected, we obtain $C=\OO$.
As in the proof of Proposition~\ref{exceptional-two},
we can now determine the quadratic form on each
Cartan subalgebra. Indeed, the quadratic form
$X\mapsto q_P(X)-Q(X,X)$ vanishes on three distinct
lines in each Cartan plane, obtained by cyclically
permuting the eigenvalues of a generator.
It therefore vanishes identically on every Cartan
subalgebra and hence on the entire Lie algebra.

Suppose $\dim C=4$. Then $W$ is a real two-plane
in $\mathfrak m$. Choose a unit vector $n\in\mathfrak m$
perpendicular to $W$. By the relations among the
operators $U_X$ recalled in Section~\ref{sec:critical-sphere},
the map $v\mapsto U_vn$ is a linear isometry from
$\mathfrak s$ onto the orthogonal complement of $n$
in $\mathfrak m$.
Since this complement contains $W$, the map
$D(v):=\Pi_W U_vn$ has rank two.
Choose a unit vector $X$ in $\mathfrak s$
perpendicular to $\ker D$.

Consider the linear height function on $C$ in the direction $U_Xn$. It is critical
at $(X,0)$ in \cite[Equation~(9.2)]{Geometry}, since the derivatives in
the $W$ directions are $-U_Xw$. It vanishes on the fiber, and the
mixed entries of its Hessian for $v\perp X$ in $\mathfrak s$ and
$w\in W$ are
\[
 -Q(U_Xn,U_vw)=Q(U_vU_Xn,w)=Q(D([v,X]/2),w).
\]
Since $v\mapsto [v,X]/2$ is bijective on the tangent plane of the
fiber and this plane contains $\ker D$, the mixed block has rank
one. Its kernel in the tangent plane of the fiber gives a zero
eigenvector of the Hessian. A nonzero mixed entry gives a plane on
which the determinant is negative. Thus there are at least three
distinct eigenvalues.

We can turn this eigenvalue information into an index
obstruction by varying the height function.
Adding the linear height function in the direction
$tX$ leaves the point $X$ critical and shifts the
Hessian by $-tI$ with respect to the metric induced
by $Q$, since $C$ lies on the unit sphere.
By \cite[Proposition~2.3]{Geometry}, the index of
the shifted Hessian is even whenever it is nondegenerate.
As $t$ passes through an eigenvalue of the original
Hessian, the index increases by the multiplicity
of that eigenvalue.
Every eigenvalue must therefore have even multiplicity.
Since the Hessian has at least three distinct
eigenvalues, this is impossible in dimension four.

We are thus left with $\dim C=2$.
Since the midpoint map on $C$ is a submersion
with two-dimensional fibers by
\cite[Lemma~8.3]{Geometry}, its connected image
consists of a single point. This proves the lemma.
\end{proof}

\begin{proposition}\label{unitary-three}
Every pointwise taut left invariant metric on $\SU(3)$ is biinvariant.
\end{proposition}

\begin{proof}
By Lemma~\ref{unitary:one-midpoint} we may assume that $C$ is
the sphere over the single midpoint $q$ of its proof.
The restrictions of the loops in this sphere to $[0,\pi]$
form an entire critical component of index zero, while the
full loops form one of index two. Indeed, the first halves
give all minimizers by \cite[Proposition~8.1]{Geometry} and \cite[Corollary~8.2]{Geometry}. At both times
the full kernels of the index form are the tangent planes of the sphere
by \cite[Equation~(9.3)]{Geometry}, with $W=0$.

We first show that $P$ maps $\mathfrak s$ into itself.
For this purpose, we identify $\mathfrak z$ with $\R$
by means of its unit vector
$Z=\ii\diag(1,1,-2)/\sqrt3$. In these coordinates
the block decomposition \cite[Equation~(9.1)]{Geometry} reads
\[
 P=\begin{pmatrix}
 I&a&0\\a^*&d&k^*\\0&k&B
 \end{pmatrix},
\]
where $a\in\mathfrak s$ and $k\in\mathfrak m$. The displayed
adjoints of columns are real adjoints.
Thus $TX=Q(a,X)Z$ and $RZ=k$. In particular the directions
$\iota(z,m)=(-az,z,m)$ are perpendicular to $P\mathfrak s$.
We compare the effects of moving the terminal point
$\exp_G(bX)$ in these directions for the two choices of $b$. The operator $\mathcal J$
of \cite[Lemma~10.2]{Geometry} is
\[
 \mathcal J=0\oplus j_X\qquad\text{with}\qquad
 j_X=U_X+\sqrt3\,\ii Q(a,X)I
\]
on $\R\oplus\mathfrak m$, since $Q(a,[X,a])=0$ and $Z$ acts
on the column by multiplication by $\sqrt3\,\ii$.

By \cite[Lemma~10.1]{Geometry} the second differentials in
these endpoint directions have the form
\[
 B_{2\pi}=\Lambda\qquad\text{and}\qquad B_\pi=E+W_X,
\]
where $E=e_0\oplus E_{\mathfrak m}$ and
\[
 W_X=\begin{pmatrix}0&u_X^*\\u_X&0\end{pmatrix}.
\]
Only $u_X$ depends on $X$. Since $W=0$, \cite[Lemma~10.3]{Geometry}
gives $E>0$. In particular we may use the comparison of the two
times in \cite[Equation~(10.6)]{Geometry} on the entire space,
\[
 V_X^*E^{-1}V_X=E-2\Lambda
 \qquad\text{where}\qquad V_X=W_X-\mathcal J/2.
\]
Since $E$ is positive definite, the kernel of
$V_X^*E^{-1}V_X$ coincides with that of $V_X$.
Thus the above identity shows that the kernel
of $V_X$ is independent of $X$.
For $X_0$ perpendicular to $a$ the map $j_{X_0}=U_{X_0}$
is invertible. Setting $v_0=2j_{X_0}^{-1}u_{X_0}$ gives
$u_{X_0}^*v_0=0$ by skew-symmetry, so that $(1,v_0)$ belongs
to this common kernel. Hence $u_X=j_Xv_0/2$ for every $X$.
It follows that the compression of $V_X^*E^{-1}V_X$
to $\mathfrak m$ is one quarter of the operator
\[
 j_X^*\big(E_{\mathfrak m}^{-1}+e_0^{-1}v_0v_0^*\big)j_X.
\]
Here $v_0v_0^*$ denotes the endomorphism
$m\mapsto Q(v_0,m)v_0$ of $\mathfrak m$.
In particular, the displayed operator is independent
of $X$ and, as can be seen by evaluating it at $X_0$,
positive definite.
Taking determinants thus shows that
$|\det\nolimits_{\R}j_X|$ is constant.
The two complex
eigenvalues of $j_X$ are $\ii(\sqrt3\,Q(a,X)\pm1)$, whence
\[
 \det\nolimits_{\R}j_X=(1-3Q(a,X)^2)^2.
\]
This cannot be constant on the unit sphere unless $a=0$. Thus
$PX=X$ in the full algebra for all $X\in\mathfrak s$.

Having shown that $P$ restricts to the identity on
$\mathfrak s$, we can now use Lemma~\ref{sphere-schur}
to study the remaining blocks of $P$. To verify its
index assumption, recall that on the orbit $\OO$
the Hessian of $q_P$ along $C$ is positive definite
transverse to $C$ by \cite[Proposition~3.1]{Geometry}.
In particular
$B-I>0$. Indeed, $\mathfrak m\subset T_X\OO$ is perpendicular to
$T_X C$, and subtracting the constant function $Q(X,X)$ on $\OO$
gives $2(B-I)$ for the Hessian in these directions, since
$(P-I)X=0$. The full index is two, so Lemma~\ref{sphere-schur}
applies.
Consequently, $C_*=B-d^{-1}kk^*$ commutes with the three
complex structures on $\mathfrak m$. Each eigenspace
of $C_*$ is therefore invariant under all three.
Since the images of a unit vector under these complex
structures form an orthonormal basis of its orthogonal
complement in $\mathfrak m$, each nonzero eigenspace
must be the entire space $\mathfrak m$. Hence
$C_*=\beta I$ for some $\beta>0$.
Since $B$ and $C_*$ coincide on $\ker k^*$, which
has positive dimension, we obtain $\beta>1$
from $B-I>0$.

To conclude that $B=\beta I$, it remains to show
that the coupling to the centralizer, represented
by $k$, vanishes as well.
For this purpose we use the fact that the restriction
$E_{\mathfrak m}$ of the second variation with respect
to the endpoint at time $\pi$ is independent of $X$.
Write
\[
 \begin{pmatrix}d&k^*\\k&B\end{pmatrix}^{-1}
  =\begin{pmatrix}D'&L\\L^*&(1+h)I\end{pmatrix},
\]
where $h=\beta^{-1}-1\in(-1,0)$, $D'$ is a positive scalar
and $L\colon\mathfrak m\to\R$.
For the endpoint direction $(0,m)\in\R\oplus\mathfrak m$ denote
the components of the momentum variation in $\R$ and $\mathfrak m$
by $z$ and $p(t)$, respectively. As in \eqref{sphere:momentum},
$z$ is constant and $\dot p=U(L^*z+hp)$ with $U=U_X$.
Applying \cite[Equation~(10.5)]{Geometry} at $b=\pi$
and integrating the equation for the centralizer
component of the Jacobi field, as in the proof
of Lemma~\ref{sphere-schur}, we obtain
\begin{equation}\label{unitary:half-end}
 p(\pi)+p(0)=Um
 \qquad\text{and}\qquad
 \pi D'z+L\int_0^\pi p(t)\,\dd t=0.
\end{equation}
In contrast to \eqref{sphere:momentum}, the first
equation involves the sum rather than the difference
of the endpoint values of $p$, since $\Ad_q$
acts as minus the identity on $\mathfrak m$.

By \cite[Lemma~10.2]{Geometry}, the restriction
of the second variation to $\mathfrak m$ is
therefore determined by
\[
 E_{\mathfrak m}m
 =p(\pi)-\tfrac12 Um
 =\tfrac12(p(\pi)-p(0)).
\]

To express $E_{\mathfrak m}$ explicitly, we first solve
the momentum equation and then eliminate the constant
$z$ using the second equation of \eqref{unitary:half-end}.
Setting $\widetilde p=p+h^{-1}L^*z$ gives
$\dot{\widetilde p}=hU\widetilde p$ and hence
$\widetilde p(t)=e^{thU}\widetilde p(0)$.
Since $-1<h<0$, the operator $I+e^{\pi hU}$
is invertible.
Using
\[
 (e^{\pi hU}-I)(e^{\pi hU}+I)^{-1}
                  =\tan(\pi h/2)U
\]
on the sum $Um+2h^{-1}L^*z$ of the endpoint values of
$\widetilde p$ and integrating $\dot p=hU\widetilde p$, we obtain
\begin{align*}
 \tfrac12(p(\pi)-p(0))&=-\tfrac12\tan(\pi h/2)m+d_hUL^*z,\\
 \int_0^\pi p(t)\,\dd t&=d_hUm+b_hL^*z,
\end{align*}
where $d_h=\tan(\pi h/2)/h$ and $b_h=(2d_h-\pi)/h$.
The scalar $g_h=\pi D'+b_hLL^*$ is nonzero. Otherwise take $m=0$
and $z\ne0$. The first equation of \eqref{unitary:half-end}
determines $\widetilde p(0)$ uniquely, and the second equation is
satisfied. With zero initial position and zero component in
$\mathfrak s$ this gives a nonzero Jacobi field vanishing at both ends. Indeed, the $\mathfrak m$-component of its
terminal value must vanish by the first momentum
identity and invertibility of $U$. This contradicts the full
kernel description at time $\pi$.

Substituting $z=-d_hg_h^{-1}LUm$ now gives
\[
 E_{\mathfrak m}=-\tfrac12\tan(\pi h/2)I+
              d_h^2 U^*L^*g_h^{-1}LU.
\]
If $L\ne0$, the second term has rank one and its
image is the line spanned by $U^*L^*(1)$.
By the relations among the operators $U_X$
recalled in Section~\ref{sec:critical-sphere},
these lines are orthogonal for any two orthogonal
unit vectors $X,X'\in\mathfrak s$.
This contradicts the independence of
$E_{\mathfrak m}$ from $X$.
Consequently, $L=0$, which implies $k=0$
and $B=\beta I$. In particular, conjugation
by the midpoint $q$ is an isometry.

Since $q$ is a midpoint of a shortest nonconstant geodesic loop,
biinvariance also follows from \cite[Theorem~B]{Geometry}.
For a direct proof in this case, observe that complex conjugation
preserves the three summands in \cite[Equation~(9.1)]{Geometry}, on each
of which $P$ is scalar, and is therefore isometric. Its fixed point
group $\SO(3)$ inherits pointwise tautness by \cite[Proposition~3.4]{Geometry}. The real
unit rotations in the $12$- and $13$-planes belong to its Lie
algebra and have squared lengths $1$ and $\beta$, respectively.
By \cite[Lemma~4.2]{Geometry} these must agree. This contradicts $\beta>1$
and completes the proof.
\end{proof}

\section{The first critical manifold for the symplectic groups}
\label{firstsymplectic}

In the case of $\SU(3)$, the two-dimensional complex
$(-1)$-eigenspace of a midpoint determines the
corresponding sphere of minimizing geodesics.
For $\Sp(n)$ the corresponding eigenspace is a
quaternionic line.
Before considering $\Sp(3)$, we will show for every
$n\geq2$ that the set of lines arising in this way
forms a quaternionic projective subspace.

Recall from \cite[Lemma~8.3]{Geometry} that the
midpoint image $M=h(C)$ is a closed connected
embedded submanifold and that $C$ consists of
the entire fibers of the midpoint map on $\OO$
over $M$. To determine which quaternionic lines
occur, we compare linear height functions on
the restrictions of the twistor projection and
the quaternionic Hopf fibration over $M$.
We then determine the metric induced on the
subgroup corresponding to these lines.

\subsection{The quaternionic subspace}

Let $\HH^n$ be a right quaternionic vector space with its standard
Hermitian product. Fix an imaginary unit $i\in\HH$ and regard
$\HH^n$ as a complex vector space by right multiplication by $i$.
For a quaternionic subspace $W$ denote the spaces of its complex and
quaternionic lines by $\CP(W)$ and $\HP(W)$, respectively. If
$\dim_\HH W=k$, they are $\CP^{2k-1}$ and $\HP^{k-1}$.
On $G=\Sp(n)$ take the invariant inner product
\[
 Q(X,Y)=-\operatorname{Re}\tr(XY).
\]
Recall from the proof of \cite[Corollary~7.3]{Geometry} that the shortest nonzero
integral generators for $Q$ have eigenvalues $\ii$ and $-\ii$ on
one quaternionic line and vanish on its orthogonal complement.
In the quaternionic matrix description they can thus be written
as
\begin{equation}\label{symp-generator}
 Y=z i z^*\qquad\text{with }z\in\HH^n\text{ of unit length}.
\end{equation}
The quaternionic line $z\HH$ is the image of $Y$, and $Y$ vanishes
on its orthogonal complement.

In the complex representation, the eigenline of $Y$
corresponding to $\ii$ is $z\mathbb C$.
If $j$ is an imaginary unit perpendicular to $i$,
right multiplication by $j$ takes this line to
the eigenline corresponding to $-\ii$, since
$ij=-ji$.
The latter line is therefore determined by the
former, and $Y$ vanishes on their common orthogonal
complement.

This identifies $\OO$ smoothly with $\CP^{2n-1}$,
since the generator depends smoothly on a local
choice of unit representative and the spectral
projection to the $\ii$-eigenline is
$(-Y^2-\ii Y)/2$. 
The midpoint acts as $-1$ on $z\HH$
and as $1$ on its orthogonal complement. Identifying it with the
negative quaternionic line, we obtain the twistor projection
\begin{equation}\label{symp-twistor}
 \tau\colon\CP^{2n-1}\longrightarrow\HP^{n-1}
 \qquad\text{given by}\qquad z\mathbb{C}\longmapsto z\HH .
\end{equation}
The projective orbit in type $C$ is also described by Sabatini
and Tolman in \cite[\S6.4, proof of Proposition 6.12]{ST}. For the
twistor projection and its associated Euler class calculation see
also \cite[(4.1) and Lemma 4.1]{CM}. Here we will use the restriction
of this projection over the submanifold $M$ determined by the metric.

\begin{theorem}\label{symplectic-support}
Let $n\ge2$ and let $g$ be a pointwise taut left invariant metric on
$\Sp(n)$. Denote by $\lambda$ the first positive critical value of
$E/\pi$ on based loops of period $2\pi$. Then there is a quaternionic subspace $W\subset\HH^n$
of quaternionic dimension $k$ with $1\leq k\leq n$
such that, under the identification by initial
velocities, the first positive critical manifold
is given by
\[
 C=\{z i z^*\mid z\in W\text{ and }|z|=1\}=\CP(W)\subset\OO.
\]
Writing $U=W^\perp$, consider the decomposition of $\spp(n)$ as
\[
 \mathfrak s\oplus\mathfrak u\oplus\mathfrak m
 =\spp(W)\oplus\spp(U)\oplus\Hom_{\HH}(U,W),
\]
where $Z\in\mathfrak m$ represents the off-diagonal matrix with
blocks $Z,-Z^*$. Then the metric operator has the form
\begin{equation}\label{symp-metric}
 P=\begin{pmatrix}
 \lambda I&T^*&0\\
 T&A&R^*\\
 0&R&B
 \end{pmatrix}.
\end{equation}
Here $T\colon\mathfrak s\to\mathfrak u$ and
$R\colon\mathfrak u\to\mathfrak m$ are linear maps, and the
adjoints are taken with respect to $Q$, whose restriction to
$\mathfrak m$ is $2\operatorname{Re}\tr(Z^*Z')$.

Moreover, every $X\in\spp(W)$ is stationary and
$\Sp(W)$ is totally geodesic with induced metric
$\lambda Q$.
For every $Y\in C$, the Jacobi fields along
$\gamma_Y$ vanishing at both endpoints are
precisely the variational fields obtained by
conjugating $\gamma_Y$ by elements of $\Sp(W)$.
Under the differential of the initial velocity
map, their space is identified with $[\spp(W),Y]$
and hence has real dimension $4k-2$.
\end{theorem}

With the chosen normalization of $Q$, the generators in
\eqref{symp-generator} have unit $Q$-norm, while their squared
$g$-norm on $C$ is $\lambda$ since $E(\gamma_Y)=\pi Q(PY,Y)$.
In particular, no normalization of $g$ is required. If $W=\HH^n$,
then \eqref{symp-metric} reduces to $P=\lambda I$. For a proper
subspace $W$, the theorem gives a necessary form of the operator,
without asserting that intermediate dimensions or nonzero maps
$T$ and $R$ can actually occur.

To prove Theorem~\ref{symplectic-support}, we first use the surjectivity in
cohomology from \cite[Theorem~A]{Geometry} to determine the possible dimensions
of $M$ and its rational cohomology. To determine its embedding in
quaternionic projective space, we then compare height functions on
two sphere bundles over $M$, exploiting the tautness of the initial
velocity embedding of $C$. After
identifying the lines, we return to the metric operator and
extend the identities on the rank one cone to $\spp(W)$.

\subsection{The topology of the set of lines}

We regard $M=h(C)$ as an embedded submanifold of $\HP^{n-1}$ by
\cite[Lemma~8.3]{Geometry} and the identification in \eqref{symp-twistor}.
Indeed, the midpoint associated with a quaternionic line with
orthogonal projector $\Pi$ is $I-2\Pi$, and conversely its
$(-1)$-eigenspace is that line. By \cite[Lemma~8.3]{Geometry} we also have
$C=\tau^{-1}(M)$, so $\tau|_C$ is the restriction of the
$\CP^1$-bundle in \eqref{symp-twistor}.

Let $\xi$ denote the first Chern class on $C$ of the positive
eigenline bundle, which is the restriction of the tautological
complex line bundle on $\OO$. On each fiber $\CP^1$, its first
Chern class generates the second integral cohomology. Hence the
classes $1$ and $\xi$ restrict to a basis of the cohomology of each
fiber and the Leray--Hirsch theorem applies, even over $\Z$.
On the other hand, \cite[Theorem~A]{Geometry} gives surjectivity of the
restriction from $H^*(\OO;\Q)$ to $H^*(C;\Q)$. Since the cohomology
of $\OO\cong\CP^{2n-1}$ is generated by the first Chern class of
its tautological line bundle, $H^*(C;\Q)$ is generated by $\xi$.
Thus its Poincar\'e polynomial is $1+t^2+\cdots+t^{2m}$, where
$m$ is the largest exponent for which $\xi^m$ is nonzero. Since
$C$ is closed and orientable by \cite[Proposition~2.3]{Geometry}, its highest
nonzero cohomology degree is its dimension, so $\dim C=2m$.

By the Leray--Hirsch theorem, the Poincar\'e polynomial
of $C$ is $(1+t^2)P_M(t)$.
In the variable $s=t^2$, this means that the
polynomial $1+s+\cdots+s^m$ is divisible by $1+s$.
Evaluating at $s=-1$ shows that $m$ is odd,
so we can write $m=2k-1$.
Dividing by $1+s$ then gives
\begin{equation}\label{symp-betti}
 P_C(t)=\sum_{a=0}^{2k-1}t^{2a}
 \qquad\text{and}\qquad
 P_M(t)=\sum_{a=0}^{k-1}t^{4a}.
\end{equation}
In particular, $C$ has dimension $4k-2$ and
$M$ has dimension $4(k-1)$.
Since $C$ is simply connected by
\cite[Proposition~2.3]{Geometry} and the fiber
of $\tau|_C$ is connected, the long exact
homotopy sequence of this bundle shows that
$M$ is simply connected and hence orientable.

In addition to the Betti numbers, we will need a nonvanishing
characteristic class on $M$. Let $u_M$ be the Euler class of the
tautological quaternionic line over $M$ viewed as an oriented
real four-plane bundle. On pulling back to $C$, the bundle splits
as a complex rank two bundle into the positive eigenline and its
quaternionic conjugate. As in the proof of \cite[Corollary~7.3]{Geometry},
the first Chern classes of these two lines are $\xi$ and $-\xi$.
The Euler class of the underlying real bundle with its complex
orientation is the top Chern class, which by the Whitney product
formula is $-\xi^2$. Thus $\tau^*u_M=\pm\xi^2$, depending on the
choice of orientation. Since $\xi^{2k-2}$ is nonzero, we have
$u_M^{k-1}\ne0$ in rational cohomology. This is a top-degree class
on the connected oriented manifold $M$, and hence
\begin{equation}\label{symp-pairing}
 \langle u_M^{k-1},[M]\rangle\ne0.
\end{equation}
For $k=1$ the connected base is a point, so its unique quaternionic
line is the required $W$. We next determine the position of $M$
for $k>1$.

\subsection{Heights on two sphere bundles}

Having determined the dimensions and rational
cohomology of $C$ and $M$, we now study the
position of $M$ in quaternionic projective
space. To this end, we consider the inverse
image of $M$ under the quaternionic Hopf
map, given by
\[
 N=\{z\in\HH^n\mid |z|=1\text{ and }z\HH\in M\}.
\]
Thus $N$ is a closed submanifold of $S^{4n-1}$
and, in addition to the two-sphere bundle
$\tau|_C$, we obtain a three-sphere bundle
over the same base $M$.
Our aim is to use the information about
height functions on $C$ provided by
\cite[Proposition~2.3]{Geometry} to determine the number
of critical points of height functions on
$N$. For $a\in\HH^n$, we will compare the linear height
function
\[
 H_a(z)=\operatorname{Re}(a^*z)
\]
on $N$ with the linear height function
\[
 G_a(Y)=Q(aia^*,Y)
\]
on $C$.
The relation between these two functions is
provided by the function
\[
 f_a(L)=|\Pi_L a|^2
\]
on their common base $M$, where $\Pi_L$ denotes
orthogonal projection onto the quaternionic line $L$.
Over each line on which $f_a$ is positive,
the two height functions we consider have
precisely two nondegenerate critical points
on the respective fibers. Moreover, the
corresponding critical values depend only
on $f_a$. This allows us to relate the
critical points of the two height functions
away from the zero set of $f_a$.

The situation over the zero set is different.
We will see that the height on $N$ has no
critical points there, whereas the special
height on $C$ has an entire critical
submanifold. Estimating the Betti numbers
of this submanifold will allow us to show
that a generic height function on $N$
has precisely two critical points.
In contrast to the transfer of tautness
under a Riemannian submersion discussed in
\cite[Lemma 3.10]{Wiesendorf}, the argument
does not require tautness of the base $M$
with respect to its ambient metric.

\begin{lemma}\label{symp-heights}
For $k>1$ and generic $a\in\HH^n$ the function
$z\mapsto\operatorname{Re}(a^*z)$ on $N$ has precisely two critical
points.
\end{lemma}

\begin{proof}
We choose $a\in\HH^n$ generically so that
two conditions are satisfied. First, the
section of the tautological quaternionic
line bundle over $M$ given by
\[
 s_a(L)=\Pi_L a
\]
is transverse to the zero section. To see
that this condition is generic, consider
the family of sections parametrized by
$a\in\HH^n$. For every fixed $L$, varying
$a$ in the direction of $L$ allows us to
vary $s_a(L)$ in any direction of the
fiber over $L$. Hence the assertion follows
from the parametric transversality theorem.

Second, we require that the height function
on $N$ given by
\[
 H_a(z)=\operatorname{Re}(a^*z)
\]
is Morse. As in the proof of
\cite[Proposition~2.3]{Geometry}, this holds for
generic $a$ by Sard's theorem applied
to the Euclidean normal bundle.
Since $M$ and $N$ are compact, both
conditions are open and hold on dense
sets of vectors $a$. We may therefore
choose $a$ satisfying both conditions.
Denote the zero set of the section $s_a$
by $Z$. Since $s_a$ is transverse to the
zero section of an oriented real vector
bundle of rank four, $Z$ is a closed
submanifold of codimension four in $M$.
Recall that the Euler class of an oriented
vector bundle is Poincar\'e dual to the
zero set of a section transverse to the
zero section. Orienting $Z$ compatibly
with $M$ and the bundle, its fundamental
class therefore represents the Poincar\'e
dual of $u_M$ in $M$.
If $i_Z\colon Z\hookrightarrow M$ denotes
the inclusion, we thus have
\[
 \langle i_Z^*\alpha,[Z]\rangle
 =\langle \alpha\smile u_M,[M]\rangle
\]
for every cohomology class $\alpha$ of
degree $\dim M-4$. In particular, taking
$\alpha=u_M^{k-2}$ and using
\eqref{symp-pairing}, we obtain
\[
 \int_Z (u_M|_Z)^{k-2}
 =\int_M u_M^{k-1}\ne0.
\]
It follows that $Z$ is nonempty and that
all powers of $u_M|_Z$ up to and including
the power $k-2$ are nonzero. Since these
classes have different degrees, they are
linearly independent over $\Q$. In
particular, the total Betti number of $Z$
is at least $k-1$.

We will need the corresponding estimate
for the inverse image of $Z$ in $C$.
The classes $1$ and $\xi$ used in the
Leray--Hirsch argument above still
restrict to a basis of the cohomology
of each fiber of the restricted bundle
$\tau^{-1}(Z)\to Z$. Hence the total
Betti number of $\tau^{-1}(Z)$ is
twice that of $Z$, and we obtain
\begin{equation}\label{symp-zero-betti}
 b_{\mathrm{tot}}(\tau^{-1}(Z);\Q)\geq 2k-2.
\end{equation}

To study the height function on $N$, choose a smooth local unit section $v(L)$
of the tautological quaternionic line
bundle and write $q=v(L)^*a$. With this
notation we have
\[
 s_a(L)=v(L)q
 \qquad\text{and}\qquad
 f_a(L)=|q|^2.
\]
Since every point of the Hopf fiber over
$L$ can be written as $v(L)r$ for some
unit quaternion $r$, the height function
on $N$ is locally given by
\[
 H_a(v(L)r)=\operatorname{Re}(\bar q r).
\]

Suppose first that $L\in Z$, so that
$q=0$. Although the height function
vanishes on the entire fiber over $L$,
none of its points is critical for $H_a$
on $N$. Indeed, by transversality of the
section $s_a$, the differential of the
map $L\mapsto q$ is surjective at every
point of $Z$. For any unit quaternion
$r$, we can therefore vary $L$ so that
the corresponding variation of $q$
satisfies $\delta q=r$. Along this
variation, keeping the fiber coordinate
$r$ fixed, the derivative of the height
is given by
\[
 \operatorname{Re}(\overline{\delta q}r)=1.
\]
This proves that $H_a$ has no critical
points over $Z$.

If $L\notin Z$, the restriction of $H_a$
to the Hopf fiber over $L$ is a
nonconstant linear height function
on a three-sphere. It has precisely
two nondegenerate critical points,
given in the above coordinates by
$r=\pm q/|q|$. Their critical values,
regarded as functions of $L$, are
$\pm\sqrt{f_a(L)}$.

We now relate the critical points of
these two functions on the base to those
of $H_a$ on the total space. Over an
open subset of $M\setminus Z$, consider
one of the two sections consisting of
the critical points of the restrictions
of $H_a$ to the individual fibers.
We choose local bundle coordinates
$(x,y)$ adapted to this section, so
that the section is given by $y=0$,
with $x$ denoting the base coordinates
and $y$ the fiber coordinates. Since
every point of the section is critical
for the restriction to its fiber,
we have
\[
 \partial_y H_a(x,0)=0.
\]
Consequently, a point on the section
is critical for $H_a$ if and only if
it is critical for the restriction
of $H_a$ to the section, regarded
as a function of $x$.
Moreover, differentiating the above
identity with respect to the base
coordinates shows that the mixed
second derivatives vanish along
the section. At a critical point,
the Hessian of $H_a$ thus decomposes
into the Hessian of the restricted
height function on the base and the
Hessian of the height function on
the fiber. Since the latter is
nondegenerate, the full Hessian is
nondegenerate if and only if the
Hessian on the base is nondegenerate.

In our situation, the restrictions
of $H_a$ to the two sections are
$\sqrt{f_a}$ and $-\sqrt{f_a}$,
respectively. Both have precisely
the same critical points as $f_a$
on $M\setminus Z$, with the same
nondegeneracy properties.
Since $H_a$ is Morse and $N$ is
compact, it follows that $f_a$ has
only finitely many critical points
in $M\setminus Z$ and that all of
them are nondegenerate. Moreover,
each of these critical points gives
rise to precisely two critical
points of $H_a$ on $N$.

We now apply the same argument to the
two-sphere bundle $C\to M$, using the
linear height function given by
\[
 G_a(Y)=Q(aia^*,Y).
\]
In the trivialization used above,
the points of the fiber over $L$
are represented by matrices of
the form $Y=v(L)p v(L)^*$, where
$p$ is a unit imaginary quaternion.
Using the definition of $Q$ and
invariance of the real part of the
trace under cyclic permutations,
we obtain
\begin{equation}\label{symp-height-local}
 G_a(Y)=-\operatorname{Re}(q i\bar q p)
        =\langle q i\bar q,p\rangle .
\end{equation}
If $q\ne0$, the restriction of $G_a$
to the fiber is therefore a
nonconstant linear height function
on the two-sphere of unit imaginary
quaternions. Since
$|q i\bar q|=|q|^2$, its two
nondegenerate critical points
have critical values $\pm f_a(L)$.
Applying the preceding argument
to the corresponding sections
of fiberwise critical points,
we conclude that every critical
point of $f_a$ in $M\setminus Z$
gives rise to precisely two
nondegenerate critical points
of $G_a$ on $C$. Conversely, every
critical point of $G_a$ lying
over $M\setminus Z$ arises in
this way.

Over $Z$, the behavior of $G_a$
differs from that of $H_a$. Indeed,
the expression in
\eqref{symp-height-local} is quadratic
in $q$ and therefore has vanishing
differential at $q=0$, independently
of the fiber coordinate $p$.
Consequently, every point of
$\tau^{-1}(Z)$ is critical for $G_a$.
By transversality of $s_a$, the four
real components of $q$ can be used
as coordinates transverse to $Z$.
Together with coordinates on $Z$
and on the two-sphere fiber, they
give local coordinates near
$\tau^{-1}(Z)$ in $C$. Since
$G_a$ is quadratic in $q$, all
second derivatives involving a
direction tangent to $\tau^{-1}(Z)$
vanish at $q=0$.
It thus remains to determine the
Hessian in the four normal
directions. For each unit imaginary
quaternion $p$, we can choose a
unit quaternion $b$ with
$b p\bar b=i$. Since conjugation
by $b$ preserves the Euclidean
inner product on $\HH$, we have
\[
 \langle q i\bar q,p\rangle
 =\langle (bq)i\overline{bq},i\rangle .
\]
Hence, after an orthogonal change
of the normal coordinates, it
suffices to consider the case $p=i$.
Choosing an imaginary unit $j$
orthogonal to $i$ and writing
$q=q_0+q_1i+q_2j+q_3ij$, we obtain
\[
 \langle q i\bar q,i\rangle
 =q_0^2+q_1^2-q_2^2-q_3^2.
\]
The Hessian in the normal
directions is therefore
nondegenerate, with two positive
and two negative eigenvalues.
This shows that the kernel of the
Hessian of $G_a$ along
$\tau^{-1}(Z)$ is precisely the
tangent space to $\tau^{-1}(Z)$.
In particular, $G_a$ is Morse--Bott
along this critical submanifold,
which has index two.

We now use the information on height
functions on $C$ provided by
\cite[Proposition~2.3]{Geometry}. To this end,
we perturb $G_a$ slightly within
the space of all linear height
functions on $\spp(n)$ so that
the resulting function on $C$
is Morse.
Recall that every Morse height
function on the initial velocity
embedding of $C$, defined with
respect to $g_e$, has only
critical points of even index.
Since
\[
 Q(B,Y)=g_e(P^{-1}B,Y)
\]
and $P$ is invertible, the same
holds for the height functions
defined using $Q$. Consequently,
the number of critical points of
any such Morse height function
equals the Euler characteristic
of $C$, which is $2k$ by
\eqref{symp-betti}.

We first estimate the number of
critical points of the perturbed
function near $\tau^{-1}(Z)$.
Since we have shown that $G_a$
is Morse--Bott along this
submanifold, we can proceed
as in the normal reduction in
the proof of \cite[Proposition~2.3]{Geometry}.
More precisely, the implicit
function theorem allows us to
solve the normal critical point
equation of a sufficiently small
perturbation of $G_a$ in a
tubular neighborhood of
$\tau^{-1}(Z)$. By compactness,
the solutions define a smooth
graph over the entire
submanifold.
The critical points of the
perturbed function in this
neighborhood are precisely the
critical points of its
restriction to the graph,
since the derivatives in the
normal directions vanish along
the graph. Moreover, as in our
comparison of the Hessians on
the base and on the total space,
this restricted function is
Morse because the full Hessian
and its normal part are both
nondegenerate.
Viewing the restriction to
the graph as a function on
$\tau^{-1}(Z)$, the Morse
inequalities and
\eqref{symp-zero-betti} show
that it has at least $2k-2$
critical points.

On the other hand, each of the
nondegenerate critical points
of $G_a$ lying over
$M\setminus Z$ persists under
a sufficiently small perturbation.
Denote by $r_a$ the number of
critical points of $f_a$ in
$M\setminus Z$. By the preceding
argument, these account for at
least $2r_a$ further critical
points of the perturbed height.
Since the total number of
critical points is $2k$, we
obtain
\[
 2k\geq (2k-2)+2r_a.
\]
Moreover, the section $s_a$
cannot vanish identically,
since it is transverse to the
zero section of a bundle of
positive rank. Hence $f_a$
attains a positive maximum
and we have $r_a\geq1$.
Together with the above
inequality, this implies
$r_a=1$.
By our description of the
critical points of $H_a$,
the latter therefore has
precisely two critical points
on $N$, as asserted.
\end{proof}

\subsection{Determining the lines}

We will now use Lemma~\ref{symp-heights}
to show that $N$ is a great sphere in
$S^{4n-1}$. The rigidity of compact
submanifolds whose generic height
functions have only two critical
points is familiar from the work
of Chern and Lashof on total absolute
curvature, see
\cite[p.~45, corollary to Theorem 5.6]{KU}.
In our situation, the antipodal
symmetry of $N$ allows us to give a
direct argument. We will show that
every normal vector to $N$ in the
unit sphere is perpendicular to
the entire linear span of $N$.
Otherwise, we could construct a
Morse height function on $N$ with
a critical point which is neither
a minimum nor a maximum, contrary
to Lemma~\ref{symp-heights}.

Fix $z\in N$ and let $v$ be a
normal vector to $N$ in the
unit sphere, so that $v$ is
perpendicular to both $z$
and $T_zN$. By construction,
the height function $H_v$
on $N$ vanishes at $z$ and
has a critical point there.
Suppose that $H_v$ does not
vanish identically on $N$.
Since $N$ is invariant under
the antipodal map, the height
function takes both positive
and negative values. In
particular, its critical
value at $z$ lies strictly
between its minimum and
maximum.

To obtain a nondegenerate
critical point at $z$, we
slightly change the direction
of the height function by
considering $H_{v+\epsilon z}$
for small $\epsilon\in\R$.
Since $z$ is perpendicular to
$T_zN$, the point $z$ remains
critical for the perturbed
height function. Moreover,
for sufficiently small
$\epsilon$, its critical value
still lies strictly between
the minimum and maximum
values.
Recall that the height
function $H_z$ on the unit
sphere has a critical point
at $z$, with Hessian equal
to minus the spherical metric.
Its restriction to $N$ thus
has Hessian equal to minus
the induced metric at $z$.
Consequently, regarding
the Hessians as self-adjoint
operators on $T_zN$, we have
\[
 \Hess_z H_{v+\epsilon z}
 =\Hess_z H_v-\epsilon I.
\]
Since $T_zN$ is finite-dimensional,
we can choose $\epsilon$
arbitrarily small so that
this operator is invertible.
We have thus obtained a
height function with a
nondegenerate critical point
whose value lies strictly
between its extreme values.
This critical point persists
under a further sufficiently
small perturbation of the
direction. Choosing the
perturbation generically,
we obtain a Morse height
function with at least three
distinct critical points,
contrary to
Lemma~\ref{symp-heights}.

We have shown that every normal
vector to $N$ in the unit sphere
at $z$ is perpendicular to every
point of $N$. Since the orthogonal
complement of this normal space
in $\HH^n$ is given by
\[
 W=\R z\oplus T_zN,
\]
we conclude that $N$ is contained
in the unit sphere $S(W)$ of
the real vector space $W$.
On the other hand, $N$ and
$S(W)$ have the same dimension,
since $\dim N=\dim M+3=4k-1$.
The inclusion of $N$ into
$S(W)$ therefore has open image
by the inverse function theorem.
Moreover, $N$ is compact, so
its image is also closed.
By connectedness of $S(W)$,
it follows that $N=S(W)$.
Recall that $N$ is invariant
under right multiplication by
unit quaternions, because such
multiplication preserves each
fiber of the quaternionic Hopf
map. Since $W$ is the real
linear span of $N$, it follows
that $W$ is invariant under
these multiplications as well
and hence is a quaternionic
subspace of quaternionic
dimension $k$.
Taking the image of $N$ under
the quaternionic Hopf map,
we obtain $M=\HP(W)$. Since
$C$ consists of all fibers
of the twistor projection
over $M$, we further obtain
\[
 C=\tau^{-1}(M)=\CP(W).
\]
Together with the case $k=1$,
this determines the first
positive critical manifold
as asserted in
Theorem~\ref{symplectic-support}.

\subsection{The metric and the based kernel}

By the preceding description of $C$, every nonzero quaternionic
rank one vector in $\spp(W)$ is a multiple of an initial velocity
of a first loop. On such velocities we know both the squared
$g$-norm and the stationarity equation. To extend this information to
the whole subalgebra, we will regard both identities as homogeneous
quadratic equations, pairing the stationarity equation with an
arbitrary ambient Lie algebra element. The following algebraic
observation is what makes the extension possible.

\begin{lemma}\label{symp-quadrics}
A real quadratic form on $\spp(W)$ which vanishes on the elements
of quaternionic rank one vanishes identically.
\end{lemma}

\begin{proof}
We use the complex description of $\spp(W)$ to turn its rank one
cone into a family of symmetric tensors. Regard $W$ as a complex
Hermitian space $V$ of dimension $2k$. For an imaginary unit $j$
perpendicular to $i$, denote right multiplication by $j$ by
$\mathcal J$. In suitable unitary coordinates $\mathcal J z=J\bar z$,
where $J$ is the real matrix
\[
 J=\begin{pmatrix}0&-I_k\\ I_k&0\end{pmatrix}.
\]
In this representation the skew-Hermitian matrices $X$ of $\spp(W)$
commute with $\mathcal J$, hence $XJ=J\bar X=-JX^t$. In particular
$XJ$ is symmetric. After complexifying the Lie algebra the map
$X\mapsto XJ$ identifies $\spp(W)_\mathbb{C}$ with
$\operatorname{Sym}^2 V$. Indeed the complex linear extension of the
matrix representation is injective, since skew-Hermitian matrices
and their multiples by $\ii$ have zero intersection, and the two
complex dimensions are $k(2k+1)$.

For $z\in W$ the quaternionic matrix $z i z^*$ acts on the complex
lines of $z$ and $\mathcal J z$ by $\ii|z|^2$ and $-\ii|z|^2$,
respectively, and vanishes on their common orthogonal complement.
Its complex matrix is therefore
$\ii(zz^*-(J\bar z)(J\bar z)^*)$, where these two products are now
complex. Multiplying on the right by $J$ gives
\[
 -2\ii\, z\odot J\bar z,
\]
where $v\odot w=\tfrac12(vw^t+wv^t)$.
Let $D$ be the quadratic form on $\operatorname{Sym}^2 V$ obtained
by complexifying the given real quadratic form and using the
identification above. The vanishing on quaternionic rank one
elements gives $D(z\odot J\bar z)=0$ for every $z$. Although the
two factors in this symmetric product are initially related
by complex conjugation, the relation can be removed because
we are dealing with a polynomial identity. Write $z=x+\ii y$
with real coordinate vectors $x,y$. The identity
\[
 D\big((x+\ii y)\odot J(x-\ii y)\big)=0
\]
is polynomial in the coordinates of $x$ and $y$. Its
coefficients are zero because it vanishes on all real
coordinate vectors. We can therefore let $x,y$ vary
independently over $\mathbb C$. The linear change
$(x,y)\mapsto(x+\ii y,J(x-\ii y))$ over $\mathbb C$ is
invertible, so the two factors now range independently
over $V$. We obtain
\[
 D(v\odot w)=0\qquad\text{for all }v,w\in V.
\]

The resulting family of symmetric tensors is large enough to
determine a quadratic form. This is related to the absence of
quadratic equations on the secant variety of the quadratic Veronese
embedding, as in \cite[Theorem 4.1]{RA}. Here we can use a direct
polarization argument. Write
$v^2=v\odot v$. The identity
\[
 v^2+w^2=(v+\ii w)\odot(v-\ii w)
\]
shows that $D$ vanishes on every sum of two squares as well as on
each square. Its associated bilinear form therefore vanishes on
every pair of squares. These span $\operatorname{Sym}^2 V$ by
polarization, proving the lemma.
\end{proof}

\begin{proof}[Conclusion of the proof of Theorem~\ref{symplectic-support}]
By the determination of $C$, the quadratic forms on
$\mathfrak s=\spp(W)$ given by
\[
 Q(PX,X)-\lambda Q(X,X)
 \qquad\text{and}\qquad
 Q([PX,X],Z),
\]
where $Z$ is arbitrary in $\spp(n)$, vanish on every rank
one generator of frequency one. By homogeneity
they vanish on the rank one cone. Lemma~\ref{symp-quadrics} applies
to each of them. The first, by polarization, shows that the
compression of $P$ to $\mathfrak s$ is $\lambda I$. Since $Z$ is
arbitrary in the ambient Lie algebra, the others give
$[PX,X]=0$ in $\spp(n)$ for every $X\in\mathfrak s$.

For $X$ invertible on $W$ its kernel on $\HH^n$ is exactly $U$.
The commuting endomorphism $PX$ preserves this kernel and, by skew
adjointness, also $W$. Such $X$ are dense in $\mathfrak s$, since
the determinant in the complex representation on $W$ is a polynomial
which is nonzero, for example, on a diagonal matrix with all
frequencies one. Consequently the component in $\mathfrak m$ vanishes for
all $PX$ with $X\in\mathfrak s$, and we have shown
\[
 PX=\lambda X+TX\qquad\text{with }TX\in\spp(U).
\]
This shows that the block from $\mathfrak s$ to $\mathfrak m$
is zero, but permits the block $T$ from $\mathfrak s$ to
$\mathfrak u$. By self-adjointness we obtain the two transposed
blocks and hence \eqref{symp-metric}, with $A$ and $B$ the
self-adjoint compressions on $\mathfrak u$ and $\mathfrak m$.
In particular we have not assumed invariance of $\mathfrak s$
under $P$.
For $Z,Z'\in\mathfrak m$, multiplying their skew-Hermitian
matrices with off-diagonal blocks $Z,-Z^*$ and $Z',-(Z')^*$
and taking the negative real trace gives
$2\operatorname{Re}\tr(Z^*Z')$. This is the inner product
on $\mathfrak m$ stated in the theorem.

The induced metric of $\Sp(W)$ is $\lambda Q$, so the geodesics of
this subgroup through the identity are the one-parameter subgroups.
All of them are ambient geodesics by \cite[Equation~(3.1)]{Geometry}, since $TX$
commutes with $\mathfrak s$. Left translation in $\Sp(W)$ accounts
for every tangent initial condition, proving total geodesy without
requiring $P\mathfrak s\subset\mathfrak s$. For the general criteria
for geodesic vectors and totally geodesic subalgebras compare
\cite[Proposition 1.1]{Szenthe} and \cite[Lemma 1.2]{CG}.

Finally, we identify the Jacobi fields along a
shortest nonconstant geodesic loop vanishing at
both endpoints.
By \cite[Proposition~2.3]{Geometry}, their space
is precisely the tangent space to the first
critical manifold at $\gamma_Y$.
We have shown that the initial velocity map
identifies this critical manifold with the
adjoint orbit of $Y$ under $\Sp(W)$, since
$\Sp(W)$ acts transitively on the unit sphere
of $W$.
Under the differential of the initial velocity
map, the space of these Jacobi fields is thus
identified with the tangent space $[\spp(W),Y]$
to this orbit at $Y$ and has dimension $4k-2$.

More explicitly, these fields are obtained by
differentiating the variation
\[
 (s,t)\longmapsto
 \exp_G(sZ)\exp_G(tY)\exp_G(-sZ)
\]
for $Z\in\spp(W)$.
Since all loops in this variation belong to the
first critical manifold, their variational
fields are Jacobi fields without requiring
conjugation by elements of $\Sp(W)$ to be an
isometry of the ambient metric.

Note that the two-dimensional kernel for the
first half of the loop, determined in
\cite[Proposition~8.1]{Geometry}, corresponds
under the differential of the initial velocity
map to the tangent plane of the fiber of the
twistor projection \eqref{symp-twistor}.
The kernel computed here instead concerns
Jacobi fields vanishing at the two endpoints
of the entire loop.
\end{proof}

\section*{Outline of the proof for \texorpdfstring{$\Sp(3)$}{Sp(3)}}

By Theorem~\ref{symplectic-support}, there is a
quaternionic subspace $W\subset\HH^3$ such that
the first critical manifold $C$ consists precisely
of the complex lines in $W$, while its midpoint
image consists of the quaternionic lines in $W$.
The corresponding subgroup $\Sp(W)$ is totally
geodesic with a biinvariant induced metric, and
its infinitesimal conjugations account for all
Jacobi fields along a first loop vanishing at
both endpoints.
However, the ambient metric operator may still
couple $\spp(W)$ to its centralizer.

These results reduce the proof for $\Sp(3)$ to
three cases, according to the quaternionic
dimension of $W$
(see Proposition~\ref{first-subspace}).

If $W=\HH^3$, the description of the metric operator
already implies biinvariance.
When $W$ is a quaternionic plane, we compare closed
geodesics whose generators have components along
two independently varying axes on orthogonal
quaternionic lines in $W$.
Using the one-sided indices of the Hermitian
operators associated with their return maps,
we show that the coupling to the remaining line
must vanish on at least one of the two line
algebras (Lemma~\ref{pole-comparison}).
By varying the two lines in $W$, we then eliminate
the coupling on the whole of $\spp(W)$.

Perfection on the adjoint orbit of orthogonal
quaternionic complex structures allows us to
determine the remaining blocks of the metric
operator (Lemma~\ref{column-parity}).
In particular, conjugation by every midpoint
attained on $C$ is an isometry.
Although we could now apply the rigidity criterion
of our companion paper, we can also conclude
directly by comparing the metric coefficients
on two quaternionic lines using the return
map comparison of \cite[Lemma~5.6]{Geometry}.
This rules out the case in which $W$ is a
quaternionic plane (Corollary~\ref{exclude-six}).

The principal difficulty is the case in which $W$ is a single
quaternionic line. There is no second line in the first critical
manifold with which to compare the metric. We will therefore
look for a second line by considering minimizing geodesics to
involutions whose negative eigenspaces are quaternionic
two-planes.

In Section~\ref{sec:optimal} we study the minimum
$\delta$ of the normalized energy $E/\pi$
among integral generators whose midpoint is an
involution with a two-dimensional negative
quaternionic eigenspace.
We first work under the assumption that one
of the minimizers generates a based loop of
index six.

By extending the Jacobi fields along a minimizing
half-loop by zero to the second half of its double
and projecting onto the negative space of the
index form, we obtain an injection of the tangent
space of the minimizing family into this
six-dimensional negative space.
Combining the resulting dimension bound with the
topology of the fixed endpoint path space and
the involution given by translated reversal,
we determine both the dimension and the
cohomology of the minimizing family
(Lemma~\ref{fixed-minimum}).

By allowing the endpoint to vary within its
conjugacy class, we can show that the doubles
of the minimizing paths are stationary
(Propositions~\ref{optimal-endpoints}
and~\ref{stationary-doubles}).
At every involution realizing the minimum distance
from the identity to this conjugacy class, the
minimizing geodesics are then parametrized by
the orthogonal quaternionic complex structures
on its negative two-plane
(Proposition~\ref{minimum-quadric}).
We further show that every such plane contains
$W$ and determine the restriction of the metric
operator to its Lie algebra up to a map into
the remaining line algebra
(Proposition~\ref{optimal-plane}).

It remains to justify the assumption on the index
of a minimizing loop.
The constant loop and the first critical manifold, now a
two-sphere, account for the entire homology of the based loop
space through degree four. In degree six the loop space has
two independent generators and consequently there are two
critical components of index six. Their normalized critical values $p_1\leq p_2$
need not a priori be distinct. We use two
circle-equivariant characteristic classes of degree six
derived from the clutching construction in \cite[Section~6.1]{Geometry}.
Lemmas~\ref{loop-degrees}, \ref{clutching-marks}
and~\ref{products-and-operations} give the required low-degree
cohomology, clutching formulas and Steenrod operations.
The two degree-six equivariant classes are compared in
Lemma~\ref{lem:two-circle-classes}.

The restrictions of these classes to homomorphisms
and to fixed point sets of the half-turn distinguish
integral generators according to their frequencies
and the conjugacy classes of their midpoints.
Comparing these restrictions with the relative
Thom classes associated with the two critical
components, we identify a component on which
one of the ordinary degree six classes first
becomes nonzero
(Lemmas~\ref{lem:two-circle-classes},
\ref{lem:odd-sector-value}
and~\ref{lem:simultaneous-thom}).

We show that the midpoints of the circle-fixed
loops in this component must have negative
eigenspaces of even quaternionic dimension.
Thus a fixed loop either has the identity
as its midpoint or has a midpoint with a
negative quaternionic two-plane.
If all fixed loops had the identity as
their midpoint, the fixed point set would
consist precisely of the second iterates
of the loops in $C$.
The reversal symmetry of this sphere, together
with the cohomology operations in degrees six
and eight, contradicts the way in which the
two critical components contribute to the
energy filtration.

In Proposition~\ref{prop:order-six} we thereby
obtain $p_1<p_2=\delta$ and find a minimizer
of full based index six.
In particular, all nonconstant homomorphisms
of normalized energy less than $p_2$ are
generated by elements of the adjoint orbit
of the shortest nonzero integral generators
for $Q$.
This establishes the index assumption in
Proposition~\ref{optimal-plane} and provides
the additional information about the lower
critical levels needed in the final step
of the proof.

It remains to eliminate the couplings on an optimal
plane $E=W\oplus V$.
Applying Lemma~\ref{pole-comparison} once more to
geodesics with independently varying axes on the
two lines, we show that the metric operator is
scalar on at least one of the two line algebras
as a map into the full Lie algebra.

If this is the first line $W$, we can apply
Lemma~\ref{sphere-schur} directly to the first
critical manifold.
If it is the second line $V$, we must first
determine the entire critical manifold containing
its sphere of generators.
Using the information about the order of the
critical values and comparing the restriction
of the energy to the adjoint orbit of the
shortest nonzero integral generators, we
identify this sphere with the first of the
two critical manifolds of index six
(Lemma~\ref{lem:second-line}).

In either case, the corresponding sphere forms
an entire critical manifold and satisfies the
hypotheses of Lemma~\ref{sphere-schur}.
The resulting invariance of the quadratic form
obtained by minimizing over the centralizer
forces the coupling of the off-diagonal space
between the two lines to vanish.
We can then apply the return map comparison
of \cite[Lemma~5.6]{Geometry} to show that the
metric coefficients on the two lines coincide.
This contradicts their strict inequality and
completes the proof of
Proposition~\ref{symplectic-three}.

\section{The first critical manifold for \texorpdfstring{$\Sp(3)$}{Sp(3)}}

We make the description of the first critical manifold in
Theorem~\ref{symplectic-support} explicit for $\Sp(3)$, beginning
with the normalization of the energy and of the characteristic
classes needed for the comparison of different critical levels.

For $G=\Sp(3)$ and $\g=\spp(3)$ we use the same
normalization as in the preceding section, given by
$Q(X,Y)=-\operatorname{Re}\tr(XY)$, and write
$p(X):=q_P(X)=Q(PX,X)$.
Throughout the symplectic case we parametrize loops on
$[0,2\pi]$ and measure their energy in units of $\pi$.
Thus the curve $\gamma_X(t)=\exp_G(tX)$ has normalized
energy $p(X)$ and is a geodesic if and only if $[PX,X]=0$.

Recall that $X$ is an integral generator if
$\exp_G(2\pi X)=e$. For such an $X$ there are three
nonnegative integers $k_1,k_2,k_3$ such that $X$ is
conjugate to $\diag(ik_1,ik_2,ik_3)$, where $i$ denotes
a fixed imaginary quaternionic unit. We refer to the
unordered triple of these integers, counted with
multiplicity, as the profile of $X$.
Since $Q(X,X)=\sum_j k_j^2$, the shortest nonzero integral
generators for $Q$ have profile $(1,0,0)$, which we
refer to as the primitive profile.

The midpoint $\exp_G(\pi X)$ belongs to the conjugacy
class $I_j$ of elements squaring to the identity whose
negative quaternionic eigenspace has dimension $j$,
where $j$ is the number of odd entries in the profile
of $X$. In particular, $I_0=\{e\}$ and $I_3=\{-I\}$.
Both $I_1$ and $I_2$ can be identified with $\HP^2$
by assigning to each element its negative quaternionic
line in the first case and its positive quaternionic
line in the second.

Let $\lambda$ be the first positive critical value in these units and
$C$ the corresponding critical manifold. By \cite[Theorem~A]{Geometry},
$C$ is connected, has index two and consists of stationary loops
with generators on the first orbit for $Q$. This orbit has profile
$(1,0,0)$. Identifying $C$ with its image under the initial velocity map, we obtain
\begin{equation}\label{eq:first-integral-sp}
 \lambda=\min\{p(X)\mid X\ne0\text{ and }\exp_G(2\pi X)=e\}.
\end{equation}
Indeed, since $P$ is positive definite, only finitely
many profiles can occur among the integral generators
in a bounded sublevel of $p$. As the corresponding
adjoint orbits are compact, the minimum on the right
is attained. At a minimizer $X$, the derivative of
$p$ in every direction $[Z,X]$ vanishes, giving
\[
 2Q([X,PX],Z)=0
 \qquad\text{for all }Z\in\g.
\]
Hence $[PX,X]=0$, so that the corresponding loop is
a geodesic. Its normalized energy is therefore at
least $\lambda$, while any generator in $C$ realizes
the value $\lambda$. This also shows that the
minimizers in \eqref{eq:first-integral-sp} are
precisely the generators in $C$. Writing $2r$ for
the length of the loops in $C$, we obtain
$\lambda=r^2/\pi^2$.

To compare different critical levels, we use the
equivariant clutching classes constructed in
\cite[Section~6.1 and Corollary~7.3]{Geometry}, taking
the standard complex representation of $\Sp(3)$.
For the corresponding clutching bundle $\mathscr V$
we set
\[
 a_j:=\int_{S^2}c_{2j}^{S^1}(\mathscr V).
\]
In particular, we write $a:=a_1$ and $b:=a_2$ and
denote by $a_0$ and $b_0$ the corresponding ordinary
cohomology classes obtained by forgetting the circle
action.

Let $u$ denote the generator of $H^2(BS^1;\Z)$
associated with the character of weight one.
Over a stationary family of fixed profile, each
Chern root $x'$ of the bundle of positive frequency
$l$ is paired with the Chern root $-x'$ of its
quaternionic conjugate. At the north pole of the
clutching sphere these roots become $x'-lu$ and
$-x'+lu$, respectively, while the zero frequency
bundle is unchanged.
By the fiber integration formula established in
\cite[Section~6.1]{Geometry}, the restriction of
$a_j$ is obtained by taking the difference of the
northern and southern restrictions of
$c_{2j}^{S^1}(\mathscr V)$ and dividing it by $-u$.

\begin{proposition}\label{first-classes}
Under the identification of the first orbit with $\CP^5$ by the
positive eigenline $L_+$, the manifold $C$ is the full inverse image of
a closed connected embedded submanifold $M\subset\HP^2$ under the
twistor projection. If $h=c_1(L_+)|_C$, then there is a $k\in\{0,1,2\}$ with
\[
 H^*(C;\Q)=\Q[h]/(h^{2k+2})
 \qquad\text{and}\qquad
 P_M(t)=\sum_{j=0}^{k}t^{4j},
\]
where $P_M(t)=\sum_j b_j(M;\Q)t^j$ is the rational
Poincar\'e polynomial of $M$. The Euler class $u_M$
of the tautological quaternionic line on $M$, viewed as a real bundle,
satisfies $\langle u_M^k,[M]\rangle\ne0$. Moreover, setting $x=-h$, we have
\[
 a|_C=u-2h\qquad\text{and}\qquad a_0|_C=2x=e(\nu^-),
\]
where the negative bundle is oriented by the ordinary Thom lift of $a_0$.
\end{proposition}

\begin{proof}
The identification of the first orbit with $\CP^5$
and its midpoint map with the twistor projection
\eqref{symp-twistor} is the special case $n=3$ of
the description given in the preceding section.
In particular, by \cite[Lemma~8.3]{Geometry}, the
critical manifold $C$ is the full inverse image of
a closed connected embedded submanifold
$M\subset\HP^2$.

The asserted topological properties of $C$ and $M$
were established in the proof of
Theorem~\ref{symplectic-support}. More precisely,
\eqref{symp-betti} and \eqref{symp-pairing} give
the stated cohomology ring, Poincar\'e polynomial
and nonvanishing Euler class pairing, with $k$
here denoting the quaternionic dimension of $W$
minus one and $h$ corresponding to the class
$\xi$ used there.

It remains to identify the class that detects this first level.
The pair of roots $h,-h$ at the south pole becomes $h-u,-h+u$
at the north pole. In our convention this gives
\[
 a|_C=\frac{-(h-u)^2+h^2}{-u}=u-2h .
\]
The ordinary class $a_0$ generates $H^2(\Omega G;\Z)$ by
\cite[Corollary~7.3]{Geometry}, since the least positive
coefficient of its equivariant restriction at a fixed point
for the standard representation is one. We may thus take $\alpha=a_0$ in the ordinary orientation
convention in \cite[Section~7.2]{Geometry}. The lower sublevel retracts to the constant loop, and the only
attachment at the first positive critical value has index two.
Thus its relative Thom group in degree two is identified with
$H^0(C;\Z)=\Z$. Orient the negative bundle so that the Thom
class maps to the restriction of $a_0$. Since the Euler class is obtained by pulling back
the Thom class along the zero section, it coincides
with the restriction of $a_0$ to $C$. By the above
calculation we therefore have $e(\nu^-)=-2h=2x$.
\end{proof}

In what follows $W$ denotes the quaternionic subspace supporting the
first critical manifold. It is distinct from the real tangent space
denoted by $W$ in \cite[Equation~(9.2)]{Geometry}.

\begin{proposition}\label{first-subspace}
There is a quaternionic subspace $W\subset\HH^3$ of dimension $k+1$
such that $M=\HP(W)$ and $C=\CP(W)$, where the latter denotes the
complex lines in $W$. Write $U=W^\perp$, $\mathfrak s=\spp(W)$,
$\mathfrak u=\spp(U)$ and let $\mathfrak m$ be the space of
off-diagonal blocks. With respect to the indicated order of the three summands, the
metric operator has the form
\begin{equation}\label{eq:sp-first-block}
 P=\begin{pmatrix}
 \lambda I&T^*&0\\
 T&A&R^*\\
 0&R&B
 \end{pmatrix}.
\end{equation}
In particular, every $X\in\mathfrak s$ is stationary. Moreover, for a unit generator $Y$ of
quaternionic rank one in $\mathfrak s$, the full based kernel at
$\gamma_Y$ on $[0,2\pi]$ is given by differentiating conjugations
by $\Sp(W)$. In initial velocities it is $[\mathfrak s,Y]$.
\end{proposition}

\begin{proof}
The assertion follows from
Theorem~\ref{symplectic-support} applied to $\Sp(3)$,
with $k+1$ denoting the quaternionic dimension of $W$
in our present notation. In particular,
\eqref{eq:sp-first-block} is obtained directly from
\eqref{symp-metric}, with the same conventions for
the adjoints of $T$ and $R$.

Recall that $\Sp(W)$ is totally geodesic and that
its induced metric is $\lambda Q$. Nevertheless,
the component $TX$ of $PX$ in $\mathfrak u$ need not
vanish at this stage. Although it commutes with
$X\in\mathfrak s$ and hence does not affect its
stationarity, it may affect the linearized geodesic
equation in directions outside $\mathfrak s$.

By Theorem~\ref{symplectic-support}, the Jacobi
fields along $\gamma_Y$ vanishing at both endpoints
are identified, via their initial derivatives, with
$[\mathfrak s,Y]$, which has dimension $4k+2$.
Note that conjugation by elements of $\Sp(W)$
need not preserve the metric $g$ to give rise to
these Jacobi fields, since it preserves the family
of first geodesic loops.
\end{proof}

Recall from the preceding section that, in contrast
to the kernel for the entire loop, the kernel at the
midpoint of a first loop is always two-dimensional.
It corresponds to the tangent plane of the fiber
of the twistor projection \eqref{symp-twistor}.
Neither of these descriptions of the Jacobi kernel
extends automatically to higher critical levels.

By Proposition~\ref{first-subspace}, the possible
dimensions of $C$ are $10$, $6$ and $2$, corresponding
to quaternionic subspaces $W$ of dimensions $3$,
$2$ and $1$, respectively. In the first case
\eqref{eq:sp-first-block} reduces to $P=\lambda I$,
so the metric is biinvariant. Before considering
the remaining two cases, we record a lower bound
for the indices of iterated geodesics in a single
quaternionic line of $W$, which will be used in
Section~\ref{sec:two-levels}.

\begin{corollary}\label{line-index}
For every quaternionic line in $W$, the corresponding
subgroup $\Sp(1)$ is totally geodesic and round.
In particular, for each integer $l\geq1$ the $l$-fold
traversal of a geodesic circle of frequency one in
this subgroup has full based index at least $4l-2$.
\end{corollary}

\begin{proof}
By Theorem~\ref{symplectic-support}, the subgroup
$\Sp(W)$ is totally geodesic with biinvariant
metric $\lambda Q$. Its Lie subgroups are therefore
totally geodesic as well. In particular, the
subgroup associated with a quaternionic line in
$W$ is totally geodesic in $(G,g)$ and its induced
metric is the round metric on the unit quaternions
scaled by $\lambda$.

For a unit generator $Y$ in the Lie algebra of
this subgroup, the conjugate times in the interior
of the iterated geodesic $\exp_G(tlY)$ on $[0,2\pi]$
are given by
\[
 t_j=\frac{j\pi}{l}
 \qquad\text{for }j=1,\ldots,2l-1,
\]
each with multiplicity two, when considered
intrinsically in the subgroup.
By the Morse index theorem, the intrinsic index
is therefore $4l-2$. Since variations within the
subgroup are also admissible variations of the
ambient energy, the full based index is at least
as large.
\end{proof}

\section{Two lines with independently varying axes}\label{sec:two-lines}

We first consider the case $\dim_\HH W=2$.
By Proposition~\ref{first-subspace}, every generator
in $\spp(W)$ is stationary, although the metric
operator may still have a component in the
complementary line algebra. In order to eliminate
this component, we compare closed geodesics whose
generators have nonzero components on two orthogonal
quaternionic lines of $W$.

Since their periods depend on the ratio of the two
speeds, we first compare the possible choices of
axes for a fixed rational ratio and use the limiting
case in which one of the speeds vanishes.
We formulate the argument for two lines with
possibly different metric coefficients, so that
we can also apply it later when only one of the
lines belongs to the subspace supporting $C$.

\begin{lemma}\label{pole-comparison}
Consider a pointwise taut left invariant metric on $\Sp(k+1)$,
$k\ge2$, with $Q(X,Y)=-\operatorname{Re}\tr(XY)$. Let $U$
be a quaternionic line and let $L_1,L_2$ be two orthogonal
quaternionic lines in $U^\perp$. For unit vectors $Y\in\spp(L_1)$ and $Z\in\spp(L_2)$
and for $r\in\R$ put $X_r=Y+rZ$. Suppose that
\[
  PX_r=\mu Y+r\nu Z+\tau_r,
\]
where $\tau_r=L Y+rM Z$ for fixed $\mu,\nu>0$ and real linear
maps $L,M$ from the respective line algebras to $\spp(U)$.
Assume that along each $\gamma_Y$ the full kernel of the index form at
$2\pi$ is spanned by fields obtained by conjugation.
Then at each $r>0$ the difference $|\tau_r|-\mu$ cannot take
both strictly positive and strictly negative values as $Y,Z$
vary. In particular, $L=0$ or $M=0$.
\end{lemma}

\begin{proof}
All the $X_r$ are stationary. Fix $Y,Z$ for the moment and write
$K=-\ii\ad_{X_r}$ and $J=-\ii\ad_{PX_r}$ on the complexified
algebra. We examine the form $F_{X_r}(\sigma)$ near $\sigma=1$.
On a diagonal line algebra the possible absolute values of the
weights of $K$ are $0,2,2r$. On a quaternionic off-diagonal
block the two diagonal entries of $X_r$ act by left and negative
right multiplication. Since they commute, the possible absolute
values here are $0,1,r,1+r,|1-r|$.

For $r>0$ outside $\{1/2,1,2\}$ the weight space for $-1$ is
therefore a fixed subspace $D$. It comes from the blocks joining
$L_1$ to the lines of $(L_1\oplus L_2)^\perp$. On the block
joining $L_1$ to $U$ its complex dimension is two, and the two
eigenvalues of $J$ on that weight space are
\[
                       -\mu+|\tau_r|\qquad\text{and}\qquad -\mu-|\tau_r|.
\]
Indeed the left weight is fixed. Right multiplication by an
imaginary unit anticommuting with the direction of $\tau_r$
interchanges the two right weights when $\tau_r\ne0$. At zero
both eigenvalues are $-\mu$. On the other $2(k-2)$ dimensions of
$D$ the operator $J$ is $-\mu I$.

To determine the change in the index of
$F_{X_r}(\sigma)$ as $\sigma$ passes through one,
we also need to control its restriction to the
orthogonal complement $E:=D^\perp$.
Denoting compressions to $E$ by a subscript,
we consider the polynomial in $r$ given by
\[
 d(r):=\det\big(P_E(K_E+I)-J_E\big).
\]
We will show that this polynomial is not identically
zero by evaluating it at $r=0$.

For this purpose we keep the subspace $D$ fixed.
At $r=0$, however, the weight space of $K$
corresponding to $-1$ contains an additional
subspace $D'$ arising from the block between
$L_1$ and $L_2$. Thus the entire weight space
at $r=0$ is $D\oplus D'$.
Since $K+I$ vanishes on $D'$ and the term $LY$
is supported on $U$, the operator in the
determinant acts on $D'$ as $\mu I$.
In particular, $D'$ is invariant under this
operator.

On identifying $E/D'$ with $E\ominus D'$, the
induced operator can be written as the product
of the compression of the Hermitian operator
at frequency one described in
Section~\ref{returnreview} and the restriction
of $K+I$ to $E\ominus D'$.
The former is invertible by
\cite[Lemma~5.4]{Geometry} and our hypothesis
on the full Jacobi kernel at $\gamma_Y$,
while the latter is invertible because we have
removed the entire weight space corresponding
to $-1$.
It follows that $d(0)\ne0$, so $d$ is not
identically zero.

For all but finitely many choices of $r$,
the compression of $F_{X_r}(\sigma)$ to $E$
therefore extends to an invertible operator
at $\sigma=1$. Its index consequently remains
unchanged as $\sigma$ passes through one.
To determine the change in the index of the
full operator, it thus suffices to study the
Schur complement on $D$. Since the off-diagonal
terms between $D$ and $E$ come only from $P$,
this Schur complement has the form
\[
 -\frac{J|_D}{\sigma-1}+O(1).
\]
By the above calculation of the eigenvalues
of $J|_D$, the negative index on the left
minus that on the right is $2(k-2)+2$ if
$|\tau_r|<\mu$ and $2(k-2)$ if $|\tau_r|>\mu$.
We do not need to determine the index change
in the case of equality.

Suppose now that two pairs of axes give opposite
strict signs of $|\tau_r|-\mu$ for some $r>0$.
By continuity, we can choose a positive rational
value of $r$ for which these signs persist and
which avoids the finite exceptional sets for
both pairs. The advantage of choosing $r$
rational is that all geodesics arising from
the product of the two spheres of axes then
have a common period $2\pi m$, where $m$ is
a positive integer chosen such that $mr$
is integral.
Since this family is connected, its full based
nullity is constant on each iterate by
\cite[Proposition~2.3]{Geometry}. Hence
\cite[Proposition~5.3]{Geometry} implies that
the one-sided indices at frequency one are
independent of the choice of axes. This
contradicts the different index changes
obtained above for the two pairs.

To deduce the last assertion of the lemma, suppose that both
maps are nonzero. If both are singular,
take unit vectors in their kernels for one pair and choose $MZ\ne0$
for another. At large $r$ the signs are opposite. If either map
is onto, we can choose nonzero collinear images of unit vectors,
of lengths $a,b$ for $L,M$, respectively. At
$r=\max(a,\mu)/b$ one has
\[
                     |a-rb|<\mu<a+rb .
\]
Changing the sign of one axis again gives both signs.
\end{proof}

\subsection{The metric on the complementary column}

In \eqref{eq:sp-first-block} we now write
$T_{\rm all}$ and $R_{\rm all}$ for $T$ and $R$
to emphasize that the decomposition is determined
by the entire subspace $W$, whereas the block
$R(q)$ in \cite[Equation~(9.1)]{Geometry}
refers to the decomposition determined by a
single line in $W$.

We apply Lemma~\ref{pole-comparison} with $k=2$,
$U=W^\perp$ and $\mu=\nu=\lambda$.
The required description of the full Jacobi
kernel is provided by
Proposition~\ref{first-subspace}.
Consequently, for every orthogonal decomposition
of $W$ into two quaternionic lines, $T_{\rm all}$
vanishes on at least one of the two line algebras.

If the restriction of $T_{\rm all}$ to one line
algebra were nonzero, it would remain nonzero
for all lines in some open neighborhood in
$\HP(W)$. By the preceding observation,
$T_{\rm all}$ would then vanish on the line
algebras corresponding to their orthogonal
complements in $W$, which also form an open
subset of $\HP(W)$.
Since the orthogonal projection $\Pi_L$ depends
real analytically on $L$, so does the function
\[
 L\longmapsto
 \big\|T_{\rm all}\circ(X\mapsto\Pi_L X\Pi_L)
 \big\|_{\rm HS}^2
\]
on the connected projective line $\HP(W)$,
where $\|\cdot\|_{\rm HS}$ denotes the
Hilbert--Schmidt norm.
As this function vanishes on a nonempty open
subset, it must vanish identically. Hence
$T_{\rm all}$ vanishes on every line algebra
and thus on the whole of $\spp(W)$ by the
spectral theorem for skew-Hermitian quaternionic
matrices.

Having shown that $P$ acts as $\lambda I$ on
$\spp(W)$, it remains to determine the metric
on its orthogonal complement.
To this end, we consider the adjoint orbit of
orthogonal complex structures, on which the
remaining terms of the quadratic form depend
only on the last column.
We equip this column with its Euclidean metric,
so that its off-diagonal entries have half the
weight they have in the full matrix.

\begin{lemma}\label{column-parity}
Let $W$ be a quaternionic hyperplane in $\HH^n$, $n\ge2$, and
write $U=W^\perp$. Suppose that $PX=\lambda X$ in the full
algebra for $X\in\spp(W)$ and that $p$ is perfect Morse--Bott
over $\Z_2$ on the adjoint orbit
\[
        \mathcal O_n=\{X\in\spp(n)\mid X^2=-I\}.
\]
Then $R_{\rm all}=0$ in the decomposition
\eqref{eq:sp-first-block} for $W$ and $U$, and there is
an $\alpha>0$ such that
\[
       A=\alpha I\qquad\text{and}\qquad
       B=\tfrac12(\lambda+\alpha)I.
\]
\end{lemma}

\begin{proof}
Recall that $\mathcal O_j=\Sp(j)/\mathrm U(j)$ has dimension
$j(j+1)$ and total Betti number $2^j$, with homology only in
even degrees. Indeed, a linear height function given by a diagonal element
with distinct positive frequencies has precisely the $2^j$
diagonal sign choices as critical points. On each real root
plane tangent to the orbit the two commuting adjoint actions of
the height vector and the critical point are nonzero multiples
of the same rotation. The Hessian is definite on this plane and
distinct planes are orthogonal for the Hessian. Thus the height function
is Morse with even indices. Put $\mathcal O_0=\{*\}$.

Choosing the last basis vector in $U$, we write
an element of $\mathcal O_n$ in the form
\[
 X=\begin{pmatrix}
 Y&w\\
 -w^*&z
 \end{pmatrix}.
\]
The condition $X^2=-I$ then gives
\[
 |w|^2+|z|^2=1,\qquad
 Yw=-wz
 \qquad\text{and}\qquad
 Y^2-ww^*=-I.
\]
We claim that the last column ranges over the
entire unit sphere in
$\HH^{n-1}\oplus\operatorname{Im}\HH$.

Indeed, if $w\ne0$, the second equation
determines the restriction of $Y$ to the
quaternionic line spanned by $w$, on which
the third equation is then automatically
satisfied. On its orthogonal complement,
$Y$ can be any orthogonal quaternionic linear
complex structure. By choosing complementary
frames locally, we see that the column map
is a submersion over the set of columns
with $w\ne0$, with fiber $\mathcal O_{n-2}$.
For $w=0$, the third equation reduces to
$Y^2=-I$, so that the inverse image of
the sphere of columns $(0,z)$ is
$\mathcal O_{n-1}\times S^2$.

Since $P$ acts by $\lambda$ on the full upper block and
$Q(X,X)=n$, on the orbit $p(X)=n\lambda+f(w,z)$, where
\[
 f(w,z)=Q((A-\lambda I)z,z)+2Q(R_{\rm all}z,w)
                          +Q((B-\lambda I)w,w).
\]
In pairings with $Q$ the vector $w$ stands for the entire
off-diagonal matrix. 
We claim that the quadratic form $f$ is a scalar
multiple of the squared norm in the column metric.
Suppose instead that it has at least two distinct
eigenvalues and let $r$ be the dimension of its
lowest eigenspace.

If each of the two lowest eigenspaces contains
a column with $w\ne0$, particularly simple
information about the corresponding critical
manifolds can be obtained from the submersion
property of the column map.
At a point above a unit vector in the lowest
eigenspace with $w\ne0$, the dimension of the
critical manifold is
$r-1+\dim\mathcal O_{n-2}$.
At a point above such a vector in the second
eigenspace, the index is $r$.
By \cite[Lemma~4.1]{Geometry}, both the dimensions
and the indices of the critical manifolds are
even. Since $\dim\mathcal O_{n-2}$ is even, the
two conclusions are incompatible.

At least one of these two eigenspaces must
therefore be contained entirely in the subspace
given by $w=0$.
By the submersion property of the column map
away from this subspace, a critical point
with $w\ne0$ must lie above a unit eigenvector
of $f$. Hence every critical point at the
value corresponding to the eigenspace under
consideration lies in
$\mathcal O_{n-1}\times S^2$.

For a unit eigenvector $(0,z)$ in this eigenspace,
the entire fibers over $(0,z)$ and $(0,-z)$
consist of critical points. Consider the
critical component containing the first fiber.
Its dimension is even and is at least
$\dim\mathcal O_{n-1}$.
If equality holds, the fiber is both open and
closed in this component and hence coincides
with it. Negation then gives a second critical
component of the same type over $(0,-z)$.
Otherwise, since the dimension of
$\mathcal O_{n-1}\times S^2$ is only two larger
than that of the fiber, the critical component
must have the dimension of the product and
hence coincide with the entire product.

In the first case the two components contribute
$2\cdot 2^{n-1}=2^n$ to the sum of the Betti
numbers of the critical manifolds, while in the
second case the product itself contributes
$2^n$. Thus in either case the critical
manifolds at this value already account for
the entire homology of $\mathcal O_n$.
As every other eigenvalue of $f$ would give
rise to a further critical point by surjectivity
of the column map, this contradicts perfection.

We conclude that $f(w,z)=\eta(|w|^2+|z|^2)$
for some $\eta\in\R$.
By polarization and the identity
$Q(w,w)=2|w|^2$, we obtain the asserted form
of the remaining blocks with
$\alpha=\lambda+\eta$.
\end{proof}

\begin{corollary}\label{exclude-six}
The first critical manifold of $\Sp(3)$ cannot have dimension six.
\end{corollary}

\begin{proof}
The orbit $\mathcal O_3$ is integral, so \cite[Proposition~3.1]{Geometry} and the vanishing
of $T_{\rm all}$ allow us to apply Lemma~\ref{column-parity}.
For any quaternionic line $L\subset W$, the blocks connecting $L$
and $W\ominus L$ to $U$ have opposite signs under conjugation by
the midpoint belonging to $L$. Merely knowing $R_{\rm all}=0$
would leave open the possibility of a mixed term between these
blocks. The scalar action of $B$ rules this out. Thus each of
these midpoints acts isometrically by conjugation.

At this point, biinvariance of the metric also
follows directly from the rigidity criterion
in \cite[Theorem~B]{Geometry}.
However, the above description of the metric
operator allows us to see directly why the
two remaining metric coefficients must agree.

Indeed, on $\spp(L\oplus U)$ the metric operator
has precisely the form considered in
\cite[Lemma~5.6]{Geometry}, with diagonal
coefficients $\lambda$ and $\alpha$ and
with vanishing additional term.
We may therefore choose any real two-plane
in the quaternionic off-diagonal space and
apply the lemma to obtain $\lambda=\alpha$.
Consequently, $P=\lambda I$ on the whole algebra,
so that all quaternionic lines of $\HH^3$ support
first geodesic loops. This contradicts our
assumption that the first critical manifold
has dimension six.
\end{proof}

\section{Low degrees of the symplectic loop space}

By Proposition~\ref{first-subspace} and
Corollary~\ref{exclude-six}, the remaining case
is $C=\CP^1$. To locate the critical manifolds
at higher energy levels and relate them to
integral generators, we need more detailed
information about the cohomology ring of
$\Omega\Sp(3)$ in low degrees.
We are particularly interested in the classes
obtained by clutching, since their restrictions
can be computed on families of homomorphisms,
independently of whether these are geodesics
for the given metric.

Following the finite-dimensional approach
underlying Bott's symplectic periodicity theorem
\cite[Theorems I and II]{Bott59}, we obtain the
required information from the cohomology of
the Lagrangian Grassmannian. While the classical
presentation of its cohomology ring is recalled
in \cite[pp.~2--3]{KT}, it will be convenient
for our purposes to work with square-free
products of Chern classes, that is, products
in which each Chern class occurs at most once.
We give a direct argument that these products
form an additive integral basis, which will
then allow us to express the clutching classes
of degrees two and six in terms of these
generators.

Although tautness is understood with respect
to $\Z_2$, the integral normalization of these
classes is essential for the subsequent
arguments, some of which involve dividing an
integral class by two before reducing its
coefficients modulo two.

\subsection{The Lagrangian Grassmannian}

Let $\mathcal L_n$ be the manifold of complex Lagrangian $n$-planes
in $\mathbb{C}^{2n}$ for the standard complex symplectic form $\omega$, and
let $S$ be its tautological bundle.

\begin{lemma}\label{lagrangian-basis}
The square-free monomials in $c_i(S^*)$, $1\leq i\leq n$, including
the empty monomial, are an additive integral basis of the cohomology
of $\mathcal L_n$. Moreover, $c(S)c(S^*)=1$.
\end{lemma}

\begin{proof}
The form $\omega$ identifies the quotient of the trivial bundle by $S$
with $S^*$. This gives the identity of total Chern classes.

To prove the basis assertion by induction on $n$,
we fix a line $\ell=\mathbb{C}e$.
Throughout this proof, orthogonal complements
are taken with respect to the symplectic form.
The Lagrangian planes containing $\ell$ form a
submanifold $Z$ which can be identified with the
Lagrangian Grassmannian of $\ell^\perp/\ell$.

We can also describe $Z$ as the zero set of the
section of $S^*$ given by
\[
 L\longmapsto\omega(e,\cdot)|_L.
\]
Indeed, since $L^\perp=L$ for every Lagrangian
plane $L$, this section vanishes precisely when
$e\in L$.
In a local chart obtained by taking graphs over
$L$ into a complementary Lagrangian plane, the
tangent vectors are identified with symmetric
bilinear forms on $L$. At a zero of the section,
its differential is, up to sign, given by
contraction of such a bilinear form with $e$.
As every linear form on $L$ can be obtained in
this way, the section is transverse to the
zero section. Consequently, $Z$ represents the
Poincar\'e dual of the top Chern class $c_n(S^*)$.

There is also a projection of $\mathcal L_n\setminus Z$ onto
$\mathcal L_{n-1}$ given by
\[
              L\longmapsto (L\cap\ell^\perp+\ell)/\ell .
\]
In fact $L$ is then transverse to $\ell^\perp$, since otherwise
$\ell\subset L^\perp=L$. Choose $f$ with $\omega(e,f)=1$ and identify
$\ell^\perp/\ell$ with the symplectic complement of $\mathbb{C} e+\mathbb{C} f$.
Over a plane $B$ of this smaller space the intersection $L\cap\ell^\perp$
is the graph of a linear form $\varphi$ on $B$ in the $e$-direction.
A last vector of $L$ may be written $f+z+te$, where $z$ belongs to the
smaller symplectic space. The equations
\[
          0=\omega(f+z+te,b+\varphi(b)e)
           =\omega(z,b)-\varphi(b)\qquad\text{for all }b\in B,
\]
determine $z$ modulo $B$. Choosing a complement to $B$ locally makes this
representative unique, upon adding a graph vector and adjusting $t$.
In these local coordinates the free parameters are the linear
form $\varphi$ and the scalar $t\in\mathbb{C}$. Thus the projection
is a locally trivial bundle with contractible fibers.

On $Z$, the quotient of $S$ by the constant
line $\ell$ is the tautological bundle of the
smaller Lagrangian Grassmannian. On the complement
of $Z$, the kernel of projection onto the
$f$-coordinate is the pullback of that same
tautological bundle under the projection described
above. Since the remaining line is trivial in
both cases, the Chern classes of $S^*$ restrict
to the corresponding Chern classes of the smaller
dual tautological bundle.
By the induction hypothesis and the contractibility
of the fibers of the projection, the square-free
monomials omitting $c_n(S^*)$ therefore restrict
to an additive basis on $\mathcal L_n\setminus Z$.
In particular, the restriction map is surjective
in every degree. By exactness, the connecting
homomorphisms in the Gysin sequence of $Z$ vanish,
and the sequence reduces to the short exact
sequences
\[
 0\longrightarrow H^{j-2n}(Z;\Z)
 \xrightarrow{i_!} H^j(\mathcal L_n;\Z)
 \longrightarrow H^j(\mathcal L_n\setminus Z;\Z)
 \longrightarrow 0 .
\]
By the induction hypothesis, the same monomials
also restrict to an additive basis on $Z$.
Since $i_!(1)=c_n(S^*)$, the projection formula
identifies their images under the Gysin map
with their products with $c_n(S^*)$.
Together with the monomials omitting $c_n(S^*)$,
these thus form an additive integral basis of
$H^*(\mathcal L_n;\Z)$, completing the induction
starting with $\mathcal L_0$ a point.
\end{proof}

\begin{lemma}\label{loop-degrees}
Through degree twelve the integral cohomology of $\Omega\Sp(3)$ has
an additive basis of square-free products in classes $c_i$ of degree
$2i$. The ranks in degrees $0,2,\ldots,12$ are therefore respectively
\[
                     1,\ 1,\ 1,\ 2,\ 2,\ 3,\ 4 .
\]
In particular
\begin{equation}\label{eq:levels-Chern}
               c_1^2=2c_2\qquad\text{and}\qquad c_2^2=2c_1c_3-2c_4 .
\end{equation}
Write a bar for reduction modulo two. In this range the squares of the
$\bar c_i$ vanish and
\begin{align}
  \mathrm{Sq}^2\bar c_i
     &=\bar c_1\bar c_i+(i-1)\bar c_{i+1}, \label{eq:levels-Sq}\\
  \mathrm{Sq}^2(\bar c_1\bar c_2)
     &=\mathrm{Sq}^2\bar c_3=\bar c_1\bar c_3\ne0 .
     \label{eq:levels-Sq6}
\end{align}
\end{lemma}

\begin{proof}
Consider first the biinvariant metric on $\Sp(n)$ for $n\geq6$ and
paths from $I$ to $-I$. On the interval $[0,1]$ their critical points
are $t\mapsto\exp_{\Sp(n)}(\pi tX)$, where $X$ is conjugate to a
diagonal matrix with entries $\ii k_i$ and $k_i$ positive odd integers.
These are exactly the logarithms in the diagonal torus, allowing for
changes of sign by conjugation.
Since the endpoint is central, the connected critical
manifolds are the adjoint orbits of these logarithms.
The energy is Morse--Bott along each of these orbits,
as recalled in \cite[Section~2.1]{Geometry}.

At the minimum all $k_i=1$. The corresponding $X$ are the orthogonal
complex structures commuting with the quaternionic structure.
Their $+\ii$-eigenspaces are Lagrangian. Indeed, the quaternionic
antilinear structure takes the $+\ii$-eigenspace onto its Hermitian
orthogonal complement, the $-\ii$-eigenspace. Conversely, for a
Lagrangian plane these two spaces are determined in just this way and
prescribing the two eigenvalues recovers $X$. This identifies the
minimum with $\mathcal L_n$.

On any other orbit we may take $k_1\geq3$. In the real root plane for
the long root $2e_1$ the interior conjugate times satisfy
$t\,2k_1\in2\Z_{>0}$, $0<t<1$. There are at least two such times.
For every $j>1$ the root $e_1+e_j$ gives at least one, since
$k_1+k_j\geq4$ and the condition is $t(k_1+k_j)\in2\Z_{>0}$.
These conditions follow by integrating the rotations in the
differential of the exponential up to time $t$. Each plane contributes
two at each of its times, including when several roots contribute at
once. Thus the index is at least $4+2(n-1)=2n+2\geq14$.
Thus every critical manifold above the minimum
has index at least fourteen. By the Morse--Bott
description of the energy sublevels and the
Thom isomorphism, the attachments above the
minimum do not change the cohomology in degrees
at most twelve. Hence the inclusion of the
minimum manifold $\mathcal L_n$ into the path
space induces an isomorphism in these degrees.

By appending a fixed path from $-I$ back to $I$,
we obtain a homotopy equivalence of this path
space with $\Omega\Sp(n)$.
To compare the latter with $\Omega\Sp(3)$,
recall that taking the last column gives the
fibration
\[
 \Sp(m)\longrightarrow\Sp(m+1)
 \longrightarrow S^{4m+3}.
\]
After looping, the base $\Omega S^{4m+3}$
is $(4m+1)$-connected. For $m\geq3$, the
Serre spectral sequence of the resulting
fibration therefore shows that restriction
to the fiber induces an isomorphism in
cohomology through degree twelve.

We can thus identify the cohomology of
$\Omega\Sp(3)$ through degree twelve with
that of the finite-dimensional minimum
manifold $\mathcal L_n$ for $n\geq6$.
Since all these comparisons are induced
by continuous maps, they respect products,
changes of coefficients and cohomology
operations. Moreover, the entire comparison
is independent of the given metric on $\Sp(3)$.
We transfer the Chern classes of $S^*$ by the two isomorphisms. We may
equally well use $S$, changing $c_i$ by $(-1)^i$ simultaneously.
Lemma~\ref{lagrangian-basis} gives the ranks by counting partitions into distinct
parts, or by expanding $\prod_{i=1}^n(1+t^{2i})$. The components in
degrees four and eight of $c(S)c(S^*)=1$ give
\eqref{eq:levels-Chern}. 
Modulo two, the Chern classes of $S$ and $S^*$
coincide. Thus the same identity shows that
the square of the total Chern class is one,
and hence $\bar c_i^2=0$ for $i>0$.

To compute the Steenrod squares, we use the
splitting principle and write the Chern classes
as elementary symmetric functions in the Chern
roots of degree two. Recall that $\mathrm{Sq}^2$
takes each such root to its square, while
$\mathrm{Sq}^1$ vanishes on it.
By the Cartan formula, applying $\mathrm{Sq}^2$
to a square-free product of roots amounts to
summing the products obtained by squaring
exactly one of its factors.
On the other hand, in the product of the
first and the $i$-th elementary symmetric
functions, each term with a repeated root
occurs once, while each square-free term
occurs $i+1$ times. Comparing these terms
with the preceding description of
$\mathrm{Sq}^2\bar c_i$ gives
\[
 \mathrm{Sq}^2\bar c_i
 =\bar c_1\bar c_i+(i-1)\bar c_{i+1},
\]
since $i+1\equiv i-1$ modulo two.
This proves \eqref{eq:levels-Sq}.
Applying the formula and the Cartan formula
to $\bar c_1\bar c_2$ and $\bar c_3$ yields
\eqref{eq:levels-Sq6}, where the nonvanishing
of $\bar c_1\bar c_3$ follows from the
additive integral basis established above.
\end{proof}

\subsection{The classes of the standard representation}

Having determined the cohomology ring of the
loop space in low degrees, we return to the
clutching classes $a$ and $b$ introduced in
the study of the first critical manifold.
Our next aim is to compute their restrictions
to integral orbits of arbitrary profile.

Recall from the discussion preceding
Proposition~\ref{first-classes} that on a
family of homomorphisms the equivariant
fiber integral is obtained by dividing the
difference of the northern and southern
restrictions by $-u$.
Since the rebasing action is trivial on such
a family, the calculation takes place in a
polynomial ring in $u$ over its ordinary
cohomology, where multiplication by $u$
is injective.

The integral generator $X$ of a homomorphism
$\gamma_X(t)=\exp_G(tX)$ has profile $(k_1,k_2,k_3)$, counting the
nonnegative quaternionic frequency magnitudes with multiplicities.
In particular, the six complex frequencies are the three pairs
$\pm k_i$. Write
\[
             m:=\sum_i k_i^2\qquad\text{and}\qquad s:=\sum_{i<j} k_i^2 k_j^2 .
\]
Let $\OO=\CP^5$ be the orbit of profile $(1,0,0)$ and let
$h=c_1(L_+)$ for its positive eigenline.

\begin{lemma}\label{clutching-marks}
On a single homomorphism and on the whole orbit $\OO$, respectively,
the restrictions of the two classes are
\[
\begin{array}{c|cc}
     & a& b\\ \hline
 \gamma_X & m u &-s u^3\\[2pt]
 \OO      &u-2h &(u-2h)h^2 .
\end{array}
\]
On a general integral orbit let $E_k$ be the eigenspace bundle for
$\ii k$, $k>0$. Then
\[
                   a_0=-2\sum_{k>0} k\,c_1(E_k)
\]
on this orbit. Moreover, $a_0$ generates
$H^2(\Omega G;\Z)$.
\end{lemma}

\begin{proof}
A homomorphism is fixed by rebasing, independently of whether
$[PX,X]=0$. At an individual homomorphism the northern fiber representation
has complex weights $-k_i,k_i$ by the construction of the
equivariant clutching bundle. Each pair of character lines has
total Chern class $(1-k_i u)(1+k_i u)=1-k_i^2u^2$.
The Whitney product formula gives $\prod_i(1-k_i^2u^2)$ as
the total northern class. All southern weights are zero, so
the total southern class is one. Taking terms in degree
four gives $-\sum_i k_i^2 u^2=-m u^2$, and taking terms in
degree eight gives $\sum_{i<j}k_i^2 k_j^2 u^4=s u^4$.
Integration over the sphere divides their difference by
$-u$ in the cohomology of this fixed point.

Over an integral orbit, each Chern root $x$
of $E_k$ is paired with the Chern root $-x$
of its quaternionic conjugate.
At the north pole these two roots become
$x-ku$ and $-x+ku$, respectively, while the
block of frequency zero remains unchanged.
Since the underlying bundle over the orbit
is trivial before introducing the circle
weights, the Whitney product formula gives
the total northern Chern class as the product
of the ratios
\[
                         \frac{1-(x-ku)^2}{1-x^2}.
\]
The term of degree four from each ratio is $2kux-k^2u^2$. Dividing
by $-u$ and then forgetting the action yields the formula for $a_0$.
On $\OO$ the only ratio is
\[
                  1+\frac{2uh-u^2}{1-h^2}.
\]
Its terms of degrees four and eight give both entries of the second
row. In particular, $a_0|_{\OO}=-2h$. That $a_0$ generates $H^2(\Omega G;\Z)$ was already
shown in the proof of Proposition~\ref{first-classes},
using \cite[Proposition~7.1 and Corollary~7.3]{Geometry}.
\end{proof}

We specify the simultaneous sign choice in Lemma~\ref{loop-degrees}. The
following computation also locates the second clutching class among
the two generators in degree six.

\begin{lemma}\label{products-and-operations}
For a common choice of $S$ or $S^*$ in the comparison of
Lemma~\ref{loop-degrees} we have
\[
                   a_0=c_1\qquad\text{and}\qquad b_0=3c_3-c_1c_2 .
\]
\end{lemma}

\begin{proof}
In $\Sp(n)$ let $g_L(t)$ denote the shortest
path from $I$ to $-I$ corresponding to
$L\in\mathcal L_n$.
As in the proof of Lemma~\ref{loop-degrees},
we obtain a family of based loops by
concatenating $g_L$ with the reverse of
$g_{L_0}$ for a fixed plane $L_0$.

For the clutching construction it is more
convenient to use the homotopic family
given by $g_L(t)g_{L_0}(t)^{-1}$.
Indeed, under the map
\[
 (s,t)\longmapsto g_L(s)g_{L_0}(t)^{-1}
\]
from the unit square to $\Sp(n)$, the bottom
and right edges together describe the
original concatenation, since
$-I\,g_{L_0}(t)^{-1}=g_{L_0}(1-t)$.
Deforming this path in the square to the
diagonal gives the desired homotopy,
continuously in $L$.

In the complex standard representation
\[
 g_L(t)=e^{-\ii\pi t} A_L(t)\qquad\text{with}\qquad
 A_L(t)=I+(e^{2\pi\ii t}-1)\Pi_L ,
\]
where $\Pi_L$ is Hermitian projection onto $L$. 
The scalar phases cancel in the product
$g_Lg_{L_0}^{-1}$, so that the clutching
function of the family is $A_LA_{L_0}^{-1}$.
To compute the Chern classes, we would like
to separate the contributions of its two
factors. This can be done without changing
the stable vector bundle by replacing the
product of the two transition functions
with their direct sum.

Indeed, after adding a trivial bundle of
the same rank, the stabilized transition
function is the product
\[
 \diag(A_L,I)\diag(A_{L_0}^{-1},I).
\]
Conjugating only the second factor by real
block rotations through angles from zero
to $\pi/2$ gives a homotopy from
$\diag(A_{L_0}^{-1},I)$ to
$\diag(I,A_{L_0}^{-1})$.
The resulting transition function is
$\diag(A_L,A_{L_0}^{-1})$.
If $H_z$ is the sphere line clutched by $e^{2\pi\ii t}$ and
$z=c_1(H_z)$, the first block thus gives $S\otimes H_z$ together
with the unchanged complement of $S$. The second gives $n$ copies of
$H_z^{-1}$ and a trivial bundle. For roots $x_i$ of $S$ the total
class is
\[
 \frac{c(S\otimes H_z)}{c(S)}(1-z)^n
 =\prod_i\left(1+\frac{z}{1+x_i}\right)(1-z)^n
 =1+z\left(\sum_i\frac{1}{1+x_i}-n\right),
\]
since $z^2=0$.
Expanding the coefficient of $z$ in the
last expression, we obtain
$-\sum_i x_i$ and $-\sum_i x_i^3$ as the
terms contributing to the second and
fourth Chern classes, respectively.
Writing $\epsilon:=\int_{S^2}z=\pm1$ for
the common orientation convention of
the two clutching classes, their ordinary
fiber integrals are thus given by
\[
 a_0=-\epsilon\sum_i x_i
 \qquad\text{and}\qquad
 b_0=-\epsilon\sum_i x_i^3.
\]
Choosing $c_i$ to be the elementary
symmetric functions in the roots
$-\epsilon x_j$ amounts to choosing
either $S$ or $S^*$ simultaneously for
all degrees.
With this choice we have $a_0=c_1$,
while Newton's identity together with
\eqref{eq:levels-Chern} gives
\[
             b_0=c_1^3-3c_1c_2+3c_3=3c_3-c_1c_2 .
\]
The column inclusions used in Lemma~\ref{loop-degrees} add only trivial
summands to the standard representation. Hence these formulas hold
with the same orientation on $\Omega\Sp(3)$.
\end{proof}

\section{Minimizing over a class of involutions}\label{sec:optimal}

By Corollary~\ref{exclude-six}, the remaining case
in the proof for $\Sp(3)$ is that $C=\CP(W)$
for a single quaternionic line $W$.
All loops in $C$ then have the same midpoint,
the involution with negative quaternionic line $W$.
To compare the metric on two different line
algebras, we must therefore find a second line
by considering geodesics at higher energy levels.

For this purpose, we consider involutions whose
negative eigenspaces are quaternionic two-planes.
For the biinvariant metric, the minimizing paths
from the identity to such an involution are
parametrized by the orthogonal complex structures
on its negative two-plane that commute with right
quaternionic multiplication.
We will show that the same description holds
for our metric at an involution nearest to the
identity in this conjugacy class, provided that
one of the corresponding doubled minimizing
paths has full based index six.

For a quaternionic two-plane $E$ let $q_E$ act by $-I$ on $E$ and
by $I$ on $E^\perp$. We call $E$, or $q_E$, optimal if
$d_g(e,q_E)=d_g(e,I_2)$. There is at least one such plane by
compactness. We say that an integral generator has type $j$ if its
midpoint belongs to $I_j$. Put
\begin{equation}\label{eq:type-two-minimum}
 \delta=\min\{p(X)\mid \exp_G(2\pi X)=e\text{ and }\exp_G(\pi X)\in I_2\}.
\end{equation}
As in the argument leading to
\eqref{eq:first-integral-sp}, the minimum is
attained and its minimizers are stationary,
since the condition on the midpoint is
invariant under conjugation.
By \cite[Corollary~3.3]{Geometry} we have
$d_g(e,I_2)^2=\pi^2\delta$, so the first half
of each corresponding geodesic loop is a
shortest path from $e$ to $I_2$.

Let
\[
 N_E=\{X\in\spp(E)\mid X^2=-I_E\},
\]
where, as usual, a Lie algebra element on a subspace is extended
by zero on the orthogonal complement. For orthogonal quaternionic
lines $L_1,L_2$ write $\mathfrak m_{L_1L_2}$ for the real
four-dimensional space of skew Hermitian off-diagonal blocks
between them.

\begin{proposition}\label{optimal-plane}
Suppose that some minimizer in \eqref{eq:type-two-minimum}
generates a geodesic loop of full based index six. Then the
minimum of $p$ on the orbit of profile $(1,1,0)$ is $\delta$, and
its minimum set is the union of $N_E$ over the optimal planes.
For each such $E$, all minimizing paths to $q_E$ on $[0,\pi]$
are precisely the restrictions of the loops generated by $N_E$.

Moreover, every optimal plane contains $W$ and can thus be
written as $E=W\oplus V$. With
$\beta=\delta-\lambda$ we have
\[
             \lambda<\beta=\max_{\CP(E)}p<\delta ,
\]
where $\CP(E)$ parametrizes the primitive generators supported
on $E$. In the splitting $E=W\oplus V$ put
$L=\diag(\lambda,\beta)$ and $U_0=E^\perp$. Then
\begin{equation}\label{eq:plane-operator}
  PY=\tfrac12(LY+YL)+T'Y
  \qquad\text{for all }Y\in\spp(E),
\end{equation}
where $T'Y\in\spp(U_0)$.
\end{proposition}

It is important that the index hypothesis in
this proposition concerns the energy on the
full space of based loops, rather than its
restriction to a space of paths or to a sector.
We impose no upper bound on $\delta$, nor do
we assume that it is the first level at which
a nonzero profile other than the primitive
one occurs.

The proof of the proposition occupies the
following parts of this section and
Section~\ref{sec:rebasing-minimum}.
Throughout this argument we assume the index
hypothesis, which will subsequently be
verified in Proposition~\ref{prop:order-six}.

\subsection{The two endpoint problems}

For $q^2=e$ we denote by $M(q)$ the set of minimizing
paths in $\mathcal P(e,q)$ parametrized on $[0,\pi]$. Two maps on this
path space will be used repeatedly. We denote doubling by $j$
and translated reversal by $\tau$, defined by
\[
 j(\alpha)=\alpha*(q\alpha)\qquad\text{and}\qquad
 (\tau\alpha)(t)=q\alpha(\pi-t).
\]
Here $*$ is concatenation, keeping both intervals of length $\pi$.
By left invariance and invariance of energy under reversal,
$\tau$ preserves the energy. If $q\ne e$, it acts freely since a
fixed path would satisfy $\alpha(\pi/2)=q\alpha(\pi/2)$. Reversal
of the doubled loop gives $j(\tau\alpha)$.

For $0\le i\le3$ let $\mathcal P_i$ be the sector of based loops
fixed by the half-rotation $R_\pi$ with midpoint in $I_i$.
Writing $q=\gamma(\pi)$, we can express the fixed point
condition as $\gamma(t+\pi)=q\gamma(t)$.
Thus doubling identifies the paths
from $e$ to $I_i$ with $\mathcal P_i$ and multiplies their energy
by two. Evaluation at the endpoint of the path gives a fibration
\begin{equation}\label{eq:sector-evaluation}
           \mathcal P(e,q)\longrightarrow\mathcal P_i\longrightarrow I_i
           \qquad\text{for }q\in I_i.
\end{equation}
For a local trivialization near $q$, translate each path pointwise
on the left by $\exp_G(tZ/\pi)$ with $\exp_G Z=q'q^{-1}$ and $Z$
small, taking its endpoint to $q'$. The fiber is connected since
$G$ is simply connected. Consequently each sector is connected.

Let $A$ denote the entire family of minimizing
paths from $e$ to $I_2$. Using the identification
by doubling, we also regard $A$ as a subset
of $\mathcal P_2$.
By \cite[Proposition~3.2]{Geometry}, the energy
on this connected sector is perfect Morse--Bott
over $\Z_2$. Since its zeroth homology has rank
one, the minimum consists of a single compact
connected critical manifold.

Furthermore, by the principle of symmetric
criticality used in the proof of
\cite[Proposition~3.2]{Geometry}, every doubled
minimizer is also critical for the full based
energy. Since $A$ is connected, its doubles
belong to a single connected critical
component $D$ of the full energy.
By hypothesis, this component contains a
geodesic loop of index six. Hence, by the
Morse--Bott property, the full based index
of every doubled minimizer is six.
Notice that for this conclusion we do not
need to know whether $A$ exhausts $D$.

If $q$ is optimal, every minimizing path from
$e$ to $q$ also minimizes among all paths
from $e$ to $I_2$. Hence $M(q)$ is precisely
the fiber over $q$ of the endpoint map
\[
 f\colon A\longrightarrow I_2
 \qquad\text{given by}\qquad
 f(\alpha)=\alpha(\pi).
\]
Although the critical manifolds of these two
minimizing problems both have index zero,
their dimensions, and hence the corresponding
nullities, need not agree.
We first consider the problem with fixed
endpoint $q$ and show how the index of the
doubled paths in $D$ imposes restrictions on
the topology of $M(q)$.

\subsection{Transport and reversal}

The following two lemmas hold for every $q$ with $q^2=e$,
independently of the index assumption. The doubling formula will also be
used to verify that assumption.

\begin{lemma}\label{fixed-transport}
Fix a path $\rho$ from $e$ to $q$ and denote by
$\iota_\rho\colon \mathcal P(e,q)\to\Omega G$ the homotopy equivalence
$\alpha\mapsto\alpha*\rho^{\mathrm{rev}}$, where $\mathrm{rev}$
denotes path reversal. For $\xi=a_0$ or $b_0$,
\[
  \bigl((\alpha,\beta)\longmapsto\alpha*(q\beta)\bigr)^*\xi
  =\pr_1^*\iota_\rho^*\xi+\pr_2^*\iota_\rho^*\xi
  \quad\text{on }\mathcal P(e,q)\times \mathcal P(e,q) .
\]
In particular, $j^*\xi=2\iota_\rho^*\xi$.
\end{lemma}

\begin{proof}
For these homotopies we reparametrize concatenations to the prescribed
intervals. A homotopy inverse of $\iota_\rho$ appends $\rho$ to a
loop, since a path followed by its reverse can be contracted by
shortening the part traversed. Inserting a return along $\rho$ and a
traversal of $\rho$ at the joint of $\alpha*(q\beta)$ gives the two
based loops $\iota_\rho(\alpha)$ and $\rho*(q\beta)$. If
$\beta=\ell*\rho$ up to this homotopy, the latter loop is homotopic to
\[
         \bigl(\rho*(q\ell)*\rho^{\mathrm{rev}}\bigr)
                    *\bigl(\rho*(q\rho)\bigr).
\]
The last loop is fixed and is contractible since $G$ is simply
connected. In the first one shorten $\rho$ to its segment ending at
$\rho(s)$ and simultaneously replace $q\ell$ by $\rho(s)\ell$.
This deforms the first loop to $\ell$. Thus the second map from $\mathcal P(e,q)$
to $\Omega G$ is homotopic to $\iota_\rho$ as well.

It remains to determine how concatenation
affects the ordinary clutching classes.
The transition function on the equator of
the clutching sphere is the identity at
the two points separating the concatenated
loops. The trivializations over the two
hemispheres therefore agree along a meridian
circle through these points.
By collapsing this circle, we obtain the
wedge of two spheres, over which the
resulting bundles have transition functions
given by the two individual loops.
Since the fundamental class of the original
sphere maps to the sum of the fundamental
classes of the two spheres, integration
of the Chern classes along the sphere is
additive under concatenation.
Applying this argument to the entire family
of loops proves the asserted pullback formula.
Restricting to the diagonal gives
$j^*\xi=2\iota_\rho^*\xi$.
\end{proof}

\begin{lemma}\label{translated-reversal}
The translated reversal satisfies
$\tau^*\iota_\rho^*\xi=-\iota_\rho^*\xi$ for $\xi=a_0,b_0$.
\end{lemma}

\begin{proof}
Write $\alpha=\ell*\rho$ as above. Closing the translated reversal
of this path gives
\begin{align*}
 \iota_\rho(\tau\alpha)
   &\simeq(q\rho^{\mathrm{rev}})*(q\ell^{\mathrm{rev}})
                                     *\rho^{\mathrm{rev}}\\
   &\simeq\bigl((q\rho^{\mathrm{rev}})*\rho^{\mathrm{rev}}\bigr)
    *\bigl(\rho*(q\ell^{\mathrm{rev}})*\rho^{\mathrm{rev}}\bigr)
     \simeq\ell^{\mathrm{rev}} .
\end{align*}
Here we inserted $\rho^{\mathrm{rev}}*\rho$ at $q$.
The first loop is contractible since $G$ is simply connected,
and the second is homotopic to $\ell^{\mathrm{rev}}$ by the
shortening homotopy from Lemma~\ref{fixed-transport}. Loop reversal reflects the clutching sphere
preserving each hemisphere and reversing its orientation. Both
ordinary fiber integrals therefore change sign.
\end{proof}

These transport arguments apply to each $q$ individually. They require
no continuous choice of paths $\rho$ over an involution class.
In calculations on $\mathcal P(e,q)$ we use $c_i$ also for the classes transported
by $\iota_\rho$. In particular, $c_1=\iota_\rho^*a_0$.

\subsection{A class on the quotient of the path space}

To use the free involution on a minimizing family for $g$, we
first determine a class on the quotient of the whole path space.
We can compute it using the minimum for the biinvariant metric
at the same endpoint $q$.

\begin{lemma}\label{orientation-cover}
For $q\in I_2$ the minimum $M_0$ of the biinvariant energy in $\mathcal P(e,q)$ can be identified with the Grassmannian
of oriented real two-planes in $\R^5$ in such a way that
$\tau$ acts by change of orientation.
Moreover, with coefficients in $\Z_2$,
restriction from $\mathcal P(e,q)$ to $M_0$ and from $\mathcal P(e,q)/\tau$ to $M_0/\tau$
is an isomorphism through degree four and injective in degree five.
In particular, $\bar c_1\in H^2(\mathcal P(e,q);\Z_2)$ is pulled back from
$\mathcal P(e,q)/\tau$.
\end{lemma}

\begin{proof}
A logarithm $\pi X$ of $q$ commutes with $q$. On the negative
quaternionic two-plane of $q$ the frequency magnitudes of $X$ are
odd. On the positive line they are even. Minimizing the sum of their
squares gives $(1,1,0)$. Thus $M_0$ is the space of orthogonal
complex structures on the negative plane,
$\Sp(2)/\mathrm U(2)=\mathcal L_2$. Translated reversal sends $X$
to $-X$ since $q\exp_G(\pi X)=e$.

To identify this action geometrically, we use the same
five-dimensional representation of $\Sp(2)$ on traceless
Hermitian quaternionic matrices as in the proof of
Proposition~\ref{symplectic-two}, see
Lemma~\ref{B6v}. Recall that it gives a double
covering of $\SO(5)$. The differential at the Lie algebra element
$\diag(\ii,\ii)$ fixes the diagonal direction infinitesimally and
acts on the off-diagonal entry by $z\mapsto \ii z-z\ii$. It is a
skew endomorphism of rank two. Its image is a two-plane oriented by the
rotation of fixed magnitude. Since the differential of the covering
is injective, this identifies the entire orbit with the oriented
Grassmannian. Negation changes the orientation. Equivalently this is
the three-dimensional complex quadric described in the proof of
Proposition~\ref{even-grassmann}.

By Lemma~\ref{lagrangian-basis} for $n=2$,
the minimum manifold has cohomology of
rank one in degrees $0,2,4,6$ and zero
otherwise. By Lemma~\ref{loop-degrees},
it therefore accounts for all the
cohomology of $\mathcal P(e,q)$ in
degrees zero, two and four.

Recall that the biinvariant metric is
pointwise taut, as follows from the
evenness of its geodesic indices together
with the topology of the path spaces
discussed in \cite[Section~2.1]{Geometry}.
Hence, by \cite[Proposition~2.3]{Geometry},
the energy is perfect Morse--Bott also
at the prescribed endpoint $q$, with
even indices and critical manifolds
whose homology is concentrated in even
degrees. Since an additional critical
component of index at most four would
contribute to the homology in one of
the degrees already accounted for by
the minimum, every subsequent critical
component must have index at least six.

Passing to the quotient by the free involution
preserves the lower bound on the indices.
Indeed, the negative bundles descend to bundles of the same rank,
including when two components are exchanged. This follows by using
an invariant metric for the deformation and the normal Morse charts.
Thus the relative groups of both pairs vanish below degree six,
which proves the stated comparison.

Let $\eta$ denote the tautological real plane
bundle on the unoriented Grassmannian
$M_0/\tau$. On the oriented cover $M_0$,
the class $w_2(\eta)$ pulls back to the
modulo two reduction of the Euler class
of the oriented tautological plane bundle.

To see that this Euler class generates
$H^2(M_0;\Z)$, consider the space
$V_2(\R^5)$ of orthonormal two-frames.
The fibration
\[
 S^3\longrightarrow V_2(\R^5)
 \longrightarrow S^4
\]
shows that this space is two-connected.
Since it is also the unit circle bundle
of the oriented tautological plane bundle
on $M_0$, the homotopy sequence gives an
isomorphism
\[
 \pi_2(M_0)\longrightarrow\pi_1(S^1).
\]
This boundary homomorphism is given,
up to sign, by the evaluation of the
Euler class on spheres. Thus the Euler
class evaluates to $\pm1$ on a generating
sphere and hence generates $H^2(M_0;\Z)$.

In particular, $w_2(\eta)$ pulls back to
the unique nonzero class of degree two on
$M_0$. By the cohomology comparison proved
above, $w_2(\eta)$ extends uniquely to
$\mathcal P(e,q)/\tau$.
Since the restriction maps commute with
pullback by the two coverings, this
extension pulls back to $\bar c_1$ on
$\mathcal P(e,q)$.
\end{proof}

\subsection{The negative space along a doubled path}

\begin{lemma}\label{fixed-minimum}
For each optimal $q$ the minimum $M=M(q)$ is a connected closed
six-dimensional manifold, and negative projection gives
\[
                      (j|_M)^*\nu^-D\simeq TM.
\]
Moreover, its integral cohomology has a basis $1,x,y,xy$ in
degrees $0,2,4,6$, with $x=c_1|_M$ and $y=c_2|_M$ in the
transported notation. These classes satisfy
\[
       x^2=2y\qquad\text{and}\qquad (j|_M)^*a_0=2x.
\]
The manifold can be oriented so that $\langle xy,[M]\rangle=1$.
\end{lemma}

\begin{proof}
By \cite[Proposition~2.3]{Geometry} the minimum in the connected space $\mathcal P(e,q)$ is a
connected compact critical manifold. Since $\tau$ preserves the connected manifold $M$ and acts
freely on it, $M$ cannot consist of a single point and hence
has positive dimension.

To obtain an upper bound on the dimension of $M$,
we construct an injective linear map from its
tangent space into the negative space of the
full energy along the doubled path.

By the Morse--Bott property, a tangent vector
to $M$ at $\alpha\in M$ is represented by a
Jacobi field $J$ with $J(0)=J(\pi)=0$.
Extending $J$ by zero to the second half
of $j(\alpha)$ gives an $H^1$ variation field
$\widehat J$ along the doubled path.
If $I$ denotes the index form for the original energy on $[0,2\pi]$,
integration by parts gives, for every based variation field $U$,
\begin{equation}\label{eq:levels-joint}
       I(\widehat J,U)
          =g_q\bigl(\nabla_t J(\pi),U(\pi)\bigr)\quad\text{and}\quad
       I(\widehat J,\widehat J)=0 .
\end{equation}
For $J\ne0$ the derivative at $\pi$ cannot vanish by uniqueness of
Jacobi initial data, and $U(\pi)$ is arbitrary. Thus $\widehat J$
does not belong to the radical of the full index form. Choose a Hilbert inner product inducing the $H^1$ topology
and take the orthogonal spectral decomposition of the full
Hessian into negative, zero and positive subspaces. If the negative projection of
$\widehat J$ were zero, its quadratic value would be the
nonnegative value of its positive projection alone. Since
$I(\widehat J,\widehat J)=0$ and the form is positive
definite on the positive subspace, that projection would
also be zero. The field would then belong to the zero
subspace, i.e., the radical, in contradiction to the first
equality of \eqref{eq:levels-joint}. Thus, although the zero-extended field itself has index form
value zero, its projection to the negative space is nonzero.
Consequently, zero extension followed by negative projection gives
an injection
\[
                     T_\alpha M\longrightarrow \nu^-_{j(\alpha)}D .
\]
It depends smoothly on $\alpha$. Indeed, the endpoints and the time
of extension are fixed, and the negative spectral projection is
smooth along the critical manifold by the local gap at zero in the
normal Hessian. Thus $0<\dim M\leq6$, with the bundle isomorphism
in the statement in case of equality.

We now use the restriction $H^*(\mathcal P(e,q))\to H^*(M)$. It is surjective
integrally and over fields by \cite[Proposition~2.3]{Geometry}, since $M$ is the entire
minimum. Its target has free integral cohomology concentrated in
even degrees. In particular, the dimension is even, by the top
class modulo two, and $M$ is orientable since $H^1(M;\Z_2)=0$.

If $\dim M=2$, the restriction of $\bar c_1$ is the nonzero top
class. By Lemma~\ref{orientation-cover} this class is pulled back from
$M/\tau$. But a two-sheeted covering of closed connected surfaces
has zero pullback in top degree modulo two, as its pushforward of
the fundamental class is zero. This rules out dimension two.

If $\dim M=4$, the restriction of $c_2$
generates $H^4(M;\Z)$ by surjectivity.
Since $c_1^2=2c_2$, the restriction of
$c_1$ is nonzero and hence generates
the free group $H^2(M;\Z)$ of rank one.
Consequently,
\[
 \big\langle(c_1|_M)^2,[M]\big\rangle=\pm2.
\]
On the other hand, by Poincar\'e duality
the intersection pairing on the integral
cohomology of degree two is unimodular.
As this group has rank one, the square
of a generator must evaluate to $\pm1$
on the fundamental class.
This contradiction rules out dimension four.

It follows that $\dim M=6$. If $b_2(M)=0$, then also $b_4(M)=0$
by duality, with the same vanishing modulo two. Hence both
$\bar c_1\bar c_2$ and
\[
                    \bar c_3=\mathrm{Sq}^2\bar c_2+\bar c_1\bar c_2
\]
restrict to zero, by \eqref{eq:levels-Sq}. These are a basis in
degree six on $\mathcal P(e,q)$, contrary to surjectivity in top degree.
We conclude that $b_2(M)=b_4(M)=1$. The restrictions $x,y$ of
$c_1,c_2$ generate $H^2(M;\Z)$ and $H^4(M;\Z)$ by surjectivity
and satisfy $x^2=2y$.
By integral duality $xy$ generates $H^6(M;\Z)$. Choose the
orientation so that it evaluates to one. The last pullback formula
is Lemma~\ref{fixed-transport} applied to $a_0$.
\end{proof}

In particular, $x^3=2xy$. Notice that the bundle
isomorphism in Lemma~\ref{fixed-minimum} is obtained
by extending the Jacobi fields by zero and projecting
them onto the negative spaces. Differentiating $j$,
on the other hand, would give fields tangent to $D$
rather than elements of its negative bundle.

\subsection{The covering over one midpoint}

We will use the involution $\tau$ to detect the effect of rebasing
on the family $A$. First we need a characteristic number of its
restriction to a single fiber. Write $B_q=M(q)/\langle\tau\rangle$
for an optimal $q$.

\begin{lemma}\label{covering-number}
Let $t\in H^1(B_q;\Z_2)$ be the class of the double cover
$M(q)\to B_q$. Then
\[
                         \langle t^6,[B_q]\rangle=1 .
\]
\end{lemma}

\begin{proof}
We work over $\Z_2$. For the biinvariant metric the minimum $M_0(q)$
is identified in Lemma~\ref{orientation-cover} with the oriented Grassmannian of
two-planes in $\R^5$, with $\tau$ reversing the orientation. Its
quotient is $B_0=\Gr_2(\R^5)$, the unoriented Grassmannian. Both
$M_0(q)$ and $M(q)$ account for all the cohomology of $\mathcal P(e,q)$ in
degrees zero, two and four. For the latter minimum this uses
Lemma~\ref{fixed-minimum}. By perfection and evenness all further
attachments for either metric have negative rank at least six.

Since the involution preserves both energies, we can use
the same argument as in the proof of
Lemma~\ref{orientation-cover}. Passing to the free quotient
preserves the ranks of the negative bundles, even when
the involution interchanges two critical components.
Consequently, the restrictions
\[
 H^i(B_0)\ \longleftarrow\
 H^i(\mathcal P(e,q)/\langle\tau\rangle)\ \longrightarrow\ H^i(B_q)
\]
are isomorphisms for $i\leq4$ and injective for $i=5$, by the relative
cohomology sequences. This comparison uses the same $q$ in the two
path problems. It requires no perfection assertion for the quotient
energies.

Let $t,v$ on $B_0$ be the first and second Stiefel--Whitney classes
of the tautological real plane bundle. We use the same letters for
their unique lifts to the middle space and the restrictions to
$B_q$. The first class agrees with the class of the covering on
$B_q$, since the covering of the middle space restricts to the
orientation covering on $B_0$. The orthogonal complement of the
tautological plane has rank three. The terms of degrees four and
five in $(1+t+v)^{-1}$ therefore give
\begin{equation}\label{eq:fixed-grass}
                  t^4+t^2v+v^2=0\qquad\text{and}\qquad t^5+tv^2=0 .
\end{equation}
Both relations hold on the middle space by injectivity of the left
arrow, and hence on $B_q$.

To check independence of the classes we use the space of ordered
orthogonal real lines in $\R^5$, mapping to $B_0$ by their span.
With $r,s$ the first Stiefel--Whitney classes of the two lines, the
pullbacks are $t=r+s$ and $v=rs$. Projection onto the first line
presents this space as the projective bundle of the rank four
orthogonal complement over $\R\mathrm P^4$. Thus $1,s,s^2,s^3$
form a free basis over $\Z_2[r]/(r^5)$ and
\[
                s^4=rs^3+r^2s^2+r^3s+r^4 .
\]
In degree two the classes $t^2,v$ pull back to $r^2+s^2,rs$, and
in degree four $t^4,t^2v$ pull back to
\[
                  rs^3+r^2s^2+r^3s\qquad\text{and}\qquad r^3s+rs^3,
\]
respectively.
Each pair is independent, first on $B_0$ and hence on $B_q$.

To see that $t^2$ and $v$ form a basis of
$H^2(B_q;\Z_2)$, consider the Serre spectral
sequence of the Borel fibration
\[
 M(q)\longrightarrow
 M(q)_{\Z_2}\longrightarrow B\Z_2.
\]
Since $H^1(M(q);\Z_2)=0$ and $b_2(M(q))=1$,
the only contributions to total degree
two on the $E_2$ page have bidegrees
$(2,0)$ and $(0,2)$, both of dimension
one. Hence the second Betti number of
the Borel construction is at most two.
As the action is free, the Borel
construction is homotopy equivalent
to $B_q$.
Together with the independence established
above, this shows that $t^2$ and $v$ form
a basis of $H^2(B_q;\Z_2)$.
By Poincar\'e duality, the two independent
classes $t^4$ and $t^2v$ also form a
basis in degree four.

Adding the second relation of
\eqref{eq:fixed-grass} to $t$ times the
first gives $t^3v=0$.
Multiplying the first relation by $t^2$
and by $v$ then gives
\[
 t^6=t^2v^2=v^3.
\]
With respect to the above bases, the
product pairing of degrees two and
four is therefore represented by
\[
 \begin{pmatrix}
 t^6&0\\
 0&t^6
 \end{pmatrix}.
\]
Since this pairing is nondegenerate
by Poincar\'e duality, $t^6$ must be
the nonzero element of $H^6(B_q;\Z_2)$.
Thus $\langle t^6,[B_q]\rangle=1$.
Notice that the comparison with the
minimum for the biinvariant metric
was only needed through degree five.
\end{proof}

\section{The action on the minimizing family}\label{sec:rebasing-minimum}

The rebasing action preserves the family $A$,
but it need not preserve its individual fibers
over the optimal endpoints. Indeed, for
$\gamma=j(\alpha)$ with $\alpha(\pi)=q$ we have
\[
 (R_s\gamma)(\pi)=\gamma(s)^{-1}q\gamma(s).
\]
In Lemma~\ref{covering-number} we determined
a characteristic number of the double cover
over each optimal endpoint.
We now aim to obtain a corresponding
characteristic number for the double cover
of the entire minimizing family, which will
allow us to show that the rebasing action
on $A$ is trivial.
For this purpose, we first determine the
possible dimensions of the set $S=f(A)$ of
optimal endpoints.

Throughout this section we continue to assume
the index hypothesis of
Proposition~\ref{optimal-plane}.

\subsection{The space of optimal endpoints}

\begin{lemma}\label{reversal-odd-sign}
On $H^2(\mathcal P_2;\Q)$ and $H^6(\mathcal P_2;\Q)$ the involution
$\tau$ acts by $-1$.
\end{lemma}

\begin{proof}
In \eqref{eq:sector-evaluation} with $i=2$,
the base $I_2\cong\HP^2$ is simply connected
and the fiber is homotopy equivalent to
$\Omega\Sp(3)$.
By \cite[Proposition~2.3]{Geometry}, the
cohomology of the fiber is concentrated in
even degrees. Thus, for either coefficient
field $\Bbbk=\Q$ or $\Bbbk=\Z_2$, the
$E_2$-page of the Serre spectral sequence
is given by
\[
 E_2^{p,q}
 =H^p(I_2;\Bbbk)\otimes
 H^q(\Omega\Sp(3);\Bbbk).
\]
Since both factors have cohomology only
in even degrees, all differentials vanish
and the spectral sequence collapses.

Closing paths with a fixed return path identifies $\tau$ on the
fiber up to homotopy with loop reversal, which negates $a_0,b_0$
by Lemma~\ref{translated-reversal}. By Lemmas~\ref{loop-degrees} and
\ref{products-and-operations} we have
\[
                 a_0^3=2c_1c_2\qquad\text{and}\qquad b_0=3c_3-c_1c_2 .
\]
Thus $a_0^3,b_0$ form a rational basis in degree six, and both
change sign. In degree two we use $a_0$.
The induced map of the base of \eqref{eq:sector-evaluation} is the
identity. In total degree six the only other term besides fiber
degree six is the product of base degree four with fiber degree two,
on which the sign is again negative. In total degree two there is only
the fiber term. Consequently, in both total degrees the
involution acts by $-1$ on every quotient
of the filtration associated with the
spectral sequence.
Since an involution over $\Q$ is
diagonalizable with eigenvalues in
$\{1,-1\}$, its action on the entire
cohomology group must also be multiplication
by $-1$.
\end{proof}

To regard $f$ as a fiber bundle over its image, we first
need to establish that this image is an embedded submanifold.
The constant rank theorem alone does not exclude distinct
local images through the same endpoint. We use the argument
from the proof of \cite[Lemma~8.3]{Geometry} for the
midpoint image in the following more general form.

\begin{lemma}\label{constant-rank-bundle}
Let $f\colon N\to B$ be a proper smooth map of constant rank between
smooth manifolds without boundary. Suppose that each nonempty fiber
is connected. Then $f(N)$ is a closed embedded submanifold of $B$ and
$f\colon N\to f(N)$ is a smooth locally trivial bundle.
\end{lemma}

\begin{proof}
Fix $y\in f(N)$. The constant rank theorem gives, near each
$x\in f^{-1}(y)$, a chart in which $f$ is a projection onto
a local embedded submanifold through $y$. Shrinking the chart
about $x$ does not change this submanifold near $y$. Hence, if
two such charts have a common point of the fiber, their images
agree in a neighborhood of $y$, as can be seen by taking a
smaller chart about that point. By connectedness of the fiber,
all the resulting local images agree near $y$.

Cover the compact fiber by finitely many of the charts, with union
$U$. We can choose one neighborhood of $y$ on which the finitely
many local images agree. Since $f$ is proper, the image of the
closed set $N\setminus U$ is closed and misses $y$. Shrinking the
neighborhood once more removes all other possible branches. Hence
$f(N)$ is embedded, and it is closed by properness.
The induced map is a proper submersion, so Ehresmann's
theorem gives local triviality. Indeed, choosing a horizontal
complement to its kernel, we can lift radial paths in a
coordinate ball about $y$ with compact closure in the image.
Properness keeps the
lifts in a compact set so that they exist all the way to the
endpoints. Smooth dependence and lifting the paths in reverse give
mutually inverse local trivializations.
\end{proof}

\begin{proposition}\label{optimal-endpoints}
The minimum $A$ is a connected closed smooth manifold. Moreover, the set $S$ is an
embedded submanifold of $I_2$ and $f$ is a smooth fiber
bundle with fiber $M(q)$ over $q$. Write $E^-,E^+$ for the negative
and positive quaternionic eigenspace bundles on $I_2$ and let
$h=w_4(E^-)|_S$. Then $S$ is a point, a closed orientable
four-manifold with $\langle h,[S]\rangle=1$ modulo two, or the whole
of $I_2$.
\end{proposition}

\begin{proof}
Since $A$ is connected, so is its image $S$. To determine the
cohomology of $S$, we first establish that restriction
\begin{equation}\label{eq:fixed-surj}
       H^*(\mathcal P_2;\Bbbk)\longrightarrow H^*(A;\Bbbk)
                  \end{equation}
is surjective for both $\Bbbk=\Z_2$ and
$\Bbbk=\Q$.
Over $\Z_2$ this follows directly from
the even Morse--Bott filtration established
in \cite[Proposition~3.2]{Geometry}.

To obtain the corresponding assertion
over $\Q$, recall that the critical
manifolds of the sector have no odd
cohomology over $\Z_2$.
By the universal coefficient theorem
their odd rational cohomology also
vanishes. Moreover, the vanishing of their
first mod two cohomology implies that the
negative bundles are orientable.
Since the indices are even, the Thom
groups with rational coefficients are
therefore concentrated in even degrees
as well. Hence the long exact sequences
associated with crossing critical values
reduce to short exact sequences, just as
for coefficients in $\Z_2$.
In particular, for either coefficient
field the homology of $A$ injects into
the homology of every subsequent regular
sublevel and hence into that of the
entire sector. Dually, we obtain the
surjectivity of \eqref{eq:fixed-surj}.

Every minimizing path to an optimal $q$ belongs to $A$, so the fiber
of $f$ is exactly $M(q)$. To compute the differential, view $f$ first
as mapping to $I_2$. A tangent vector to $A$ in its kernel restricts
on the first half of the doubled loop to a Jacobi field vanishing at
both ends. By \cite[Proposition~2.3]{Geometry} this field is tangent to $M(q)$. Conversely
every such tangent vector doubles to a vector tangent to $A$ with
zero midpoint value. Uniqueness of Jacobi continuation identifies
the original field with this double. Thus
\[
             \ker(df)_\alpha=T_\alpha M(q)\qquad\text{and hence}\qquad
             \dim\ker(df)_\alpha=6
\]
by Lemma~\ref{fixed-minimum}. In particular, $f$ has constant rank.
Since $A$ is compact and each fiber $M(q)$ is connected,
Lemma~\ref{constant-rank-bundle} applies. It identifies $S$ as an embedded
submanifold and gives the smooth bundle $f\colon A\to S$.
We can now use the cohomology of the fibers and of $A$ to
restrict the possible dimensions of $S$.

For either field in \eqref{eq:fixed-surj}, the Serre spectral
sequence of the fibration \eqref{eq:sector-evaluation}
collapses, as explained in the proof of
Lemma~\ref{reversal-odd-sign}.
In particular, the entire column of base degree zero
survives to the $E_\infty$-page. The edge map to the
cohomology of the fiber, which is the restriction
to $\mathcal P(e,q)$, is therefore surjective.
Restriction from $\mathcal P(e,q)$ to $M(q)$ is also surjective by \cite[Proposition~2.3]{Geometry}.
Choose global classes on $\mathcal P_2$ which give a basis on one
such minimum fiber. Their restrictions to $A$ give a basis on every
fiber by transport in the bundle over the connected base $S$.
Leray--Hirsch identifies $H^*(A;\Bbbk)$ as a module over
$H^*(S;\Bbbk)$ with one generator for each element of this
fiber basis, including the constant class. In particular
the summand corresponding to the constant class is the
image of the injective map
\[
                     f^*\colon H^*(S;\Bbbk)
                              \longrightarrow H^*(A;\Bbbk).
\]
Since $A$ has no odd cohomology by \eqref{eq:fixed-surj} and
the Serre spectral sequence of \eqref{eq:sector-evaluation},
the same holds for $S$ over either field. The
vanishing of $H^1(S;\Z_2)$ implies orientability.

By Lemma~\ref{reversal-odd-sign} and \eqref{eq:fixed-surj} the involution on
$A$ acts by $-1$ in rational degrees two and six. It fixes the base
of $f$ pointwise. The injection just obtained thus gives
$H^2(S;\Q)=H^6(S;\Q)=0$. Applying these restrictions to the top
class of $S$ leaves dimensions zero, four and eight. In dimension
zero we have a point. In dimension eight the compact embedded
submanifold is open and closed in $I_2$, hence all of $I_2$.

In the remaining case $\dim S=4$, we need
some additional information about the
embedding of $S$ into $I_2$.
Under the identification of $I_2$ with
$\HP^2$ by the positive eigenspace,
$E^+$ is the tautological quaternionic
line bundle. Since $E^-\oplus E^+$ is
trivial, we have
\[
 h_0:=w_4(E^-)=w_4(E^+),
\]
which generates the cohomology ring
$H^*(\HP^2;\Z_2)=\Z_2[h_0]/(h_0^3)$.

By the spectral sequence of
\eqref{eq:sector-evaluation}, the
cohomology of degree four of $\mathcal P_2$
has rank two, with one generator obtained
by pulling back $h_0$ and the other by
lifting the degree four generator of the
fiber.
On the other hand, by the Leray--Hirsch
description of $H^*(A;\Z_2)$, its
cohomology of degree four has rank at
least two, since both the base $S$ and
each fiber $M(q)$ contribute a generator
in this degree.

By surjectivity of \eqref{eq:fixed-surj},
the restriction in degree four must
therefore be an isomorphism.
In particular, the pullback of $h_0$
remains nonzero on $A$.
Since this class is the pullback of
$h=h_0|_S$ under $f$, we conclude that
$h$ is nonzero and hence evaluates to
one on the mod two fundamental class
of $S$.
\end{proof}

\subsection{Reversal on the full family}

We now pass to the quotient of $A$ by $\tau$. The double cover over
one midpoint used in Lemma~\ref{covering-number} is the restriction of
this covering to a fiber. The evaluation at one quarter of the
doubled loop will relate its characteristic class to the geometry
of the base.

\begin{proposition}\label{stationary-doubles}
Put $U=A/\langle\tau\rangle$ and let $\ell$ be the real line bundle
of the double cover $A\to U$. If $n=\dim U$ and $t=w_1(\ell)$, then
\[
                        \langle t^n,[U]\rangle=1
                           \quad\text{over }\Z_2 .
\]
Furthermore, every loop obtained by doubling a member of $A$
is stationary.
\end{proposition}

\begin{proof}
The involution is free and preserves each fiber of the submersion
$f$. It induces a proper submersion $p\colon U\to S$ with fibers
$B_q$. In particular, $n=6+\dim S$. In the following calculation the
bundles $E^\pm$ are restricted to $S$. We have two trivial bundles
on $U$,
\begin{equation}\label{eq:fixed-twist}
             p^*E^-\oplus p^*E^+\qquad\text{and}\qquad
             (p^*E^-\otimes_{\R}\ell)\oplus p^*E^+ .
\end{equation}
The first bundle is trivial because the
negative and positive eigenspaces of each
involution are complementary subspaces
of the fixed ambient space $\HH^3$.

To understand the second bundle, recall
that $\ell$ is associated with the double
cover via the sign representation.
Tensoring $p^*E^-$ with $\ell$ therefore
amounts to identifying vectors in the
negative eigenspace with their negatives
under the translated reversal.
On the positive eigenspace the
identification leaves the vectors unchanged.
Thus the second bundle is obtained from
$A\times\HH^3$ by identifying $(\alpha,v)$
with $(\tau\alpha,qv)$, where $q=f(\alpha)$.

We can trivialize this bundle by evaluating
the minimizing paths at their midpoints.
Indeed, writing $F(\alpha):=\alpha(\pi/2)$,
we have
\[
 F(\tau\alpha)=qF(\alpha).
\]
Consequently,
\[
 [\alpha,v]\longmapsto
 \bigl([\alpha],F(\alpha)^{-1}v\bigr)
\]
is independent of the choice of
representative of $[\alpha,v]$ and
defines the desired trivialization.

Canceling the common total Stiefel--Whitney class $w(p^*E^+)$ gives
$w(p^*E^-\otimes_{\R}\ell)=w(p^*E^-)$. The real rank of $E^-$ is
eight and its only possible positive Stiefel--Whitney classes are in
degrees four and eight, by quaternionic splitting. By the splitting principle for
Stiefel--Whitney classes, tensoring with
the real line bundle $\ell$ replaces each
formal Stiefel--Whitney root by its sum
with $t$. Taking the component of degree
eight gives
\[
 w_8(p^*E^-\otimes_{\R}\ell)
     =t^8+t^4p^*h+w_8(p^*E^-).
\]
Consequently $t^8=t^4p^*h$.
Each quotient fiber has real dimension six. By
Lemma~\ref{covering-number}, $t^6$ evaluates to one on the
mod two fundamental class of each such fiber, so
$p_!(t^6)=1\in H^0(S;\Z_2)$. The last relation yields
\[
                    t^{10}=t^6p^*h\qquad\text{and}\qquad
                    t^{14}=t^6p^*(h^2).
\]
For a point, a four-manifold and all of $\HP^2$, respectively,
the projection formula thus gives top numbers $1$,
$\langle h,[S]\rangle$ and $\langle h^2,[\HP^2]\rangle$.
All are one by Proposition~\ref{optimal-endpoints}.

We now use the nonzero characteristic number to show that
the circle acts trivially on $A$.
Identify $A$ with its image under doubling. The circle $R_s$ preserves
$A$, since it preserves the half-rotation condition, the midpoint
class and the energy. Its action on these geodesics is smooth.
Reversal satisfies $\tau R_s=R_{-s}\tau$. Thus every reflection
$R_s\tau$ is conjugate to $\tau$ by $R_{s/2}$ and is free.

Consider a circle acting in this way, and let $H$ be its element of
order two. The map $H$ commutes with $\tau$ and descends to an
involution $\bar H$ on $U$. It lifts to $\ell$ by acting on the
$A$ factor in the associated bundle. At a fixed point $[\alpha]$
of $\bar H$ we have either $H\alpha=\alpha$ or $H\alpha=\tau\alpha$.
The latter would give a fixed point of the reflection $\tau H$.
Thus the only possible relation at a fixed point of the
quotient is $H\alpha=\alpha$. On the associated real line
$\ell=A\times_{\Z/2}\R$, the action of $H$ is
$[\alpha,v]\mapsto[H\alpha,v]$. At these points it acts by
the identity on the fiber. This observation allows us to determine
the restriction of the equivariant first
Stiefel--Whitney class of $\ell$ to the
fixed point set of $\bar H$.

For the resulting $\Z/2$-action, let
$\xi$ denote the generator of degree one
of $H^*(B(\Z/2);\Z_2)$ and set
$\widetilde t:=w_1^{\Z/2}(\ell)$.
Since the action on the fibers of $\ell$
over the fixed point set is trivial,
the restriction of $\widetilde t$ to
each fixed component is simply the
restriction of the ordinary class $t$,
without any additional term involving
$\xi$.

Suppose that every fixed component has
dimension strictly less than $n$.
Then the restriction of
$\widetilde t^{\,n}$ to the entire
fixed point set vanishes for dimensional
reasons. By equivariant localization,
this implies that
\begin{equation}\label{eq:fixed-torsion}
                   \xi^k\widetilde t^{\,n}=0
                          \quad\text{for some } k\geq0 .
\end{equation}
Indeed, take an
invariant tube around the fixed set and remove a smaller closed
tube to obtain a second open set. On the second set and on the
intersection the action is free.
Since the action on these spaces is free, the projections
from their Borel constructions onto the respective orbit
spaces have contractible fibers and induce isomorphisms
in cohomology.
The orbit spaces are finite-dimensional manifolds, so their
cohomology vanishes in sufficiently high degrees.
Consequently, each equivariant cohomology class is
annihilated by a sufficiently high power of $\xi$,
and localization at $\xi$ gives zero.
The first tube retracts equivariantly onto the fixed set.
After inverting $\xi$, both the second open set and the
intersection have zero equivariant cohomology, so the
Mayer--Vietoris sequence identifies the localized cohomology
of $U$ with that of the fixed set. The assertion follows
because an element that vanishes after localization is
annihilated by some power of $\xi$. If the fixed set is empty,
the action is free everywhere and the same conclusion
follows directly.

On the other hand, the Borel fibration has closed fiber $U$
of dimension $n$. Its mod two fiber integration is a
module map over $H^*(B(\Z/2);\Z_2)=\Z_2[\xi]$. The
image of $\widetilde t^{\,n}$ has degree zero and is
therefore determined by restriction to a single fiber,
where it is the ordinary characteristic number
$\langle t^n,[U]\rangle=1$. Applying fiber integration
to \eqref{eq:fixed-torsion} would now yield
$\xi^k=0$ in the polynomial ring $\Z_2[\xi]$, a
contradiction. Hence there is a fixed component of full
dimension, open and closed in the connected manifold $U$. It follows
that $\bar H$ is the identity. The possibility $H\alpha=\tau\alpha$
having been excluded, $H$ itself acts trivially on $A$.

For the original rebasing circle the half-rotation is already
trivial on this sector. We therefore apply the argument to the
quotient circle, whose action still satisfies the same reversal
relation and whose reflections on $A$ are still free.
Repeating the argument after quotienting by the subgroup
already known to act trivially shows inductively that the
subgroup of order $2^j$ acts trivially for every $j\geq1$.
Since the union of these subgroups is dense in the circle
and the action is continuous, the full circle acts trivially.
For each doubled loop this means
$\gamma(s+t)=\gamma(s)\gamma(t)$. The loop is a one-parameter
subgroup and, being a geodesic, is stationary.
\end{proof}

\subsection{The profile over an optimal plane}

Stationarity allows us to regard a minimizing path as its generator
in the Lie algebra. The covering used above is now given by
negation of generators. We return to a single fiber and use the nonvanishing of the
sixth power of its covering class to show that no positive
frequency of its generators can have quaternionic
multiplicity one.

\begin{proposition}\label{minimum-quadric}
Let $q$ be optimal with negative plane $E$. Then $M(q)$
consists precisely of the paths $t\mapsto\exp_G(tX)$
parametrized on $[0,\pi]$ with $X\in N_E$.
In particular, the generators of the doubled paths all
have profile $(1,1,0)$.
\end{proposition}

\begin{proof}
By Proposition~\ref{stationary-doubles} every doubled path is generated by an
integral $X$. The ordered nonnegative frequency magnitudes are
continuous and integer valued, hence constant on the connected
manifold $M(q)$. Suppose that a positive frequency $k$ has multiplicity
one. The eigenspaces for $\ii k$ then give a complex line bundle $L$
on $M(q)$, using the standard complex representation of $\Sp(3)$.
The quaternionic structure is an antilinear isometry commuting
with each $X$ and squaring to $-I$. It sends the $\ii k$-eigenline
of $X$ to the $\ii k$-eigenline of $-X$. Thus it induces an
antilinear lift $J$ of $\tau$ to $L$ with $J^2=-1$.

This antilinear lift would impose a restriction on the
characteristic class of the covering $M(q)\to B_q$. On the unit
circle bundle of $L$, scalar multiplication by $S^1$ and the map
$J$ give an action of
\[
       \operatorname{Pin}(2)=S^1\cup \mathbf j S^1\subset\Sp(1),
\]
where $\mathbf j^2=-1$ and $\mathbf j z=\bar z\mathbf j$
for all $z\in S^1$.
It is free, since the nonidentity circle elements act freely on
the fibers and the other component covers the free involution.
The quotient of the unit circle bundle
by $S^1$ is $M(q)$, while the quotient
by the entire group $\operatorname{Pin}(2)$
is $B_q$.
Thus the double cover $M(q)\to B_q$
is obtained from the principal
$\operatorname{Pin}(2)$-bundle over $B_q$
via the quotient homomorphism
\[
 \operatorname{Pin}(2)\longrightarrow
 \operatorname{Pin}(2)/S^1\cong\Z/2.
\]
Consequently, its classifying map factors,
up to homotopy, as
\[
 B_q\longrightarrow B\operatorname{Pin}(2)
 \longrightarrow B(\Z/2).
\]
The inclusion of $\operatorname{Pin}(2)$
into $\Sp(1)$ gives a fibration of the
corresponding classifying spaces with
fiber $\Sp(1)/\operatorname{Pin}(2)$.
Since $\Sp(1)/S^1$ is a two-sphere and
the remaining component of
$\operatorname{Pin}(2)$ acts on it by
the antipodal map, this fiber is the
real projective plane.
Using $B\Sp(1)=\HP^\infty$, we obtain
the fibration
\[
 \R\mathrm P^2\longrightarrow
 B\operatorname{Pin}(2)
 \longrightarrow\HP^\infty.
\] In the mod two Serre spectral sequence the cohomology of
the base is concentrated in degrees divisible by four,
while that of the fiber vanishes above degree two. Hence
there is no term of total degree three and
$H^3(B\operatorname{Pin}(2);\Z_2)=0$. The cube of the
covering class would therefore vanish on $B_q$, contradicting
Lemma~\ref{covering-number}. This argument applies also to a simple
positive \emph{even} frequency.
Exactly two of the three entries are odd. They must be equal, and
a positive third entry would be simple. The profile is consequently
$(k,k,0)$ with $k$ odd. If $k>1$ then $X/k$ is still integral,
has the very same midpoint and satisfies
$p(X/k)=\delta/k^2<\delta$, which is impossible by
\eqref{eq:type-two-minimum}. Thus $k=1$. The two nonzero
frequencies are supported precisely on the negative plane of $q$,
so the initial velocities lie in $N_E$.

The initial velocity map embeds $M(q)$, by uniqueness for geodesics
and for Jacobi fields with prescribed initial data, and compactness.
Its image has dimension six by Lemma~\ref{fixed-minimum}. The orbit
$N_E\cong\Sp(2)/\mathrm U(2)$ is connected and has this same
dimension. The image is therefore open and closed in $N_E$, proving
the assertion.
\end{proof}

\subsection{The common line}

For any quaternionic line $L'$ write $D_{L'}$ for an arbitrary unit
element of $\spp(L')$ in the norm of $Q$. This is a primitive
generator on $L'$.

\begin{proof}[Proof of Proposition~\ref{optimal-plane}]
By Proposition~\ref{minimum-quadric} each optimal plane gives
the stated family of minimizing paths. Each $N_E$ over such a
plane lies in the orbit of profile $(1,1,0)$, and $p=\delta$
on $N_E$. The entire orbit consists of generators of type two.
Thus its minimum is $\delta$. Conversely, for a minimizer $X$
on this orbit the first half of $\gamma_X$ has length
$\pi\sqrt\delta=d_g(e,I_2)$ and constant speed. Hence its
endpoint is optimal, and $X$ belongs to the corresponding $N_E$.

Fix an optimal $E$.
Choose any quaternionic line $V\subset E\cap W^\perp$,
which exists by dimension, and set $W'=E\ominus V$.
Both $D_V+D_{W'}$ and $D_V-D_{W'}$ lie in $N_E$, whereas
$D_V+D_W$ and $D_V-D_W$ belong to the orbit of profile $(1,1,0)$.
By the minimum just determined,
\[
           p(D_V\pm D_{W'})=\delta\qquad\text{and}\qquad p(D_V\pm D_W)\geq \delta .
\]
Averaging over the signs yields
\[
                 p(D_V)+p(D_{W'})=\delta\leq p(D_V)+\lambda .
\]
The preceding inequality gives
$p(D_{W'})\leq\lambda$.
On the other hand, by
\eqref{eq:first-integral-sp}, the minimum
of $p$ on the nonzero integral generators
is $\lambda$, attained precisely by the
generators in $C$. Hence $D_{W'}$
belongs to $C$, so its supporting line
$W'$ must coincide with $W$.
In particular, every optimal plane
contains $W$.
Since $p(D_V)+p(D_W)=\delta$ and
$p(D_W)=\lambda$, we obtain
$p(D_V)=\delta-\lambda=\beta$ for every
unit generator on $V$.
As $V$ is different from $W$, none of
these generators belongs to $C$.
Therefore $\beta>\lambda$.
For any quaternionic line $L'\subset W^\perp$ we can make the same
comparison with $D_{L'}\pm D_W$. It gives $p(D_{L'})\geq\beta$.
If equality holds, both generators must attain $\delta$, so the
common negative plane $W\oplus L'$ of their midpoints
is optimal. The converse follows from the calculation just made.

To determine $P$ on $\spp(E)$, take $X\in N_E$. By stationarity
$[PX,X]=0$. Since $X$ is invertible on $E$ and zero on $U_0$, its
commutant preserves this splitting. In particular, $PX$ has zero
component between $E$ and $U_0$. The span of $N_E$ is a nonzero
$\Ad(\Sp(E))$-invariant subspace of $\spp(E)$ and is therefore the
whole simple Lie algebra. It follows that
\[
                 P\spp(E)\subset\spp(E)\oplus\spp(U_0).
\]
The second summand centralizes the first. In particular, the
commutation equation still allows the projection $T'$ of
$P|_{\spp(E)}$ onto this summand to be nonzero.

It remains to identify the compression $C_0$ to $\spp(E)$. Its
diagonal line blocks are $\lambda I$ and $\beta I$ by polarization.
Subtracting the two equalities $p(D_W\pm D_V)=\delta$ gives
$Q(PD_W,D_V)=0$. On the off-diagonal space, for $z\in\HH$, use
\[
         Y_z=\begin{pmatrix}0&z\\-\bar z&0\end{pmatrix},
\]
which satisfies $Q(Y_z,Y_z)=2|z|^2$.
For $|z|=1$ the vector $Y_z$ belongs to $N_E$. Thus by polarization the compression
to $\mathfrak m_{WV}$ is $(\delta/2)I$.

We still have to rule out couplings between the two line algebras
and this off-diagonal space. The generator $D_W$ is stationary,
and adding the two equations
\[
                [P(D_W\pm D_V),D_W\pm D_V]=0
\]
gives $[PD_V,D_V]=0$ as well. On $\mathfrak m_{WV}$ the bracket
with either unit generator is invertible, acting by left or right
multiplication by an imaginary unit up to sign. Hence neither
$PD_W$ nor $PD_V$ has a component in $\mathfrak m_{WV}$. This
accounts for all the blocks of $C_0$ and proves
\eqref{eq:plane-operator}.

Finally, an element $Y$ of the primitive orbit supported on $E$
has the form $u\ii u^*$ for a unit vector $u\in E$. Since
$-Y^2=uu^*$, cyclic invariance of the real trace gives
\[
 p(Y)=-\operatorname{Re}\tr(LY^2)
      =\lambda |u_W|^2+\beta |u_V|^2 ,
\]
where the subscripts denote orthogonal projections. This proves
the assertion about the maximum on $\CP(E)$.
\end{proof}

For later use put $J=\mathfrak m_{WV}$ and $c=(\lambda+\beta)/2$.
The compression of $P$ to $J$ is $cI$. We write
\begin{equation}\label{eq:plane-supplement}
   T'=(M_W,M_V,N)\quad\text{on}\quad
   \spp(E)=\spp(W)\oplus\spp(V)\oplus J ,
\end{equation}
using the isometric coordinate $\sqrt{2}\,z$ for the off-diagonal
block $Y_z$. In particular $N$ takes values in the
three-dimensional algebra $\spp(U_0)$. We will return to this map
after verifying the index hypothesis of Proposition~\ref{optimal-plane}.

\section{The two critical manifolds of index six}\label{sec:two-levels}

We still assume that $C=\CP(W)$ is a two-sphere. Our next task is to
justify the index hypothesis of Proposition~\ref{optimal-plane}.
The difficulty is that minimizing the distance to $I_2$ gives a
minimum for paths with one end on $I_2$, whereas the index in the
proposition is taken in the entire based loop space. To find the
required loop we will first locate a cohomology class of degree six
in the filtration of this larger space. Its restriction to the fixed
set of the half-turn will then tell us which midpoints we have to
consider.

Recall from Lemma~\ref{loop-degrees} that the Betti numbers of $\Omega G$ in
degrees $0,2,4,6,8$ are $1,1,1,2,2$. By \cite[Proposition~2.3]{Geometry} every critical
component $D$ contributes its cohomology shifted by its full based
index. The constant loop and $C$ already account for all classes
through degree four and contribute nothing in higher degrees.
Thus there are precisely two critical components $D_1,D_2$ of index
six. Write $p_i$ for the value of the energy divided by $\pi$ on
$D_i$, with $p_1\le p_2$. We allow for the possibility that both
components occur at the same level. In degree eight the count gives
\begin{equation}\label{eq:index-eight-count}
                 b_2(D_1)+b_2(D_2)+n_8=2,
\end{equation}
where $n_8$ is the number of components of index eight. We can
compute these Betti numbers over any field by \cite[Proposition~2.3]{Geometry}.

Call a profile \emph{higher} if it is neither zero nor primitive.
Recall that $\delta$ is the minimum of $p$ among the integral
generators of type two, those with exactly two odd frequencies.

\begin{proposition}\label{prop:order-six}
The two critical values satisfy $p_1<p_2=\delta$, and $D_2$
contains at least one homomorphism of type two. Moreover,
every nonconstant homomorphism of
normalized energy less than $p_2$ has primitive profile. In particular, if $d$ is the minimum of $p$
over the higher profiles, then
\[
                        d=p_2\le 4\lambda .
\]
\end{proposition}

For the subsequent comparison of the two spheres we need only
one homomorphism in $D_2$, but the restriction on the lower
energies must hold also for homomorphisms that are not
geodesics for $g$.

\subsection{Two classes and their restrictions}

We return to the circle action by rebasing and the
clutching classes $a,b$ of Lemma~\ref{clutching-marks}.
Besides $b$, we will use a second class of degree six
whose equivariant restriction to every homomorphism
of higher profile is nonzero. To distinguish the two
classes at lower energy levels, we will compare their
restrictions not only at individual fixed points but
also on a family of homomorphisms of primitive profile.

\begin{lemma}\label{lem:two-circle-classes}
Both
\[
             H':=\frac{a(a-u)}2
             \qquad\text{and}\qquad
             \mathcal V:=(a-u)H'
\]
are integral circle-equivariant classes on $\Omega G$ with ordinary
images $c_2$ and $c_1c_2$, respectively. With $m=\sum k_i^2$,
$s=\sum_{i<j} k_i^2 k_j^2$ and $B_m=m(m-1)^2/2$, the restrictions
to a single homomorphism and to the primitive orbit are given by
\begin{equation}\label{eq:profile-and-plane}
 \begin{array}{c|ccc}
        & H' & \mathcal V & b\\ \hline
 \gamma_X &\tfrac12 m(m-1)u^2 & B_m u^3 & -s u^3 \\[2pt]
 \OO      &-h(u-2h)&2h^2(u-2h)&h^2(u-2h).
 \end{array}
\end{equation}
In particular, $\mathcal V$ and $b$ vanish on the constant loop and
on $C$. Moreover, on any regular sublevel containing $C$, forgetting
the action identifies the group of degree six circle-equivariant
classes vanishing on both of these sets with ordinary cohomology
in degree six, whether the coefficients are $\Z$, $\Q$ or
$\Z_2$.
\end{lemma}

\begin{proof}
By \cite[Proposition~2.3]{Geometry}, the
ordinary cohomology of the loop space and
of each regular sublevel is free and
concentrated in even degrees.
Hence the Serre spectral sequence of the
circle Borel construction collapses over
$\Z$. In particular, the forgetful map
to ordinary cohomology is surjective,
and equivariant lifts of an ordinary
basis form a basis over $\Z[u]$ by the
Leray--Hirsch theorem.

Choose an equivariant lift
$\widetilde c_2$ of $c_2$ on $\Omega G$.
By subtracting a suitable multiple of
$u^2$, we may assume that its restriction
to the constant loop vanishes.
Since $a_0=c_1$ and $c_1^2=2c_2$,
the class $a^2-2\widetilde c_2$ belongs
to the kernel of the forgetful map.
In degree four this kernel has basis
$u^2,ua$, and restriction to the constant
loop shows that the coefficient of
$u^2$ is zero. Hence
\[
 a^2-2\widetilde c_2=jua
 \qquad\text{for some }j\in\Z.
\]

On restricting this equality to a point
of $C$, where $a$ restricts to $u$,
we see that $j$ must be odd.
Consequently, the integral class
\[
 H'=\widetilde c_2+\frac{j-1}{2}ua
\]
satisfies $2H'=a(a-u)$.
Since the equivariant cohomology is
torsion-free, this determines $H'$
uniquely.
It is important here that the division
by two takes place over the integers
before passing to coefficients in $\Z_2$,
since the identity $2H'=a(a-u)$ alone
does not determine the reduction of $H'$.
The ordinary images of $H'$ and
$\mathcal V$ follow directly from the
construction, and their equivariant
restrictions in \eqref{eq:profile-and-plane}
are obtained from
Lemma~\ref{clutching-marks}.

Consider now a regular sublevel containing
$C$. By the above count of the critical
components, the restrictions of $1,a_0,c_2$
form bases of its ordinary cohomology in
degrees zero, two and four, respectively.
Hence the kernel of the forgetful map
in degree six has basis $u^3,u^2a,uH'$.

Given an ordinary class of degree six,
choose an equivariant lift.
By adding a suitable multiple of $u^3$,
we can uniquely arrange that the lift
vanishes on the constant loop.
To arrange that it also vanishes on
$C=\CP^1$, we may still add multiples
of $u^2a$ and $uH'$, both of which
vanish on the constant loop.

On $C$ we have $a=u-2h$ and $H'=-hu$.
With respect to the basis $u^3,hu^2$
of its equivariant cohomology in
degree six, the restrictions of
$u^2a$ and $uH'$ are therefore given
by the columns of the matrix
\[
 \begin{pmatrix}
 1&0\\
 -2&-1
 \end{pmatrix}.
\]
Since this matrix has determinant $-1$,
there is a unique choice of the two
coefficients for which the restriction
of the lift to $C$ vanishes.
The matrix remains invertible after either
change of coefficients, so the same
existence and uniqueness assertion holds
over $\Q$ and $\Z_2$.
\end{proof}

In particular the dimension of this space of lifts over either
field is the number of index six components already attached.
Immediately below the first such level both classes vanish. Between
two distinct levels there is only one possible direction for their
restrictions. We first determine this direction under the index hypothesis
of Proposition~\ref{optimal-plane} and then show that this
hypothesis necessarily holds.

For the first situation suppose a homomorphism realizing $\delta$
lies in a component of index six. Proposition~\ref{optimal-plane}
gives an optimal plane $E$ and
\[
                 \max_{\CP(E)} p=\delta-\lambda<\delta .
\]
Here $\CP(E)=\CP^3$ parametrizes the primitive
generators supported on $E$.
By \eqref{eq:profile-and-plane}, the
restriction of $b$ to this family is
$h^2(u-2h)$, which is nonzero both
rationally and modulo two, while
$\mathcal V$ restricts to twice this
class.
Notice that both classes vanish when
restricted to any individual member
of the family. It is therefore essential
here to consider the entire family
rather than its individual points.

By the above bound for $p$ on $\CP(E)$,
we can choose a regular sublevel
strictly below $\delta$ which contains
the entire family.
Since $b$ is nonzero on this sublevel,
a critical component of index six
must already have occurred at a
strictly lower energy.

We have thus shown that if a minimizer
of type two has full based index six,
then
\begin{equation}\label{eq:plane-direction}
 p_1<p_2=\delta
 \qquad\text{and}\qquad
 \mathcal V=2b
 \quad\text{rationally just below }\delta .
\end{equation}
Indeed, by Lemma~\ref{lem:two-circle-classes},
the space of degree six equivariant
classes vanishing on the constant loop
and on $C$ is one-dimensional on
such a sublevel. Since $b$ restricts
nontrivially to $\CP(E)$, the equality
of the two classes on the sublevel
is determined by their restrictions
to this family.

The same argument applies to regular
sublevels arbitrarily close to $\delta$
from below.
If such a sublevel contained a
homomorphism of higher profile,
evaluation at this homomorphism
would give $B_m=-2s$ by
\eqref{eq:profile-and-plane}.
This is impossible since $B_m>0$
for $m>1$, whereas $s\geq0$.

Thus finding a single minimizer of
type two with full based index six
will also rule out all higher profiles
at strictly lower energy levels.
It remains to show that such a
minimizer exists.

\subsection{The half-turn and the relative Thom classes}

We now consider the reduction of $\mathcal V$ modulo two.
Let $\Gamma=\langle R_\pi\rangle$, and let $t$ be the generator
of $H^1(B\Gamma;\Z_2)$. The restriction of $u$ is $t^2$ with these
coefficients, since the weight one character restricts to the
complexification of the real sign line. Recall that $\mathcal P_j$
is the sector of $\Gamma$-fixed loops with midpoint in $I_j$.

\begin{lemma}\label{lem:odd-sector-value}
On the entire sector $\mathcal P_j$ we have
\[
             \bar a=(j\bmod 2)t^2
             \quad\text{in }H^2_\Gamma(\mathcal P_j;\Z_2).
\]
In particular $\overline{\mathcal V}$ vanishes on the sectors of
odd type.
\end{lemma}

\begin{proof}
In the fibration \eqref{eq:sector-evaluation} the base is a point
or $\HP^2$, and the connected fiber $\mathcal P(e,q)$ has zero
first cohomology by Lemma~\ref{loop-degrees}. Thus the Serre spectral
sequence gives $H^1(\mathcal P_j;\Z_2)=0$ and injective restriction
to the fiber in degree two. On the fiber the ordinary class $\bar a_0$ vanishes by
the doubling formula in Lemma~\ref{fixed-transport}, valid also
for $q=e$. Hence it vanishes on the sector.

Since $\Gamma$ acts trivially there, the only term left in degree two
is a multiple of $t^2$. Evaluation at the homomorphism with exactly
$j$ frequencies equal to one and the rest zero gives the stated
coefficient by Lemma~\ref{clutching-marks}. The assertion about
$\overline{\mathcal V}$ follows from the factor $a-u$.
\end{proof}

To use this vanishing in the filtration of the full loop
space, we compare the relative Thom classes with those for
the restricted energy on each sector. This is necessary
because restriction of an ordinary class to a critical
manifold need not detect its Thom coefficient.

\begin{lemma}\label{lem:simultaneous-thom}
Let $X_-,X_+$ be regular sublevels immediately below and above
a critical value containing one or both of the index six components.
Suppose that $\xi\in H^6_\Gamma(\Omega G;\Z_2)$ vanishes on $X_-$
and on $\mathcal P_j$. If the ordinary image on $X_+$ has relative
Thom coefficient one at a component $D$ of index six at this value,
then $D^\Gamma\cap\mathcal P_j=\varnothing$.
\end{lemma}

\begin{proof}
We first explain how the Thom maps for the full energy
and for its restriction to a sector can be compared.
For this purpose, we use the approximation by broken
geodesics, as in \cite[Section~2]{Geometry}.
Here we need to ensure that both the approximation
and the Morse--Bott description of the sublevel pair
are compatible with the half-turn.
Choose a uniform subdivision of $[0,2\pi]$ with
an even number of intervals. If the upper energy bound is $A$,
the length on any interval of size $\epsilon$ is at most
$\sqrt{2A\epsilon}$. Take this smaller than a uniform convexity
radius. On each interval simultaneously replace the same initial
fraction of the curve by the short minimizing geodesic between
its ends, in the time of this fraction. Increasing the fraction
from zero to one gives a deformation onto the space of short
broken geodesics, preserving both sublevels. The values at all
subdivision points are unchanged. Since left translations are
isometries the deformation commutes with $R_\pi$.

For a positive fraction continuity in $H^1$ follows from continuity
of evaluations, smooth dependence of the short geodesics and absolute
continuity of the energy integral at the moving subdivision points. At fraction
zero the energy on the finitely many shrinking arcs tends to zero.
The same is true along an $H^1$-convergent sequence with fractions
tending to zero, by the $L^2$-estimate for the differences of
derivatives in local charts. The replacement energies are bounded
by the same quantities. Together with uniform convergence this
gives continuity at zero.

The finite-dimensional space is parametrized by the vertices
of the broken geodesics, and the half-turn acts smoothly
in these coordinates. 
By the first variation formula, the
velocities of a critical broken
geodesic agree at each subdivision
point, so the resulting curve is a
smooth geodesic.
The variation fields along this
geodesic split into piecewise Jacobi
fields with prescribed values at the
subdivision points and fields vanishing
at all these points.
These spaces are orthogonal for the index form by
integration by parts, and the second is positive. Both are preserved
by the half-turn. Indeed the variation of the left translation in
the rebasing formula adds a Killing field on each piece and
vanishes for a field zero at the vertices. Thus the finite-dimensional approximation
preserves the full negative bundle and
the full Jacobi kernel, as well as their
fixed parts under the half-turn.

The bounded energy keeps the vertices in a compact subset of
the domain of the short segments. We can use Morse--Bott
deformation equivariantly for the finite group, by averaging
the metric for gradient flow and using the invariant normal
splitting of the Hessian. In the Morse coordinates the negative
disk and sphere pairs restrict to the corresponding fixed pairs.
The components are individually preserved since the whole circle
acts and is connected. By \cite[Proposition~2.3]{Geometry} the negative bundles are
orientable. In the ordinary integral filtration each component
of index six at this level contributes its own Thom generator,
up to choice of orientation, and the relative map into absolute
cohomology is a split injection. In particular these generators
have images which generate a direct summand.

We now work with coefficients in $\Z_2$. Since
$\xi|_{X_-}=0$, exactness of the sequence
\[
 H^6_\Gamma(X_+,X_-;\Z_2)\longrightarrow
 H^6_\Gamma(X_+;\Z_2)\longrightarrow H^6_\Gamma(X_-;\Z_2)
\]
implies that $\xi|_{X_+}$ admits a lift to a relative
equivariant cohomology class. The summands of
$H^6_\Gamma(X_+,X_-;\Z_2)$ are precisely
\[
               \bigoplus_{D_i\text{ at this level}}
                         H^0_\Gamma(D_i;\Z_2),
\]
since all other components at this level have larger index.
Forgetting the action identifies each degree zero group with
$H^0(D_i;\Z_2)$, preserving its generator. The ordinary lift is
unique by the relative injection. Consequently the equivariant
coefficient at $D$ is one, irrespective of the coefficient at the
other component.

Suppose that a connected component $F$
of $D^\Gamma$ belongs to $\mathcal P_j$.
Over $F$, the negative bundle of $D$
splits as the direct sum
$\nu_{\rm fix}\oplus\nu_{\rm mov}$
of its fixed and moving parts under
the involution.
Writing $r=\rank\nu_{\rm fix}$, the
bundle $\nu_{\rm fix}$ is the negative
bundle of the restricted energy along
$F$, while $\nu_{\rm mov}$ has rank
$6-r$.

By the product formula for Thom classes,
restricting the Thom class of the full
negative bundle to its fixed part amounts
to pulling back the Thom class of
$\nu_{\rm mov}$ along its zero section.
This gives
\[
 \operatorname{Th}(\nu_{\rm fix})
 \,e_\Gamma(\nu_{\rm mov}),
\]
where $e_\Gamma$ denotes the equivariant
Euler class with mod two coefficients.

Since $\Gamma$ acts trivially on $F$,
we can write this equivariant Euler
class as a polynomial in $t$ with
coefficients in $H^*(F;\Z_2)$.
At every point of $F$, the moving
part is a direct sum of $6-r$ copies
of the real sign representation.
The Euler class of the associated
representation bundle over $B\Gamma$
is therefore $t^{6-r}$. Consequently,
\[
 e_\Gamma(\nu_{\rm mov})
 =t^{6-r}+\sum_{k<6-r}e_k t^k,
\]
where $e_k\in H^{6-r-k}(F;\Z_2)$.
In particular, this class is nonzero,
including when $r=6$.
Under the Thom isomorphism for the
restricted energy, the contribution
of the Thom class of $D$ to the
summand corresponding to $F$ is thus
nonzero. Since the relative cohomology
of the sublevel pair decomposes as
a direct sum over the critical
components, contributions from other
components cannot cancel it.
By \cite[Proposition~3.2]{Geometry} the energy filtration in $\mathcal P_j$ is
perfect over $\Z_2$. The relative map into the absolute cohomology
of $X_+\cap\mathcal P_j$ is injective, and remains so after
tensoring with $\Z_2[t]$ since $\Gamma$ acts trivially on the
sector. This contradicts the assumed vanishing of $\xi$ on
$\mathcal P_j$.
\end{proof}

\subsection{Which component carries the class?}

We will also need to know that certain components contribute in
degree eight. For a component of index six this amounts to detecting
a class of degree two on the component itself. Once more we use $a_0$,
this time on a family which need not be a minimum on the entire
loop space.

\begin{lemma}\label{lem:odd-determinant}
Suppose a critical component $D'$ contains a homomorphism
$\gamma_X$ of odd type. If $X$ minimizes $p$ on its adjoint
orbit or has quaternionic rank one, then $b_2(D')>0$.
\end{lemma}

\begin{proof}
Let $F$ be the critical component of $p$ on the orbit containing
$X$. Its elements give a connected family of stationary loops
in $D'$, and $H^1(F;\Z_2)=0$ by \cite[Proposition~3.1]{Geometry}. We claim that $F$
is preserved by negation. Indeed, negation preserves the orbit
by quaternionic diagonalization and it preserves $p$. If $X$ is
a minimum, perfection on the connected orbit allows only one
component of index zero. If $X$ has rank one, the orbit is a
rescaling of $\CP^5$. Since its Betti numbers in even degrees
through ten are all one, at most one critical component can have
any given index. Negation preserves that index, proving the claim
in both cases.

On $F$ form the complex line
\[
                    L=\bigotimes_{k>0}(\det E_k)^{\otimes k}
\]
from the positive frequency bundles of Lemma~\ref{clutching-marks}.
The quaternionic structure on $\mathbb C^6$ commutes with the
action of $Y\in F$ and is antilinear. It takes $E_k(Y)$ to
$E_k(-Y)$ and squares to $-I$. On $L$ the induced antilinear
lift of negation thus squares to
\[
               (-1)^{\sum_{k>0}k\dim_{\mathbb C} E_k}
                     =(-1)^{\sum_i k_i}=-1 .
\]
We claim that the existence of this
antilinear lift prevents $c_1(L)$
from being a torsion class.
Indeed, since $H^1(F;\Z_2)=0$,
the finitely generated group
$H_1(F;\Z)$ is finite of odd order.
By the universal coefficient theorem,
the torsion subgroup of $H^2(F;\Z)$
therefore also has odd order.

If $c_1(L)$ were torsion, some odd
tensor power of $L$ would consequently
be trivial as a complex line bundle.
The induced antilinear lift on this
tensor power would still square to
$-1$.
After choosing a Hermitian metric
invariant under this lift and a unitary
trivialization, we could therefore
write the lift in the form
\[
 (Y,z)\longmapsto(-Y,f(Y)\bar z),
\]
where $f\colon F\to S^1$.

Since $H_1(F;\Z)$ is finite, we also
have $H^1(F;\Z)=0$.
Hence the map $f$ admits a continuous
lift through the universal covering
$\R\to S^1$, so that
$f=e^{\ii\theta}$ for some continuous
function $\theta\colon F\to\R$.
The condition that the antilinear lift
squares to $-1$ then gives
\[
 e^{\ii(\theta(-Y)-\theta(Y))}=-1.
\]
Thus $\theta(-Y)-\theta(Y)$ is an
odd multiple of $\pi$.
By connectedness of $F$ this multiple
must be constant. On the other hand,
replacing $Y$ by $-Y$ reverses its
sign, which gives a contradiction.
Consequently $a_0|_F=-2c_1(L)$ is nonzero over $\Q$ by
Lemma~\ref{clutching-marks}. Since the family lies in $D'$, this proves
the lemma.
\end{proof}

Recall from \cite[Section~6]{Geometry} that the circle
action preserves every connected critical component $D$
and that the positivity of $\chi(D)$ ensures the existence
of a fixed point on $D$. We will also use the Euler
characteristic identity $\chi(D)=\chi(D^{S^1})$
for a circle action on a compact manifold.
One way to see this is to perturb the generating
field by a tangent field on the fixed point set with isolated
nondegenerate zeros. In an invariant tubular neighborhood
the normal linearization of the generating field is a sum
of invertible rotation blocks, each with positive determinant.
The indices of the perturbed field at its zeros thus agree
with the indices on the fixed point set, giving the identity
by the Poincar\'e--Hopf theorem.

\begin{proof}[Proof of Proposition~\ref{prop:order-six}]
Consider the first critical value across which the ordinary class
$\overline{\mathcal V}_0=\bar c_1\bar c_2$ becomes nonzero. This
value exists by Lemma~\ref{loop-degrees} and perfection. In fact, above both
index six components restriction from the whole loop space is
already an isomorphism in degree six. Since the relative group
must contribute in degree six, this is a level of one or both of
$D_1,D_2$. By Lemma~\ref{lem:two-circle-classes} the circle class
$\overline{\mathcal V}$ itself vanishes on the regular sublevel
immediately below. At least one of the relative Thom coefficients
of $\overline{\mathcal V}_0$ is one. Choose a component $D$ with
this coefficient. Applying Lemmas~\ref{lem:odd-sector-value}
and~\ref{lem:simultaneous-thom} to the restriction of the circle
class to $\Gamma$, we see that $D^\Gamma$ does not meet either
sector of odd type. Thus the only possible types for the circle
fixed points of $D$ are zero and two.

Suppose first that $D$ contains a homomorphism of type two. For
\emph{every} such homomorphism the sum $m$ of the squared
frequencies satisfies $m\equiv 2\pmod 4$. Hence $B_m$ is odd
and the restriction of $\overline{\mathcal V}$ to this point
is $u^3$ by \eqref{eq:profile-and-plane}. No homomorphism of
type two can lie strictly below the level of $D$, since we can
take the lower regular sublevel arbitrarily close to it. Thus
the homomorphism in $D$ realizes $\delta$ and has full index six.
Now \eqref{eq:plane-direction} gives $p_1<p_2=\delta$ and rules
out all higher profiles below this value. Since type two is itself
higher and twice a generator in $C$ has profile $(2,0,0)$ and value
$4\lambda$, we obtain $d=\delta\le4\lambda$. This proves all the
assertions in this case, including the possibility of equality at
$4\lambda$.

We have to exclude the possibility that all circle fixed points of
$D$ are of type zero. Let $\gamma_X$ be one of them. The generator
$X/2$ is integral, stationary and nonzero. If it did not belong to
$C$ the full index of its loop would be at least six. A negative
subspace of its index form can be reparametrized to either half of
$\gamma_X$ and extended by zero on the other half. Reparametrization
multiplies the index form by a positive constant, and the two
subspaces are orthogonal for the index form since their supports
meet only at endpoints. This would give index at least twelve at
$\gamma_X$. Thus $X/2\in C$.

Write $2C$ for the sphere of loops generated by $2Y$ with $Y\in C$.
By Corollary~\ref{line-index} their index is at least six.
All are stationary, so by connectedness the entire sphere belongs
to $D$ and this lower bound is attained. This proves
\[
                 D^{S^1}=2C\qquad\text{and hence}\qquad \chi(D)=2 .
\]
On $2C$ the restriction of $a_0$ is
$-4h$ by Lemma~\ref{clutching-marks},
where $h$ is the first Chern class
of the positive eigenline of the
doubled generators.
Since $h$ generates the second
cohomology of this sphere, the
restriction is nonzero and hence
$b_2(D)>0$.

By \cite[Proposition~2.3]{Geometry},
the cohomology of $D$ is concentrated
in even degrees.
Since $\chi(D)=2$ and $D$ is connected,
we conclude that $b_2(D)=1$ and all
Betti numbers in degrees greater than
two vanish.
The existence of a mod two fundamental
class of $D$ therefore forces
$\dim D=2$.
As the embedded sphere $2C$ has this
same dimension and is compact, it
is both open and closed in $D$.
Consequently, $D=2C$.

There is one more consequence of this identification. Loop reversal
preserves the energy and acts antipodally on $2C$. Choosing a reversal-invariant
metric to define the negative spaces, we see that the negative
bundle $\nu^-D$ descends to $\mathbb{RP}^2$. The covering
has two sheets, so the pullback in top cohomology modulo two is zero. In particular,
\begin{equation}\label{eq:doubled-wtwo}
                            w_2(\nu^-D)=0 .
\end{equation}
The same index argument shows that a type zero homomorphism in any
component of index six would have to belong to $2C$. Thus the other
component $D'$ has no circle fixed point of type zero.

We first consider the case in which $D$ occurs at $p_2$,
allowing for the possibility that $p_1=p_2$.
In this case, $D'$ occurs at $p_1$. Just below $p_1$ the rational class
$\mathcal V$ vanishes by Lemma~\ref{lem:two-circle-classes}. Its
point values in \eqref{eq:profile-and-plane} exclude every higher
profile strictly below $p_1$. Consequently any homomorphism of
higher profile at $p_1$ minimizes on its orbit. In particular,
one of type two there would realize $\delta$, and if it belonged
to $D'$ then \eqref{eq:plane-direction} would force a strictly
earlier component of index six. Thus every circle fixed point
of $D'$ is of odd type. Each has rank one or minimizes on its
orbit. Lemma~\ref{lem:odd-determinant} gives $b_2(D')>0$. By
\eqref{eq:index-eight-count} we have $n_8=0$.

Consider the sublevel pair across $p_2$. If the levels are
distinct the ordinary relative lift of $\overline{\mathcal V}_0$
has only the Thom summand of $D$ in degree six. If the levels
coincide, the coefficient at $D'$ must be zero by
Lemma~\ref{lem:simultaneous-thom}, since $D'$ contains a circle
fixed point of odd type. In either case the lift is just the Thom
class $U_D$ of $D$. 
By the Thom identity for Steenrod
squares and \eqref{eq:doubled-wtwo},
we have
\[
 \mathrm{Sq}^2 U_D
 =w_2(\nu^-D)U_D=0.
\]
Recall that under the canonical
map from relative to absolute
cohomology, $U_D$ is mapped to the
restriction of $\overline{\mathcal V}_0$
to the upper sublevel.

By naturality of the Steenrod squares,
applying $\mathrm{Sq}^2$ to this
restriction must therefore give zero.
On the other hand, by
\eqref{eq:levels-Sq6}, we have
\[
 \mathrm{Sq}^2\overline{\mathcal V}_0
 =\bar c_1\bar c_3\ne0
\]
on the whole loop space.
Since both components of index six
have already occurred at the upper
sublevel and there are no components
of index eight, the restriction map
in degree eight is an isomorphism by
\cite[Proposition~2.3]{Geometry}.
Hence $\bar c_1\bar c_3$ remains nonzero
on the upper sublevel, which gives
the desired contradiction.

We are thus left with the case in which $D=2C$
occurs at $p_1<p_2$.
The space of rational circle classes of degree six vanishing at
the constant loop and on $C$ has dimension one immediately below
$p_2$. At any point of $2C$ the pair $(\mathcal V,b)$ has value
$(18u^3,0)$, since $m=4$ and $s=0$. Consequently $b$ vanishes on
this entire sublevel. By \eqref{eq:profile-and-plane}, no
homomorphism of quaternionic rank at least two can have value
strictly below $p_2$, for then $s>0$. In particular such a
homomorphism at $p_2$ is minimal on its orbit. One of type two in
$D'$ would realize $\delta$ and yield by
Proposition~\ref{optimal-plane} a projective three-space of
primitive generators strictly below $p_2$ on which $b$ is nonzero.
Thus all circle fixed points of $D'$ again have odd type. As
above, Lemma~\ref{lem:odd-determinant} gives $b_2(D')>0$ and
\eqref{eq:index-eight-count} gives $n_8=0$.
The rational vanishing of $b$ below $p_2$ implies the integral
vanishing of $b_0$ there, since the integral cohomology of
a regular sublevel is torsion-free.
Its mod two reduction is nonzero on the whole loop space by
Lemmas~\ref{loop-degrees} and~\ref{products-and-operations}, and hence also just above
$p_2$. Thus the relative lift of $\bar b_0$ across $p_2$ is the
Thom class of $D'$. In degree eight the formula for $b_0$ and
$\bar c_1^2=0$ give
\[
                       \bar a_0\bar b_0=\bar c_1\bar c_3\ne0 .
\]
As in the preceding case, restriction
in degree eight to the upper sublevel
is an isomorphism, so this product
remains nonzero there.

Since the Thom class of $D'$ is the
relative lift of $\bar b_0$ across
$p_2$, the product $\bar a_0\bar b_0$
is the image of the corresponding
relative product.
Under the Thom isomorphism,
multiplication by $\bar a_0$ in
relative cohomology corresponds to
multiplication by $\bar a_0|_{D'}$
in the cohomology of $D'$.
If this restriction were zero,
the relative product and hence
its absolute image would vanish,
contrary to the preceding calculation.
Consequently,
\begin{equation}\label{eq:nonzero-higher-a}
                            \bar a_0|_{D'}\ne0 .
\end{equation}
On the other hand, each connected component of $(D')^\Gamma$
contains a circle fixed point by \cite[Proposition~3.2]{Geometry}, since it is a
critical component in a sector of the half-turn. It therefore
belongs to a sector of odd type. By Lemma~\ref{lem:odd-sector-value}
the class $\bar a+t^2$ vanishes on $(D')^\Gamma$.
To conclude, the restriction
\[
            H^*_\Gamma(D';\Z_2)\longrightarrow
                        H^*_\Gamma((D')^\Gamma;\Z_2)
\]
is injective. Indeed, the circle Borel spectral sequence for $D'$
collapses by evenness, and a basis in ordinary cohomology lifts to
circle-equivariant cohomology. Pulling these lifts back to $\Gamma$
gives a Leray--Hirsch basis over $\Z_2[t]$. In particular the
source is free over $\Z_2[t]$. 
We now use the same localization
argument as in the proof of
Proposition~\ref{stationary-doubles},
this time applied to the relative
cohomology of $D'$ and its fixed
point set.
Removing an invariant open tubular
neighborhood of the fixed point set
gives a compact pair with boundary
on which $\Gamma$ acts freely.
By equivariant retraction of the tube and excision, the relative
equivariant cohomology of $D'$ and its fixed set can be computed
on this free pair. The projection from its Borel construction
to the quotient pair has contractible fibers and induces an
isomorphism in cohomology. The quotient pair is finite
dimensional, so multiplication by a sufficiently high power
of the positive-degree class $t$ annihilates its cohomology.
After inverting $t$, the relative groups in the long exact
cohomology sequence therefore vanish, making restriction
an isomorphism. If a class belongs to the kernel of the restriction map
before localization, it must therefore be annihilated
by some power of $t$. But $H^*_\Gamma(D';\Z_2)$ is free
over $\Z_2[t]$, so it contains no such nonzero class.
Thus the restriction map itself is injective.
We obtain $\bar a+t^2=0$ on $D'$. Forgetting the action contradicts
\eqref{eq:nonzero-higher-a} and completes the proof.
\end{proof}

\section{The second line in an optimal plane}\label{sec:last-plane}

Having verified the index hypothesis in
Proposition~\ref{prop:order-six}, we can now
apply Proposition~\ref{optimal-plane}.
Fix an optimal plane $E=W\oplus V$ and write
$U_0=E^\perp$, $\beta=p_2-\lambda>\lambda$
and $c=(\lambda+\beta)/2$.
Recall the term $T'=(M_W,M_V,N)$ introduced
in \eqref{eq:plane-supplement}.

To apply the return argument on $E$, it
would suffice to find a real two-plane in
the off-diagonal space $J=\mathfrak m_{WV}$
on which $N$ vanishes. We will in fact show
that $N=0$ by applying
Lemma~\ref{sphere-schur}.
For this purpose, however, we need a line
algebra on which the full metric operator,
rather than just its compression, is scalar
and whose sphere of unit generators forms
an entire critical manifold of the based
energy.

For a quaternionic line $L_0$ let $S(L_0)$ denote the sphere of
unit generators in $\spp(L_0)$, also viewed as a family of based
loops. Thus $C=S(W)$. For $Y\in S(W)$ and $Z\in S(V)$ we have
\[
           P(Y+rZ)=\lambda Y+r\beta Z+M_WY+rM_VZ .
\]
The last two terms are supported on $U_0$. The full kernel of the index form at $Y$ for time $2\pi$ is generated by conjugations on
$W$ by Proposition~\ref{first-subspace}. Therefore
Lemma~\ref{pole-comparison}, applied with the first line $W$,
gives
\[
                         M_W=0\quad\text{or}\quad M_V=0 .
\]
Only the first line was used to verify the kernel assumption.
If $M_W=0$ we can work on $C$ itself. Otherwise the sphere on
the second line is needed. The comparison of the two index six levels in
Proposition~\ref{prop:order-six} will allow us to identify this
sphere with an entire critical component in the loop space.

To identify the critical component through $S(V)$, we first
compare the Hessian on the primitive orbit with that on the
orbit of profile $(1,1,0)$. For both we use the following
formula. At a stationary $X$, half the Hessian of $p$ on the orbit
is the compression of
\begin{equation}\label{eq:orbit-second-line}
                     P-\ad_{PX}\ad_X^{-1}
\end{equation}
to $\im\ad_X$, with the inverse taken on this image. Indeed for
$v=[H,X]$ with $H\perp\ker\ad_X$ the second derivative along
conjugation by $\exp_G(tH)$, divided by two, is
\[
        Q(Pv,v)+Q(PX,[H,v])
             =Q(Pv,v)-Q([PX,\ad_X^{-1}v],v).
\]

\begin{lemma}\label{lem:second-line}
If $M_W\ne0$, then $E$ is the unique optimal plane,
$D_1=S(V)$ and $p_1=\beta$. In this case, on the primitive orbit the sphere
$S(V)$ has index four, while on the based loop space it has
index six and full nullity two.
\end{lemma}

\begin{proof}
Choose $Y\in\spp(W)$ with $PY-\lambda Y\ne0$.
By \eqref{eq:plane-operator} this matrix belongs to
$\spp(E'^\perp)$ for every optimal plane $E'$, since each such
plane contains $W$. Its image as a quaternionic linear map is
therefore the line $E'^\perp$. This determines the plane uniquely.
It follows from Proposition~\ref{optimal-plane} that the entire
minimum on the orbit of profile $(1,1,0)$ is $N_E$.

Take $Y\in S(W)$ and $Z\in S(V)$.
At both $X_+=Y+Z$ and $X_-=-Y+Z$,
the tangent space of the orbit contains
$\mathfrak m_{VU_0}$.
By \cite[Proposition~3.1]{Geometry}, the
Hessian of $p$ on this orbit is
nonnegative, with kernel
$T_{X_\pm}N_E\subset\spp(E)$.
In particular, it is positive definite
on $\mathfrak m_{VU_0}$ at both points.

Since $M_V=0$, we have $PZ=\beta Z$
and hence
\[
 PX_\pm=\beta Z\pm(\lambda Y+M_WY).
\]
On $\mathfrak m_{VU_0}$, the operators
$\ad_{X_+}$ and $\ad_{X_-}$ both agree
with $\ad_Z$.
Consequently, when averaging the two
expressions in \eqref{eq:orbit-second-line},
the additional terms coming from $PY$
cancel.
We thus obtain precisely the compression
of half the Hessian of $p$ at $Z$ on
the primitive orbit to $\mathfrak m_{VU_0}$,
which must therefore be positive definite.

On $J$ the compression at $Z$ in \eqref{eq:orbit-second-line}
is $(c-\beta)I=(\lambda-\beta)I/2<0$. There is no cross term
between $J$ and $\mathfrak m_{VU_0}$ because
$PJ\subset J\oplus\spp(U_0)$. The remaining two directions
tangent to the primitive orbit at $Z$ are the tangents to
$S(V)$, which are in the kernel since the whole sphere is critical.
Thus $S(V)$ has orbital index four and its tangents exhaust
the orbital kernel. By the Morse--Bott property it is open in
its critical component, and compactness makes it the whole
component.

By \cite[Proposition~3.1]{Geometry}, the
restriction of $p$ to the primitive orbit
$\CP^5$ is perfect Morse--Bott.
Since $C$ has orbital index zero and
$S(V)$ has orbital index four, the two
spheres contribute one generator each
in degrees zero, two, four and six.
They therefore account for the entire
cohomology of the orbit in these degrees.
In particular, no other critical component
on this orbit can have index at most six.

We now return to the full based energy.
Since $D_1$ has positive Euler characteristic,
it contains a fixed point of the circle
action. By Proposition~\ref{prop:order-six},
this fixed point is a homomorphism of
primitive profile.
Its index on the primitive orbit is
at most its full based index, which is
six, since the function $p$ is the
restriction of the normalized based
energy to the orbit.

As the fixed point does not belong to
$C$, it must lie on $S(V)$ by the
preceding count of the orbital critical
components.
The connected sphere $S(V)$ therefore
lies entirely in $D_1$.
Applying the same argument to every
circle fixed point of $D_1$, we obtain
\[
 D_1^{S^1}=S(V).
\]
In particular, the normalized critical
value of $D_1$ is $p_1=\beta$.

As in the case of the doubled sphere $2C$, the equality
of Euler characteristics discussed in
Section~\ref{sec:two-levels} gives
$\chi(D_1)=\chi(S(V))=2$. Moreover $a_0|_{S(V)}=-2h$ by
Lemma~\ref{clutching-marks}, with $h$ the Chern class of the positive
eigenline over $\CP(V)=\CP^1$. Thus $b_2(D_1)>0$. By \cite[Proposition~2.3]{Geometry}
all the cohomology is even, and the top class forces $\dim D_1=2$.
Hence $D_1=S(V)$. Only now do we obtain the full kernel of
dimension two from \cite[Proposition~2.3]{Geometry}, at the full based index six of $D_1$.
\end{proof}

\begin{proposition}\label{symplectic-three}
Every pointwise taut left invariant metric on $\Sp(3)$ is biinvariant.
\end{proposition}

\begin{proof}
By Propositions~\ref{first-classes} and~\ref{first-subspace} the first critical manifold
consists of the complex lines of a quaternionic subspace. If its
dimension is ten this subspace is $\HH^3$ and the block formula
of Proposition~\ref{first-subspace} gives $P=\lambda I$. The case of dimension
six was excluded in Corollary~\ref{exclude-six}. We complete the argument
in dimension two.

Choose $L_0=W$ if $M_W=0$ and $L_0=V$ otherwise. Write $\mu$ for
$\lambda$ in the first case and $\beta$ in the second. In either
case $P|_{\spp(L_0)}=\mu I$ in the whole algebra. Temporarily
divide $P$ by $\mu$, writing the result in the form
\[
 \frac P\mu=I_{\spp(L_0)}\oplus
                \begin{pmatrix}A&R^*\\R&B\end{pmatrix}
 \quad\text{on }\quad
 \spp(L_0)\oplus\spp(L_0^\perp)\oplus\mathfrak m ,
\]
where $\mathfrak m$ consists of blocks between $L_0$ and $L_0^\perp$.
Here $R$ refers to this single line in the rescaled operator.
If $L_0=V$, the corresponding involution need not lie in $h(C)$.
This rescaling does not change the indices
or kernels of the energy.
By \eqref{eq:orbit-second-line}, half the
Hessian of $p$ on the primitive orbit
in the new normalization, restricted to
the directions in $\mathfrak m$, is
given by $B-I$.

If $L_0=W$, this operator is positive
definite, since the entire minimum on
the primitive orbit is $S(W)$ and
\cite[Proposition~3.1]{Geometry} applies.
If $L_0=V$, it is nonsingular and has
index four by Lemma~\ref{lem:second-line}.

In the first case the full based index
of the sphere is two, while in the
second case it is six.
Thus in both cases the full based index
is given by
\[
 2+\ind_-(B-I).
\]
Moreover, in either case the sphere
forms an entire critical component
of the based energy, whose kernel
consists precisely of the tangent
directions to the sphere.
We can therefore apply
Lemma~\ref{sphere-schur} in both cases,
without having to assume that the first
halves of the loops on the higher
sphere are minimizing.

By this lemma, the Schur complement
$C_*=B-RA^{-1}R^*$ commutes with the
action of $\spp(L_0)$.
The four-space $J$ is invariant under that action, which
integrates on $J$ to left or right multiplication by unit
quaternions. Its unit sphere is a single orbit. Consequently
the compression of $C_*$ to $J$ is scalar. The compression of
$B$ is also scalar, equal to $(c/\mu)I$. 
The difference of the two compressions
is given by
\[
 (R^*|_J)^* A^{-1}(R^*|_J),
\]
where $R^*|_J=N/\mu$ by
\eqref{eq:plane-operator} and
\eqref{eq:plane-supplement}.
Although $A$ acts on the entire algebra
$\spp(L_0^\perp)$, the image of
$R^*|_J$ is contained in the
three-dimensional subspace $\spp(U_0)$.

Since both compressions are scalar, their
difference is a scalar operator on the
four-dimensional space $J$.
On the other hand, its rank is at most
three by the preceding observation.
It must therefore vanish identically.
Since $A^{-1}$ is positive definite,
this implies $R^*|_J=0$ and hence $N=0$.

Notice that the argument only uses the
restriction of $R^*$ to $J$ and does
not require the midpoint of a first
loop to act isometrically.
Returning to the original normalization,
we recall from \eqref{eq:plane-operator}
that on $\spp(E)$ the metric operator
has the form
\[
 PY=\tfrac12(LY+YL)+T'Y,
\]
where $L=\diag(\lambda,\beta)$ and
$T'Y$ is orthogonal to $\spp(E)$
and centralizes it.
Moreover, we have just shown that
$T'$ vanishes on the entire
off-diagonal space $J$.
Thus the hypotheses of the return test
in \cite[Lemma~5.6]{Geometry}, recalled
in Section~\ref{returnreview}, are
satisfied for any real two-plane in
$J$.
By this lemma, the two metric coefficients
must agree, giving $\lambda=\beta$.
This contradicts the strict inequality
in Proposition~\ref{optimal-plane}
and excludes the last remaining case.
\end{proof}

\section{Completion of the proof of Theorem~\ref{low-rank}}
\label{globalforms}

Having established biinvariance for each of the simple
types of rank at most three, we summarize these results
for simply connected groups before extending the
conclusion to arbitrary compact connected Lie groups
with simple Lie algebra.

\begin{theorem}\label{simply-connected}
If $G$ is compact and simply connected and $\g$ is simple of rank
at most three, pointwise tautness of a left invariant metric implies
that $P$ is scalar.
\end{theorem}

\begin{proof}
The case of type $A_1$ follows from
\cite[Lemma~4.2]{Geometry}. For the simple types
$A_2$, $B_2$ and $G_2$ of rank two, the assertion follows
from Propositions~\ref{unitary-three}, \ref{symplectic-two}
and~\ref{exceptional-two}, respectively.
Similarly, the cases of type $A_3$, $B_3$ and $C_3$ are
covered by Propositions~\ref{unitary-four},
\ref{spin-seven} and~\ref{symplectic-three}, respectively.
This exhausts the simple types of rank at most three listed
in Section~\ref{sec:rank-start} and completes the proof.
In particular, by the observation at the beginning of
Section~\ref{sec:energy}, the metric is biinvariant.
\end{proof}

To extend Theorem~\ref{simply-connected} to groups that
are not simply connected, we lift pointwise tautness
to the universal covering group and then descend
biinvariance to the original group.
In lifting tautness, it is important to observe
that a regular endpoint on the covering manifold
may project to a singular endpoint.

\begin{proposition}\label{covering}
Let $p\colon\widehat G\to G$ be a finite covering
homomorphism of compact connected Lie groups.
For a left invariant metric $g$ on $G$, let
$\hat g:=p^*g$.
\begin{enumerate}[label=\textup{(\roman*)}]
\item If $g$ is pointwise taut, so is $\hat g$.
\item If $\hat g$ is biinvariant, so is $g$.
\end{enumerate}
\end{proposition}

\begin{proof}
Since $p$ is a Riemannian covering, assertion (i)
follows directly from \cite[Proposition~3.4]{Geometry}.
The advantage of using the Morse--Bott characterization
of tautness in the proof given there is that it applies
to arbitrary prescribed endpoints, so that the
projected endpoint need not be regular.

To prove (ii), recall from Section~\ref{sec:energy}
that biinvariance of a left invariant metric on
a connected Lie group is equivalent to
$\Ad(G)$-invariance of its inner product at the
identity. By differentiation, this is equivalent to
\begin{equation}\label{globalinvariance}
 g_e([U,V],W)+g_e(V,[U,W])=0
 \qquad\text{for all }U,V,W\in\g.
\end{equation}
Since $p$ is a covering homomorphism and
$\hat g=p^*g$, its differential at the identity
is an isometric Lie algebra isomorphism.
Consequently, the $\Ad(\widehat G)$-invariance
of $\hat g$ implies \eqref{globalinvariance}
for $g$, proving (ii).
\end{proof}

\begin{remark}\label{cover-remark}
The assertion about lifting tautness can also be
viewed as a special case of
\cite[Lemma~3.11]{Wiesendorf}, applied to the
Riemannian foliation of $G$ by points.
The leaves of the lifted foliation are again
individual points, rather than the full inverse
images of points in $G$.
\end{remark}

We can now combine Theorem~\ref{simply-connected}
with Proposition~\ref{covering} to complete
the proof of Theorem~\ref{low-rank}.

\begin{proof}[Proof of Theorem~\ref{low-rank}]
Suppose first that $g$ is pointwise taut and let
$p\colon\widehat G\to G$ be the universal covering
homomorphism.
By the classification recalled in
Section~\ref{sec:rank-start}, the simply connected
group $\widehat G$ is compact.
In particular, $p$ is a finite covering.
By Proposition~\ref{covering}(i), the pullback
metric $p^*g$ is pointwise taut.
Since $\widehat G$ has the same simple Lie algebra
as $G$, Theorem~\ref{simply-connected} implies
that $p^*g$ is biinvariant.
By Proposition~\ref{covering}(ii), the metric
$g$ is therefore biinvariant as well.

Conversely, suppose that $g$ is biinvariant.
As recalled in \cite[Section~2.1]{Geometry},
all geodesic indices are then even, independently
of the global form of the group.
For regular endpoints the energy is thus a
perfect Morse function, proving pointwise
tautness of $g$.
\end{proof}

\section{Orthogonal ideals}\label{orthogonalideals}

We conclude by extending Theorem~\ref{low-rank}
to compact connected Lie groups with several
simple ideals and a possibly nontrivial center.
Under the additional assumption that the summands
of the Lie algebra are mutually orthogonal,
we can pass to a finite covering group on which
the metric is a Riemannian product and then
apply our results to the individual factors.

\begin{corollary}\label{orthogonal-product}
Let $G$ be a compact connected Lie group with Lie algebra
\[
 \g=\mathfrak z\oplus\mathfrak h_1\oplus\cdots\oplus\mathfrak h_s ,
\]
where $\mathfrak z$ is the center and the $\mathfrak h_j$ are the
simple ideals, each of rank at most three. Let $g$ be a left
invariant metric for which the displayed summands are pairwise
orthogonal at the identity. Fix any positive definite invariant
inner product $Q_j$ on each $\mathfrak h_j$. Then the following
conditions are equivalent.
\begin{enumerate}[label=\textup{(\roman*)}]
\item The metric $g$ is pointwise taut over $\Z_2$.
\item The metric $g$ is biinvariant.
\item At the identity we have
\[
 g_e=B_{\mathfrak z}\oplus\bigoplus_{j=1}^s\lambda_j Q_j
\]
for a positive definite inner product $B_{\mathfrak z}$ on
$\mathfrak z$ and numbers $\lambda_j>0$.
\end{enumerate}
There is no restriction on $B_{\mathfrak z}$, the dimension of
$\mathfrak z$ or the number of simple ideals. Both
$s=0$ and $\mathfrak z=0$ are allowed.
\end{corollary}

\begin{proof}
Suppose first that $g$ is pointwise taut.
For each $j$, let $H_j$ be the simply connected
compact Lie group with Lie algebra $\mathfrak h_j$
and let $T$ denote the identity component of
the center of $G$.
Then $T$ is a torus with Lie algebra $\mathfrak z$.

Since each $H_j$ is simply connected, the inclusion
of $\mathfrak h_j$ into $\g$ integrates to a Lie
group homomorphism from $H_j$ to $G$.
The images of these homomorphisms commute with
one another and with $T$, since their Lie algebras
commute and the groups are connected.
Multiplication therefore defines a Lie group
homomorphism
\begin{equation}\label{globalproduct}
 H_1\times\cdots\times H_s\times T
 \longrightarrow G.
\end{equation}
Its differential at the identity is the
isomorphism given by the decomposition
of $\g$ into its center and simple ideals.
Hence the homomorphism is a local diffeomorphism.
Its image is an open subgroup of the connected
group $G$ and thus coincides with $G$.
Since the domain is compact, its discrete
kernel is finite.

By the orthogonality assumption and left
invariance, the pullback of $g$ under
\eqref{globalproduct} is the Riemannian product
of the induced left invariant metrics on
the groups $H_j$ and the flat metric on $T$
determined by $g_e|_{\mathfrak z}$.
By Proposition~\ref{covering}(i), the pullback
metric under \eqref{globalproduct} is pointwise
taut. The assertion about Riemannian products
in \cite[Proposition~3.4]{Geometry} therefore
implies that the induced metric on each $H_j$
is pointwise taut.
By Theorem~\ref{simply-connected}, each of
these metrics is biinvariant.
Since the metric on the torus is biinvariant
as well, so is the entire product metric.
Applying Proposition~\ref{covering}(ii),
we obtain biinvariance of $g$.

It remains to establish the equivalence of (ii) and (iii).
In fact, \eqref{globalinvariance} itself forces the
orthogonality in the statement whenever $g$ is
biinvariant. Distinct simple ideals commute, since their bracket is
contained in their intersection. For $W$ in the center or in any
other simple ideal we therefore have
\[
 g_e([\mathfrak h_j,\mathfrak h_j],W)=0 .
\]
The derived algebra of $\mathfrak h_j$ is a nonzero ideal and hence
equals $\mathfrak h_j$. This excludes mixed terms even between isomorphic ideals. 
Moreover, the restriction of $g_e$ to each
simple ideal $\mathfrak h_j$ is invariant
under its adjoint action.
By the observation at the beginning of
Section~\ref{sec:energy}, it is therefore
a positive scalar multiple $\lambda_j Q_j$.
This proves (iii).

Conversely, since distinct summands commute
and each $Q_j$ is invariant, the inner product
in (iii) satisfies \eqref{globalinvariance}
and hence defines a biinvariant metric.
Finally, as in the proof of
Theorem~\ref{low-rank}, biinvariance implies
pointwise tautness.
The presence of a central torus does not
affect this argument, since the central
directions do not contribute to the index.
\end{proof}

As mentioned in the introduction, the
orthogonality assumption cannot in general
be omitted.
The following example realizes one of the
nonorthogonal cases permitted by
Proposition~\ref{two-factors} and illustrates
why biinvariance depends on the chosen group
multiplication.
The action used below occurs, up to exchange
of the factors, in \cite[\S6, Example~1]{Ozeki}.
For related product isometries on
$S^3\times S^3$ see \cite{Belgun}, and for
irreducible decompositions of Ledger--Obata
spaces see \cite[Theorem~3]{Ledger}.

\begin{example}\label{mixed-product}
Let $H=\SU(2)$ be the unit quaternions with the round unit metric
$Q$. On $H\times H$ with componentwise multiplication consider
the left invariant metric $g$ defined by
\[
 g_{(e,e)}\big((X,Y),(X,Y)\big)=|X-Y|_Q^2+|Y|_Q^2 .
\]
The form is positive definite, since a vector of zero length
has $Y=0$ and then $X=0$. The map
\[
 F\colon H\times H\longrightarrow H\times H\qquad\text{given by}\qquad
 F(g_1,h)=(g_1h^{-1},h)
\]
is a diffeomorphism with inverse $(x,y)\mapsto(xy,y)$.
It transforms left translations according to
\[
 F\circ L_{(u,v)}\circ F^{-1}(x,y)=(uxv^{-1},vy).
\]
This is an isometry of the round product. Hence $F^*(Q\oplus Q)$
is left invariant, and it equals $g$ since $dF_{(e,e)}(X,Y)=(X-Y,Y)$.

The product metric is biinvariant and therefore pointwise taut.
As pointwise tautness is a Riemannian property, it passes to
$g$ by the isometry $F$. However, polarization gives
\[
 g_{(e,e)}\big((X,0),(0,X)\big)=-|X|_Q^2\ne0
 \qquad\text{for }X\ne0.
\]
Since the first ideal is spanned by its brackets and commutes
with the second, \eqref{globalinvariance} would make them orthogonal.
Thus $g$ fails to be biinvariant for the given multiplication.
Indeed $F$ reverses the order of the second components in its first
coordinate and so fails to be a homomorphism.
\end{example}

\providecommand{\bysame}{\leavevmode\hbox to3em{\hrulefill}\thinspace}
\providecommand{\MR}{\relax\ifhmode\unskip\space\fi MR }
\providecommand{\MRhref}[2]{%
  \href{http://www.ams.org/mathscinet-getitem?mr=#1}{#2}
}
\providecommand{\href}[2]{#2}

\end{document}